\documentclass{amsart}

\title[K-Stability of Weighted del Pezzo Surfaces]{Numerical Classification and K-Stability of Weighted del Pezzo Surfaces}
\author{Dasol Jeong, In-Kyun Kim and Joonyeong Won}

\address{ \emph{Dasol Jeong}\newline \textnormal{Department of
Mathematics, POSTECH
\newline \medskip 77 Cheongam-ro, Nam-gu, Pohang, Gyeongbuk, 37673, Korea \newline
Center for Geometry and Physics, Institute for Basic Science
\newline
79 Jigok-ro127beon-gil,, Nam-gu, Pohang, Gyeongbuk, 37673, Korea \newline
\texttt{jdsleader@postech.ac.kr}}}

\address{ \emph{In-Kyun Kim}\newline \textnormal{
June E. Huh Center for Mathematical Challenges, KIAS\newline
85 Hoegiro, Dongdaemun-gu, Seoul 02455, Korea\newline
\texttt{soulcraw@gmail.com}}}

\address{ \emph{Joonyeong Won}\newline \textnormal{Department of Mathematics, Ewha Womans University\newline
52 Ewhayeodae-gil, Seodaemun-gu, Seoul,
03760, Korea. \newline
\texttt{leonwon@ewha.ac.kr}}}

\usepackage{amsthm,amsmath}
\usepackage{amscd,amssymb,graphicx}
\usepackage{pdfsync}
\usepackage[all]{xy}
\usepackage{tikz-cd}
\usepackage{color}
\usepackage{mathtools}
\usepackage{microtype}
\usepackage[hidelinks]{hyperref}
\hypersetup{pdftitle={Numerical Classification and K-Stability of Weighted del Pezzo Surfaces}}

\newtheorem{theorem}{Theorem}[section]
\newtheorem{maintheorem}{Theorem}
\newtheorem{definition}[theorem]{Definition}
\newtheorem{corollary}[theorem]{Corollary}
\newtheorem{proposition}{Proposition}
\newtheorem{lemma}[theorem]{Lemma}
\newtheorem*{Ack}{Acknowledgments}

\theoremstyle{remark}
\newtheorem*{remark}{Remark}

\newcommand{\lct}{\operatorname{lct}}

\newcommand{\Proj}{\operatorname{Proj}}

\newcommand{\wt}{\operatorname{wt}}
\newcommand{\vol}{\operatorname{vol}}
\newcommand{\dd}{\mathop{}\!\mathrm{d}}
\newcommand{\ord}{\operatorname{ord}}

\newcommand{\Aut}{\operatorname{Aut}}

\newcommand{\CC}{{\mathbb C}}

\newcommand{\PP}{{\mathbb P}}
\newcommand{\QQ}{{\mathbb Q}}

\newcommand{\ZZ}{{\mathbb Z}}

\newcommand{\msp}{\mathsf p}

\newcommand{\mcO}{\mathcal O}

\begin{document}
\begin{abstract}
Using normal forms for the defining equations, we give an explicit numerical
classification of quasi-smooth well-formed del Pezzo hypersurfaces in
weighted projective three-space for all positive indices. We also determine
their K-stability.
\end{abstract}
\maketitle
\section{Introduction}

Johnson and Koll\'ar~\cite{JK01} initiated the study of orbifold
K\"ahler--Einstein metrics on del Pezzo hypersurfaces in weighted
projective three-space. They classified the anticanonically embedded
quasi-smooth well-formed hypersurfaces and proved the existence of
such metrics in many cases. We determine the K-stability of quasi-smooth well-formed del Pezzo
hypersurfaces at arbitrary positive index. One consequence is that the
ratio of the index to the least weight can approach the Lichnerowicz
bound \(3\) even among uniformly K-stable surfaces.

Let \(S=S_d\subset\PP(a_0,a_1,a_2,a_3)\) be a quasi-smooth
well-formed hypersurface over \(\CC\), with \(a_0\le a_1\le a_2\le a_3\).
Its index is
\[
                  I=a_0+a_1+a_2+a_3-d.
\]
We assume \(I>0\). Then \(S\) is a del Pezzo surface with quotient
singularities and \(-K_S\sim_{\QQ}\mathcal O_S(I)\). The case
\(I=1\) is the anticanonical case. A quasi-smooth linear cone is a
well-formed weighted projective plane \(Q=\PP(b_0,b_1,b_2)\), where
\(b_0\le b_1\le b_2\). For \(D=(x_0=0)\), we have \(A_Q(D)=1\), and
the toric formula of Blum and Jonsson~\cite[Corollary~7.7]{BJ20} gives
\(S_Q(D)=(b_0+b_1+b_2)/(3b_0)\). Thus \(\delta(Q)<1\) if the
weights are not all equal. If they are equal, well-formedness gives
\(Q=\PP^2\), which is K-polystable and has positive-dimensional
automorphism group.

Cheltsov and Shramov~\cite{CS13} and Paemurru~\cite{Erik} studied
the possible weights and degrees. Paemurru's Theorems~1.7 and~1.8
give an exhaustive numerical classification. For a prescribed index
\(I\), his algorithm determines the admissible series by testing
finitely many quintuples. He gives the resulting lists for
\(1\le I\le6\).

Our first result gives the full list of admissible families for all
positive indices at once, without fixing \(I\) in advance.
We obtain normal forms for the defining equations by weighted changes
of coordinates. In Classes~1--3 every quasi-smooth member has a split
equation, from which we read off the possible degrees. In Class~6
quasi-smoothness imposes four monomial patterns on the normal form.
Solving the corresponding degree equations gives the five parameter
branches in Table~\ref{tab:intro-class6}. For Classes~4 and~5 we
determine the five families \(T_1,\ldots,T_5\) and the precise
arithmetic conditions on their parameters. Together with the
admissible entries in Tables~A1 and~A2 of~\cite{Erik} and the linear
cones, these families give Theorem~\ref{thm:classification}.

\begin{maintheorem}
\label{thm:classification}
Let $a_0\leq a_1\leq a_2\leq a_3$ and $d$ be positive integers, and
assume that $I=a_0+a_1+a_2+a_3-d>0$.
There exists a quasi-smooth well-formed hypersurface of degree $d$ in
$\PP(a_0,a_1,a_2,a_3)$ if and only if one of the following holds.
In cases \textup{(ii)--(v)}, we require $d>\max_i a_i$.
\begin{enumerate}
\renewcommand{\labelenumi}{(\roman{enumi})}
\item For some $j$, one has $d=a_j$, and the three remaining weights
are pairwise coprime. Every quasi-smooth hypersurface with these weights
and degree is a linear cone,
isomorphic to the well-formed weighted projective plane with those
three weights.
\item After a simultaneous permutation of the weights and coordinates,
\[
 d=a_2+a_3=Lr+\varepsilon_0a_0+\varepsilon_1a_1,
 \qquad L=\operatorname{lcm}(a_0,a_1),
\]
where $r\in\ZZ_{\geq0}$, $\varepsilon_0,\varepsilon_1\in\{0,1\}$, and
\[
 \gcd(a_i,a_j)=1
 \quad\text{for }i\in\{0,1\},\ j\in\{2,3\}.
\]
These give the split-degree families in Classes~1--3.
\item One has $d=2a_3$, and the ordered weights $(a_0,a_1,a_2,a_3)$
belong to one of the following families:
\[
\begin{aligned}
 T_1:&\quad(1,2,n+1,n+2),\\
 T_2:&\quad(2b_0,2b_1,b_0-b_1+nb_0b_1,b_0+nb_0b_1),\\
 T_3:&\quad(2,a_1,(n+1)a_1-1,(n+1)a_1),\\
 T_4:&\quad(2,a_1,(n+1)a_1-2,(n+1)a_1-1),\\
 T_5:&\quad(2b_0,2b_1,b_1-b_0+nb_0b_1,b_1+nb_0b_1).
\end{aligned}
\]
Here $n$ is a positive integer. For $T_3,T_4$, the integer $a_1\geq3$ is odd.
For $T_2,T_5$, the positive integers $b_0,b_1$ are coprime, and the
displayed weights are ordered. In $T_2$, $b_0$ is odd and $b_1$ is
even. In $T_5$, $b_0$ is even, $b_1$ is odd, and $b_0<b_1$.
The families $T_1,T_2$ give Class~4, and $T_3,T_4,T_5$ give Class~5.
\item The weights occur in one of the five parameter branches in
Table~\ref{tab:intro-class6}, with
\[
 d=a_0+2a_3=a_1+2a_2,\qquad \gcd(a_2,a_3)=1.
\]
These are the admissible tuples of Class~6.
\item The tuple occurs outside Classes~1--6 in Tables~A1 or~A2
of~\cite{Erik} and satisfies the numerical well-formedness
conditions of Theorem~\ref{theorem:well-formed}.
\end{enumerate}
Every tuple specified above is realized by a quasi-smooth well-formed
member. The parameterizations need not be disjoint.
\end{maintheorem}

\begin{remark}
Every tuple in Tables~A1 and~A2 of~\cite{Erik} satisfies the numerical
quasi-smoothness conditions of Theorem~\ref{theorem:quasi-smooth}.
The well-formedness condition in part~\textup{(v)} is necessary.
For example, $(6,7,9,10;27)$ occurs in Table~A2, although
$\gcd(6,10)=2$ does not divide $27$.
\end{remark}

\begin{table}[htbp]
\centering\small
\caption{The Class~6 parameterizations in Theorem~\ref{thm:classification}.
All parameters $m,n$ are positive integers. In every row, the additional
condition $\gcd(a_2,a_3)=1$ is imposed.}
\label{tab:intro-class6}
\renewcommand{\arraystretch}{1.25}
\begin{tabular}{@{}p{0.96\textwidth}@{}}
\hline
\textbf{I.} $g=\gcd(2m+1,2n+1)$; $m\geq2$, $n>m$.\\
$\displaystyle (a_0,a_1,a_2,a_3)
 =\frac1g(2m+1,2n+1,2mn-n-1,2mn-m-1).$\\[5pt]
\textbf{II.} $g=\gcd(2m,n+1)$; $m\geq2$, $n\geq2m+1$;
$2m/g$ and $(n+1)/g$ are odd.\\
$\displaystyle (a_0,a_1,a_2,a_3)
 =\frac1{2g}(4m,2n+2,2mn-n-1,2m(n-1)).$\\[5pt]
\textbf{III.} $g=\gcd(m+1,2n)$; $m\geq3$ is odd, $2n>m+1$;
$(m+1)/g$ and $2n/g$ are odd.\\
$\displaystyle (a_0,a_1,a_2,a_3)
 =\frac1{2g}(2m+2,4n,2n(m-1),2mn-m-1).$\\[5pt]
\textbf{IV, odd branch.} $g=\gcd(m,n)$;
$m,n$ are odd, $m\geq3$, $n>m$.\\
$\displaystyle (a_0,a_1,a_2,a_3)
 =\frac1{2g}(2m,2n,n(m-1),m(n-1)).$\\[5pt]
\textbf{IV, even branch.} $g=\gcd(m,n)$;
$m,n$ are even, $m\geq4$, $n>m$;
$m/g$ and $n/g$ are odd.\\
$\displaystyle (a_0,a_1,a_2,a_3)
 =\frac1g(2m,2n,n(m-1),m(n-1)).$\\
\hline
\end{tabular}
\end{table}

For the linear cones one eliminates a variable with a nonzero linear
coefficient. Well-formedness forces the three remaining weights to
be pairwise coprime. For \(d>a_3\), exhaustiveness follows
from~\cite[Theorem~1.7]{Erik}. The numerical criterion for
Classes~1--3 is Theorem~\ref{lem:classification of surface case}.
Theorems~\ref{thm:class4-classification} and~\ref{thm:class5-classification}
give the admissible parameters for Classes~4 and~5.
Section~\ref{sec3:class6} proves both necessity and sufficiency of
the conditions in Table~\ref{tab:intro-class6}.

For the split-degree families, every quasi-smooth member admits an
equation
\[
 x_2x_3+x_0^{\varepsilon_0}x_1^{\varepsilon_1}
 \prod_{j=1}^{r}
 (x_0^{L/a_0}+\xi_jx_1^{L/a_1})=0,
\]
after a weighted change of coordinates, with the $\xi_j$ nonzero and
pairwise distinct. In Class~6, the normal form valid for every
quasi-smooth member is \eqref{eq:class6-normal-form}. These descriptions supply the
geometric input for the stability calculations.

The existence problem was first studied by estimating the
\(\alpha\)-invariant. Araujo~\cite{Ara02} and Boyer, Galicki and Nakamaye~\cite{BGN03}
extended the existence results of Johnson and Koll\'ar, and Cheltsov,
Park and Shramov~\cite{CPS10} computed global log canonical thresholds for
many of these surfaces. Cheltsov, Park and Shramov~\cite{CPS21} subsequently
settled the remaining index-one cases by estimating stability
thresholds. Kim and Won~\cite{KW21} found K-unstable examples of index two.
Kim, Viswanathan and Won classified K-stability at index two~\cite{KNW22}
and studied the existence of K\"ahler--Einstein metrics at index three~\cite{KNW23}.
For the index-three family $S_{2n}\subset\PP(1,2,n,n)$ with $n\ge3$ odd,
Theorem~\ref{c1:equal-weight-classification}\textup{(2)} shows that every
quasi-smooth member is strictly K-semistable. Liu and Petracci~\cite{LP22} proved K-polystability for
\(S_{2n}\subset\PP(1,1,n,n)\) for every \(n\ge2\).

Our second result gives a criterion for each numerical family, with no
bound on \(I\). For instance, it extends the determination of
K-polystability from \(S_{2n}\subset\PP(1,1,n,n)\) to every
admissible \(S_{2n}\subset\PP(a,b,n,n)\), and identifies the
strictly K-semistable cases. For Class~6 we compute \(\delta(S)\)
for every quasi-smooth member, on both sides of the stability
threshold. General lower bounds for the stability threshold of a
weighted hypersurface under divisibility hypotheses were obtained
by Sano and Tasin~\cite[Theorem~1.1]{ST25}.

We use the stability threshold of Fujita and Odaka~\cite{FujitaOdaka}
and its valuative description due to Blum and Jonsson~\cite{BJ20}.
We call \(S\) \emph{K-unstable} if it is not K-semistable, equivalently
if \(\delta(S)<1\). We call a K-semistable surface \emph{strictly
K-semistable} if it is not K-polystable. For a \(\QQ\)-Fano variety,
K-stability is equivalent to uniform K-stability
by~\cite[Theorem~1.6]{LXZ22}. Thus \(S\) is K-stable if and only if
\(\delta(S)>1\). The existence of an orbifold K\"ahler--Einstein metric
is equivalent to K-polystability~\cite{LXZ22}.

\begin{maintheorem}\label{thm:main}
Let $S_d\subset\PP(a_0,a_1,a_2,a_3)$ be any quasi-smooth
well-formed member of a family in Theorem~\ref{thm:classification},
with ordered weights and index $I=\sum a_i-d>0$.
\begin{enumerate}
\item If $S$ is a linear cone, it is a well-formed weighted projective
plane. It is K-polystable precisely when it is $\PP^2$; all the other
linear cones are K-unstable.
\item In Class~1, a surface with $a_2<a_3$ is K-unstable. For
$S_{2n}\subset\PP(a,b,n,n)$, every member is K-polystable when
$(a,b)=(1,1)$, and every member is strictly K-semistable when
$(a,b)=(1,2)$. In all other admissible cases it is K-polystable
precisely when
\[
 6an>(a+b)(a+2n),
\]
and is K-unstable otherwise. The K-polystable surfaces in this
item are not K-stable.
\item Every surface in Class~2 or Class~3 is K-unstable.
\item For Classes~4 and~5, use the families $T_1,\ldots,T_5$ of
Theorems~\ref{thm:class4-classification}
and~\ref{thm:class5-classification}. The K-stable members
are exactly those listed below.
\[
\begin{array}{c|l}
 \text{family}&\text{condition}\\ \hline
 T_1&\text{every admissible member}\\
 T_2&(4b_0-b_1)a_2>b_0(2b_0+b_1),
       \quad a_2=b_0-b_1+nb_0b_1\\
 T_4&a_1=3,\quad n=1\ \text{or}\ 2\\
 T_5&n=1,\quad b_1=b_0+1.
\end{array}
\]
All the other members, including every member of $T_3$, are
K-unstable.
\item In Class~6, $\delta(S)$ is given by
Theorem~\ref{c6:main}, or equivalently by the four formulas in
Corollary~\ref{c6:four-formulas}. It never equals one. Thus $S$ is
K-stable or K-unstable according as that value is greater
or less than one.
\item The tuples outside Classes~1--6 occur in Paemurru's
Tables~A1 and~A2. By Theorem~\ref{thm:remaining-classification},
each such surface is either K-stable or K-unstable.
\end{enumerate}
\end{maintheorem}

Theorem~\ref{thm:main} follows from the linear-cone calculation above,
Lemmas~\ref{lem:unstable-unequal} and~\ref{lem:class23-unstable},
Theorem~\ref{c1:equal-weight-classification},
Propositions~\ref{prop:t2-upper}, \ref{prop:t4-small}
and~\ref{prop:t5-upper}, Corollary~\ref{c6:stability-criterion},
and Theorem~\ref{thm:remaining-classification}, together with the
instability calculations in Section~\ref{sec:instability45} and
the known result for $T_1$ recalled in Section~\ref{sec:t1}.

Consider the affine threefold cone over a hypersurface of degree
\(d>a_3\). Normalize the Reeb field of the weighted grading so that
the holomorphic volume form has charge \(3\). The least coordinate
charge is then \(3a_0/I\). The Lichnerowicz estimate of Gauntlett,
Martelli, Sparks and Yau~\cite[\S3.2, (3.22)--(3.23)]{GMSY07}
requires this charge to be at least one for a Sasaki--Einstein metric
with this Reeb field. Thus \(I\le 3a_0\) is necessary for the
projective surface to admit an orbifold K\"ahler--Einstein metric.

Collins and Sz\'ekelyhidi treated the Brieskorn--Pham cones
\(x^2+y^2+z^p+w^q=0\). They proved that the strict Lichnerowicz
inequalities \(q<2p\) and \(p<2q\) characterize the existence of a
Ricci-flat K\"ahler cone metric~\cite[Theorem~1.2]{CS19}.
Liu, Sano and Tasin~\cite[Theorem~1.4]{LST25} gave the corresponding
criterion for general Brieskorn--Pham cones. The family \(T_2\) approaches the
same bound with uniformly K-stable projective surfaces.

\filbreak
\begin{samepage}
\begin{corollary}\label{cor:lichnerowicz-sharp}
For quasi-smooth well-formed uniformly K-stable del Pezzo hypersurfaces
\(S\) in weighted projective three-space, the bound \(I\le 3a_0\) from
the Lichnerowicz obstruction is asymptotically sharp in the sense that
\[
                  \sup_S\frac{I}{a_0}=3.
\]
The supremum is not attained. More precisely, for every odd integer
\(b\ge5\), consider the hypersurfaces
\[
 S_b\subset \PP(2b,\,8b-4,\,4b^2-5b+2,\,4b^2-b)
 \quad\text{of degree } 2(4b^2-b).
\]
Quasi-smooth well-formed members exist, and each of them is
uniformly K-stable. For all of them,
\[
 \frac{I}{a_0}=3-\frac1b,\qquad
 1<\delta(S_b)\le\frac{3b}{3b-1}.
\]
\end{corollary}
\end{samepage}

\hyperref[proof:lichnerowicz-sharp]{The proof} is given at the end of
Section~\ref{sec:t2}, immediately after Proposition~\ref{prop:t2-upper}.
In particular, \(\delta(S_b)\) tends to one from above.
At the boundary \(I=3a_0\), the family
\(S_{2n}\subset\PP(1,2,n,n)\) with \(n\ge3\) odd has
\(\delta=1\). These are precisely the strictly K-semistable surfaces
in Theorem~\ref{thm:main}. We exhibit a nonproduct special test
configuration with zero Donaldson--Futaki invariant for each of them.

Section~\ref{sec:preliminaries} recalls the valuative criteria and the
flag estimates of Abban and Zhuang~\cite{AhmadinezhadZhuang}.
Section~\ref{sec:classification} establishes the numerical classification.
In Sections~\ref{sec:unequal}--\ref{sec:stable-calculations} we treat
Classes~1--6 using equivariant valuations, weighted blowups and Zariski
decompositions. Section~\ref{sec:remaining-tables} completes the
classification for the remaining series and sporadic cases in Tables~A1
and~A2 of~\cite{Erik}.
\section{Preliminaries}\label{sec:preliminaries}
\subsection{Foundation}
In this paper we study hypersurfaces embedded in weighted projective spaces. We define the weighted projective space.  Let $N$ be a positive integer. For positive integers $a_0,\ldots , a_N$, let
\begin{equation*}
    R[a_0, \ldots, a_N]\coloneqq \CC[x_0,\ldots, x_N]
\end{equation*}
be the graded ring where the variable $x_i$ has weight $\wt(x_i) = a_i$. We define
\begin{equation*}
    \PP(a_0,\ldots, a_N) = \Proj R[a_0, \ldots, a_N]
\end{equation*}
and call it the weighted projective space with homogeneous coordinates $x_0,\ldots , x_N$. We sometimes denote
\begin{equation*}
    \PP(a_0,\ldots, a_N)_{x_0,\ldots , x_N}
\end{equation*}
in order to make it clear the homogeneous coordinates $x_0,\ldots , x_N$. For $i=0,\ldots N$ we denoted by
\begin{equation*}
    \msp_{x_i}=[0:\cdots :1:\cdots : 0]\in \PP(a_0,\ldots , a_N)
\end{equation*}
the coordinate point at which only the coordinate $x_i$ does not vanish.
For $i=0,\ldots , N$ we define
\begin{equation*}
    H_{x_i}\coloneqq (x_i = 0)\subset \PP(a_0,\ldots, a_N)
\end{equation*}
and 
\begin{equation*}
    U_{x_i}\coloneqq \PP(a_0,\ldots, a_N)\setminus H_{x_i}.
\end{equation*}
We call $U_{x_i}$ the standard affine open subset of $\PP(a_0,\ldots , a_N)$ containing the point $\msp_{x_i}$.

\subsection{Notation}
Throughout the paper we use the following notations:
\begin{itemize}
  \item For positive integers $a_0$, $a_1$, $a_2$ and $a_3$, $\PP(a_0,a_1,a_2,a_3)$ is the weighted projective space. We assume that $a_0\leq a_1\leq a_2\leq a_3$ unless a permutation of coordinates is explicitly specified.
  \item We usually write $x_0$, $x_1$, $x_2$ and $x_3$ for the homogeneous coordinates of $\PP(a_0,a_1,a_2,a_3)$ with weights $\wt(x_0)=a_0$, $\wt(x_1)=a_1$, $\wt(x_2)=a_2$ and $\wt(x_3)=a_3$.
  \item We say that a quintuple $(a_0, a_1, a_2, a_3, d)$ is quasi-smooth and well-formed if there is a quasi-smooth well-formed hypersurface in $\PP(a_0,a_1,a_2,a_3)$ of degree $d$.
  \item We say that $S$ is a member of a quintuple $(a_0, a_1, a_2, a_3, d)$ if it is a hypersurface of $\PP(a_0,a_1,a_2,a_3)$ given by a quasihomogeneous polynomial of degree $d$.
\end{itemize}

\subsection{Quasi-smooth and well-formed}
%In this paper we classify K-stable singular del Pezzo surfaces. To do this we need the following theorems.

Let $S\subset \PP(a_0, a_1, a_2, a_3)$ be a hypersurface of degree $d$. Then $S$ is given by a quasihomogeneous polynomial
\begin{equation*}
  f(x_0,x_1,x_2,x_3) = 0
\end{equation*}
of degree $d$. To classify $S$ satisfying quasi-smooth and well-formed we use the following theorems.

A hypersurface is \emph{quasi-smooth} if its affine cone is smooth
outside the vertex. It is \emph{well-formed} if the ambient weighted
projective space is well-formed and its intersection with the singular
locus of the ambient space has codimension at least two in the
hypersurface. Numerical existence conditions must be distinguished from
conditions on the coefficients of a fixed equation.

\begin{theorem}[\cite{IF00}]\label{theorem:quasi-smooth}
Assume $d>\max_i a_i$. There exists a quasi-smooth hypersurface of
degree $d$ in $\PP(a_0,a_1,a_2,a_3)$ if and only if:
\begin{enumerate}
\item for every $i$, there are an index $j$ and a monomial $x_i^n x_j$
of degree $d$;
\item for every pair $i\ne j$, either there is a monomial
$x_i^m x_j^n$ of degree $d$, or there are monomials
$x_i^{m_1}x_j^{n_1}x_k$ and $x_i^{m_2}x_j^{n_2}x_l$ of degree $d$,
where $k,l$ are distinct and outside $\{i,j\}$.
\end{enumerate}
All exponents are nonnegative integers. When these conditions hold, a
general member is quasi-smooth. For a specified member one must also
check its equation; the numerical conditions alone do not suffice.
\end{theorem}

\begin{theorem}[\cite{IF00}]\label{theorem:well-formed}
Let $S\subset\PP(a_0,a_1,a_2,a_3)$ be a \emph{quasi-smooth}
hypersurface of degree $d$. Then $S$ is weakly well-formed if and
only if
\begin{enumerate}
\item $\gcd(a_i,a_j)\mid d$ for every $i\ne j$;
\item $\gcd(a_i,a_j,a_k)=1$ for every triple of distinct indices.
\end{enumerate}
\end{theorem}
Here weak well-formedness is understood in the sense of
Przyjalkowski~\cite[Definition~2.8]{Prz23}. For a surface in a
well-formed weighted projective three-space, this is equivalent to
well-formedness, since every irreducible curve in the singular locus
of the ambient space is a coordinate line.

In this paper we use the following definition to classify quasi-smooth well-formed hypersurfaces in weighted projective spaces (see \cite[Definition 2.3]{Erik}):
\begin{definition}\label{sec2:Class}
  An ordered tuple $(a_0, a_1, a_2, a_3, d)$ is assigned a unique class number if it satisfies one of the following:
  \begin{itemize}
    \item Class 1 -- $d = a_2 + a_3$,
    \item Class 2 -- $d = a_1 + a_3$ and $a_1<a_2$,
    \item Class 3 -- $d = a_0 + a_3$ and $a_0<a_1$,
    \item Class 4 -- $d = 2a_3$ and $a_3 = \frac{a_1}{2} + a_2$,
    \item Class 5 -- $d = 2a_3$, $a_3 = \frac{a_0}{2} + a_2$ and $a_1 > a_0$,
    \item Class 6 -- $(a_0, a_1, a_2, a_3, d) = (I-k,I+k,a,a+k,2a+I+k)$ where $1\leq k<I$, $a\geq I+k$ and $I = a_0+a_1+a_2+a_3 -d$.
  \end{itemize}
\end{definition}

\subsection{\texorpdfstring{$\alpha$-invariant}{alpha-invariant}}
Let $X$ be a $\QQ$-Fano variety: a normal projective variety with klt singularities and ample $\QQ$-Cartier anticanonical divisor. The surfaces considered here are $\QQ$-factorial.

\begin{definition}\label{alpha-invariant}
    Let $(X,D)$ be a pair, that is, $D$ is an effective $\QQ$-divisor, and let $\msp \in X$ be a point. We define the log canonical threshold of $(X,D)$ and the {\it log canonical threshold} of $(X,D)$ {\it at} $\msp$ to be the numbers
    \[
    \begin{split}
    \lct (X,D) &= \sup \{\, c \mid \text{$(X, c D)$ is log canonical} \,\}, \\
    \lct_{\msp} (X,D) &= \sup \{\, c \mid \text{$(X, c D)$ is log canonical at $\msp$} \,\},
    \end{split}
    \]
    respectively.
    We define
    \[
    \lct_{\msp} (X) = \inf \{\, \lct_{\msp} (X,D) \mid D \text{ is an effective $\QQ$-divisor}, D \equiv -K_X \,\},
    \]
    and for a subset $\Sigma \subset X$, we define
    \[
    \lct_{\Sigma} (X) = \inf \{\, \lct_{\msp} (X) \mid \msp \in \Sigma \, \}.
    \]
    The number $\alpha (X) := \lct_X (X)$ is called the {\it global log canonical threshold} or the {\it $\alpha$-invariant} of $X$.
    \end{definition}

\subsection{\texorpdfstring{$\delta$-invariant}{delta-invariant}}\label{sec2:deltainvariant part}
In \cite{FujitaOdaka} Fujita and Odaka introduced a new invariant of Fano varieties, so-called $\delta$-invariant, that serves as a criterion for K-stability. To define the $\delta$-invariant of Fano varieties we measure how singular the average divisors of sections that form a basis for pluri-anticanonical linear systems are, using their log canonical thresholds.

\begin{definition}
  Let $k$ be a sufficiently divisible positive integer such that $-kK_X$ is Cartier and $| -kK_X|$ is nonempty. Set $l_k=h^0(X, -kK_X)$. For a section $s$ in $H^0(X, -kK_X)$, we denote the effective divisor of the section $s$ by $D(s)$. If $l_k$ sections $s_1,\ldots,s_{l_k}$ form a basis of the space $H^0(X, -kK_X)$, then the anticanonical $\QQ$-divisor
  \begin{equation*}
      D\coloneqq \frac{D(s_1)+\cdots D(s_{l_k})}{kl_k}
  \end{equation*}
  is said to be of $k$-basis type. We set
  \begin{equation*}
      \delta_k(X)=\mathrm{sup}\left\{\lambda\in\mathbb{Q}\ \left|\
      \aligned
      &\text{the  log pair}\ \left(X, \lambda D \right)\ \text{is log canonical for }\\
      &\text{every effective $\mathbb{Q}$-divisor $D$ of $k$-basis type}
      \endaligned\right.\right\}.
  \end{equation*}
  The $\delta$-invariant of $X$ is defined by
  \begin{equation*}
      \delta(X) =\limsup_{k\to \infty} \delta_k(X).
  \end{equation*}
\end{definition}

Let $E$ be a prime divisor over $X$. Then there is a birational morphism $\pi\colon Y\to X$ where $Y$ is a normal variety and $E$ is a prime divisor on $Y$. In this case, the log discrepancy is 
\begin{equation*}
  A(E) = A_X(E) = 1 + \ord_E(K_{Y/X})
\end{equation*}
where $K_{Y/X}$ is the relative canonical divisor. And we set
\begin{equation*}
  S(E) = S_X(E) = \frac{1}{\vol(-K_X)}\int_0^{\tau(E)}\vol(\pi^*(-K_X)-uE)\dd u
\end{equation*}
where 
\begin{equation*}
  \tau(E) = \mathrm{sup}\left\{ u > 0 \ \middle| \ \pi^*(-K_X)-uE\ \text{is pseudoeffective}\right\}
\end{equation*}
is the pseudoeffective threshold of $E$. Following \cite{BJ20}, we can also define $\delta(X)$ as follows:
\begin{equation*}
  \delta(X)=\delta(X;-K_X)=\inf_{E/X}\frac{A(E)}{S(E)},
\end{equation*}
where the infimum is taken over all prime divisors $E$ over $X$. In this case, the number $\delta(X)$ is also known as \emph{the stability threshold}, because of the following result.

\begin{theorem}[{\cite[Theorem B]{BJ20}}]\label{delta and k-stable}
    Let $X$ be a $\QQ$-Fano variety.
    \begin{itemize}
        \item $X$ is $K$-semistable if and only if $\delta(X)\geq 1$;
        \item $X$ is uniformly $K$-stable if and only if $\delta(X) > 1$.
    \end{itemize}
\end{theorem}
For $\QQ$-Fano varieties, K-stability is equivalent to uniform K-stability by \cite[Theorem~1.6]{LXZ22}.
By \cite[Theorem A]{BJ20}, we have the following:
\begin{equation}\label{alpha and delta inequalities}
    \left(\frac{\dim(X) + 1}{\dim(X)}\right)\alpha(X)\leq \delta(X) \leq (\dim(X) + 1)\alpha(X).
\end{equation}
  We use the upper bound to prove K-instability, and the lower bound to obtain uniform K-stability from estimates for $\alpha$.

\subsection{\texorpdfstring{$\beta$-invariant}{beta-invariant}}
  \begin{theorem}[\cite{F19}]\label{beta invariant}
    Let $X$ be an $n$-dimensional $\QQ$-Fano variety. For an arbitrary prime divisor $E$ over $X$, we set
    \begin{equation*}
        \beta(E) = A(E) - \frac{1}{\vol(-K_X)}\int_{0}^{\tau(E)}\vol_X(\pi^*(-K_X) - u E) \dd u
    \end{equation*}
    where $A(E)$ is the log discrepancy of $E$.
    Then $X$ is K-semistable if and only if $\beta(E)\geq0$ for every prime divisor $E$ over $X$.
\end{theorem}

\begin{theorem}[\cite{Z20}, Corollary~4.14]\label{theorem:G-invaiant}
Let $G\subset\Aut(X)$ be an algebraic group. If $\beta(E)\ge0$ for
every $G$-invariant prime divisor over $X$, then $X$ is K-semistable.
If, in addition, $G$ is reductive and $\beta(E)>0$ for every such
divisor, then $X$ is K-polystable. We work over $\CC$, so prime
divisors are geometrically irreducible.
\end{theorem}

\subsection{The local flag method}
Let $S$ be a del Pezzo surface with klt singularities. For a closed point
$p\in S$, set
\[
 \delta_p(S)=\inf_{p\in C_S(E)}\frac{A_S(E)}{S_S(E)},
 \qquad \delta(S)=\inf_{p\in S}\delta_p(S),
\]
where $E$ ranges over prime divisors over $S$ and $C_S(E)$ denotes
its centre. Equivalently, one may use the asymptotic local log canonical
thresholds of basis type divisors, as in \cite{BJ20}.

Let $C\subset S$ be a prime curve and suppose that $(S,C)$ is plt
in a neighbourhood of $p\in C$. Write $\nu:C^\nu\to C$ for the
normalization and $p^\nu$ for the unique point above $p$. Adjunction near
$p^\nu$ gives
\[
 \nu^*((K_S+C)|_C)=K_{C^\nu}+\Delta_C,
 \qquad A_C(p)=1-\operatorname{coeff}_{p^\nu}(\Delta_C).
\]
Only this local adjunction is required. At a cyclic quotient point $p\in S$
of type $\frac{1}{r}(a,b)$, we call the local quotient map
$(\CC^2,0)\to(\CC^2/\mu_r,0)\cong(S,p)$ the \emph{uniformizing cover}.
If the inverse image of $C$ on this cover is a smooth branch, then $A_C(p)=1/r$.
At a smooth point we take $r=1$.
In particular, this rule cannot be applied at a node or cusp of the
inverse image of $C$.

\begin{theorem}\label{theorem:Hamid-Ziquan}
Under the above assumptions, let $S(W^C_{\bullet,\bullet};p)$ be the
explicit quantity in Theorem~\ref{theorem:Kento-formula}. Then
\[
 \delta_p(S)\ge
 \min\left\{\frac1{S(C)},
             \frac{A_C(p)}{S(W^C_{\bullet,\bullet};p)}\right\}.
\]
\end{theorem}

Let $V=(-K_S)^2$ and let $\tau(C)$ be the pseudoeffective threshold
of $C$. For $0\le u\le\tau(C)$ write
\[
 -K_S-uC=P(u)+N(u)
\]
for the Zariski decomposition. Restrictions to $C$ below are pulled back
to $C^\nu$; since $C$ is not a component of $N(u)$ in the applications,
these restrictions are well defined.

\begin{theorem}\label{theorem:Kento-formula}
The following quantity gives the flag bound in
Theorem~\ref{theorem:Hamid-Ziquan}:
\begin{equation}\label{equation:Kento-formula-S}
\begin{split}
 S(W^C_{\bullet,\bullet};p)
 :={}&\frac1V\int_0^{\tau(C)}(P(u)\cdot C)^2\,\dd u\\
 &+\frac2V\int_0^{\tau(C)}(P(u)\cdot C)
       \operatorname{ord}_{p^\nu}(\nu^*(N(u)|_C))\,\dd u.
\end{split}
\end{equation}
If $(S,C)$ is plt globally, this is the usual $S$-invariant of the
refined linear series. The same expression is an upper bound sufficient
for the local inequality when $(S,C)$ is assumed plt only near $p$.
\end{theorem}

\begin{proof}[Proof of the two flag statements]
In the globally plt case, these are
\cite[Theorem~3.2 and Lemmas~4.5,~4.8]{AhmadinezhadZhuang}.
For the local version, use basis divisors adapted to the filtration
defined by $C$, and restrict their residual parts to $C^\nu$.
For a fixed rational $u$ in a Zariski chamber, the asymptotic fixed
part restricts to $N(u)|_C$, and the movable restricted series has
degree $P(u)\cdot C$. Passing to the complete series on the
normalization gives the upper bound
\[
 (P(u)\cdot C)\operatorname{ord}_{p^\nu}(N(u)|_C)
       +\tfrac12(P(u)\cdot C)^2
\]
for its asymptotic total vanishing at $p^\nu$.
Normalization changes the restriction conditions at the finitely many
other singular points by bounded codimension, which does not change
the leading term. Integration over $u$ gives
\eqref{equation:Kento-formula-S}. Finally, the adapted-basis argument
and inversion of adjunction in the proof of
\cite[Theorem~3.2]{AhmadinezhadZhuang} are applied only near $p$.
They give the asserted lower bound. Thus no plt assumption at other
points of $C$ is used.
\end{proof}

\begin{lemma}\label{Lemma:irr curve}
Let $C$ be a prime curve through $p\in S$ such that $(S,C)$ is plt
near $p$ and $aC\equiv-K_S$ for some $a\in\QQ_{>0}$. Then
\[
 \delta_p(S)\ge
 \min\left\{\frac3a,\frac{3aA_C(p)}{(-K_S)^2}\right\}.
\]
\end{lemma}

\begin{proof}
Since $C$ is ample, $\tau(C)=a$ and, for $0\le u\le a$,
\[
 P(u)\equiv(a-u)C,\qquad N(u)=0.
\]
For $u>a$ the divisor is not pseudoeffective. Consequently,
\[
 S(C)=\frac1{a^2C^2}\int_0^a(a-u)^2C^2\,\dd u=\frac a3,
\]
and
\[
 S(W^C_{\bullet,\bullet};p)
 =\frac1{a^2C^2}\int_0^a(a-u)^2(C^2)^2\,\dd u
 =\frac{(-K_S)^2}{3a}.
\]
Apply Theorem~\ref{theorem:Hamid-Ziquan}.
\end{proof}

\section{Classification and normal forms}\label{sec:classification}
We work over $\mathbb C$. In the first part of this section, the weights
need not be ordered: we allow a reindexing that puts a chosen pair of
weights whose sum is the degree in the last two positions.

\begin{lemma}\label{lem:split-sum-of-weights}
Let $n\geq2$, and let $X\subset\PP(a_0,\ldots,a_n)$ be a quasi-smooth
weighted hypersurface of degree $d$. Suppose that $a_{n-1}+a_n=d$.
Then a weighted homogeneous change of coordinates puts its equation in
the form
\begin{equation}\label{lem:coordinate change equation}
 x_{n-1}x_n+f(x_0,\ldots,x_{n-2})=0,
\end{equation}
where $f$ is a nonzero weighted homogeneous polynomial of degree $d$.
\end{lemma}

\begin{proof}
Write $p=a_{n-1}$ and $q=a_n$, interchanging the two variables if necessary
so that $p\leq q$, and let $F$ be a defining polynomial. First suppose
that $F$ has a nonzero linear term. A linear change among the variables
of weight $d$ gives $F=u+G$, where $\wt(u)=d$ and $G$ is independent of
$u$. Since $u$ is different from the two chosen variables, replacing it
by $u+G-x_{n-1}x_n$ proves the assertion in this case.

We may therefore assume that $F$ has no linear term. Quasi-smoothness
then implies that every weight is less than $d$. Indeed, a variable of
weight at least $d$ would be absent from $F$, and its coordinate axis
would be contained in the singular locus of the affine cone.

Suppose first that $p<q$. Since $2q>d$, the polynomial $F$ is at most
linear in $x_n$, so that
\[
 F=x_nL+G,
\]
where $L$ has degree $p$, and $L$ and $G$ are independent of $x_n$.
Quasi-smoothness along the $x_n$-axis implies that $L$ has a nonzero
linear term in a variable of weight $p$. After a linear change among
all variables of that weight, we may use $L$ as the coordinate
$x_{n-1}$. This is an invertible weighted change of coordinates.
Now write $G=x_{n-1}H+f$, where $f$ is independent of $x_{n-1}$.
The replacement $x_n\mapsto x_n+H$, with $\deg H=q$, gives
\eqref{lem:coordinate change equation}. No ordering of the other
weights is used in this argument.

Suppose next that $p=q=d/2$. Let $V$ be the coordinate subspace spanned
by all variables of weight $p$, and let $Q=F|_V$. This is a quadratic
form. The restrictions to $V$ of derivatives with respect to variables
of other weights vanish. Consequently, a nonzero vector in the radical
of $Q$ would give a singular point of the affine cone. Thus $Q$ is
nondegenerate. Over $\mathbb C$, a linear change among the variables of
weight $p$ splits off a hyperbolic plane, with coordinates
$x_{n-1},x_n$. If $\mathbf z$ denotes the remaining variables, the
resulting polynomial has the form
\[
 F=x_{n-1}x_n+x_{n-1}A(\mathbf z)+x_nB(\mathbf z)+C(\mathbf z),
\]
where $A$ and $B$ have degree $p$. Replacing $x_{n-1}$ by
$x_{n-1}+B$ and $x_n$ by $x_n+A$ gives the required equation, with
$f=C-AB$.

Finally, $f$ cannot be zero: otherwise the affine cone would be singular
along $\{x_{n-1}=x_n=0\}$, which has positive dimension because $n\geq2$.
\end{proof}

\begin{lemma}\label{lem:quasi-smoothness of remaining part}
Let $f\ne0$ be as in \eqref{lem:coordinate change equation}. The
hypersurface $X$ defined by that equation is quasi-smooth if and only if
the hypersurface
\[
 Y=(f=0)\subset\PP(a_0,\ldots,a_{n-2})
\]
is quasi-smooth.
\end{lemma}

\begin{proof}
The singular locus of the affine cone over $X$ is defined by
\[
 x_{n-1}=x_n=f=\frac{\partial f}{\partial x_0}
 =\cdots=\frac{\partial f}{\partial x_{n-2}}=0.
\]
It is therefore the singular locus of the affine cone over $Y$, embedded
in $\{x_{n-1}=x_n=0\}$. The two cones are smooth away from their vertices
simultaneously.
\end{proof}

\subsection{The surface case}
Let $a_2+a_3=d$, and put
\[
 L=\operatorname{lcm}(a_0,a_1),\qquad q_0=L/a_0,\qquad q_1=L/a_1.
\]
A nonzero weighted homogeneous polynomial in $x_0,x_1$ factors over
$\mathbb C$ into powers of $x_0$, $x_1$, and binomials
$x_0^{q_0}+\xi x_1^{q_1}$ with $\xi\ne0$. Since $\gcd(q_0,q_1)=1$,
each of these binomial curves is smooth away from the origin. Distinct
such curves, as well as the coordinate axes, intersect only at the
origin. Thus the corresponding affine plane curve is smooth away from
the origin precisely when all its factors have multiplicity one.

\begin{lemma}\label{lem:quasi-smooth condition for surface case}
Every quasi-smooth hypersurface
$X\subset\PP(a_0,a_1,a_2,a_3)$ of degree $d=a_2+a_3$ admits an equation
\[
 x_2x_3+x_0^{\varepsilon_0}x_1^{\varepsilon_1}
 \prod_{j=1}^{r}(x_0^{q_0}+\xi_jx_1^{q_1})=0,
\]
after a weighted change of coordinates, where
$\varepsilon_0,\varepsilon_1\in\{0,1\}$, $r\geq0$, and the numbers
$\xi_1,\ldots,\xi_r\in\mathbb C^\times$ are pairwise distinct.
Conversely, every equation of this form and of positive degree defines
a quasi-smooth hypersurface. In particular,
\begin{equation}\label{eq:degree of surface case}
 d=Lr+\varepsilon_0a_0+\varepsilon_1a_1.
\end{equation}
\end{lemma}

\begin{proof}
Apply Lemma~\ref{lem:split-sum-of-weights} and factor its two-variable
polynomial $f$. The preceding observation and
Lemma~\ref{lem:quasi-smoothness of remaining part} give both assertions.
A nonzero scalar factor in $f$ is absorbed by rescaling $x_2$.
\end{proof}

\begin{lemma}\label{lem:well-formed condition for surface case}
Let $X\subset\PP(a_0,a_1,a_2,a_3)$ be a quasi-smooth hypersurface of
degree $d=a_2+a_3$. Then $X$ is well-formed if and only if
\[
 \gcd(a_0,a_2)=\gcd(a_0,a_3)
 =\gcd(a_1,a_2)=\gcd(a_1,a_3)=1.
\]
\end{lemma}

\begin{proof}
Suppose that $X$ is well-formed. If, for example,
$h=\gcd(a_0,a_2)$, then $h\mid d$ and hence $h\mid a_3$.
The condition $\gcd(a_0,a_2,a_3)=1$ gives $h=1$. The other three
equalities follow in the same way.

Conversely, the four displayed equalities imply that the greatest common
divisor of any three weights is one. Moreover,
$\gcd(a_2,a_3)\mid d$ because $d=a_2+a_3$, and
$\gcd(a_0,a_1)\mid d$ because the nonzero polynomial $f(x_0,x_1)$ in
Lemma~\ref{lem:quasi-smooth condition for surface case} has degree $d$.
The numerical well-formedness criterion therefore applies.
\end{proof}

\begin{theorem}\label{lem:classification of surface case}
Let $a_0,a_1,a_2,a_3$ be positive integers, and set $d=a_2+a_3$ and
$L=\operatorname{lcm}(a_0,a_1)$. There exists a quasi-smooth well-formed
hypersurface of degree $d$ in $\PP(a_0,a_1,a_2,a_3)$ if and only if
\[
 \gcd(a_i,a_j)=1\quad
 \text{for }i\in\{0,1\},\ j\in\{2,3\},
\]
and
\[
 d=Lr+\varepsilon_0a_0+\varepsilon_1a_1
\]
for some $r\in\mathbb Z_{\geq0}$ and
$\varepsilon_0,\varepsilon_1\in\{0,1\}$.
\end{theorem}

\begin{proof}
Necessity follows from Lemmas
\ref{lem:quasi-smooth condition for surface case} and
\ref{lem:well-formed condition for surface case}. For sufficiency,
choose $r$ distinct nonzero complex numbers $\xi_j$ and use the
equation in Lemma~\ref{lem:quasi-smooth condition for surface case}.
That lemma gives quasi-smoothness, and
Lemma~\ref{lem:well-formed condition for surface case} gives
well-formedness.
\end{proof}

For comparison with a residue parametrization, put
$s=\varepsilon_0a_0+\varepsilon_1a_1$ and write
\begin{equation}\label{a_2 condition}
 a_2=Lk_2+b_2,\qquad
 k_2\in\mathbb Z_{\geq0},\quad 0\leq b_2<L.
\end{equation}
Then
\begin{equation}\label{a_3 condition}
 a_3=Lk_3+s-b_2,\qquad
 k_3\in\mathbb Z,\quad r=k_2+k_3\geq0.
\end{equation}
Besides positivity of the weights, the required congruence conditions
are
\[
 \gcd(a_0,b_2)=\gcd(a_1,b_2)
 =\gcd(a_0,s-b_2)=\gcd(a_1,s-b_2)=1.
\]
The integer $k_3$ need not be nonnegative for a fixed choice of
$\varepsilon_0,\varepsilon_1$ after reindexing.

We now return to ordered weights $a_0\leq a_1\leq a_2\leq a_3$ and
assume that $d>a_3$ and $I=\sum a_i-d>0$. Thus the hypersurface is not
a linear cone; the linear-cone cases were treated separately in the
introduction. Paemurru's classification
\cite[Theorems~1.7 and~2.2]{Erik} places every admissible tuple in
Tables~A1 and~A2 or in Classes~1--6. For tuples of the latter classes,
the well-formedness and coordinate-axis conditions of that theorem
are necessary and sufficient for admissibility. Throughout, entries
from the tables are subject to the same quasi-smoothness and
well-formedness conditions; membership in a table does not dispense
with these conditions. In Classes~1, 2,
and~3, respectively, one has
\[
 d=a_2+a_3,\qquad d=a_1+a_3,\qquad d=a_0+a_3.
\]
After reindexing the chosen pair, Theorem
\ref{lem:classification of surface case} applies to each of these
three classes. This is a statement about the existence of quasi-smooth
members, rather than a claim that every polynomial of the given degree
is quasi-smooth. In the following subsections we determine the
admissible tuples of Classes~4 and~5 and give normal forms and numerical
parametrizations for Class~6.

\subsection{Class 4}
A tuple in Class~4 has the form
\[
 (a_0,2b_1,c,c+b_1,2c+2b_1),
 \qquad a_0\leq2b_1\leq c.
\]
Here and below, an admissible tuple means one for which a quasi-smooth
well-formed member exists.

\begin{theorem}\label{thm:class4-classification}
An ordered tuple in Class~4 is admissible if and only if it is one of
\[
 \begin{split}
 T_1&=(1,2,n+1,n+2,2n+4),\\
 T_2&=(2b_0,2b_1,b_0-b_1+nb_0b_1,
                  b_0+nb_0b_1,2b_0+2nb_0b_1).
 \end{split}
\]
For $T_1$, one has $n\geq1$. For $T_2$, the integers $n,b_0,b_1$ are
positive, $b_0$ is odd, $b_1$ is even, $\gcd(b_0,b_1)=1$, and
\[
 2b_0\leq2b_1\leq b_0-b_1+nb_0b_1.
\]
\end{theorem}

\begin{proof}
Suppose first that $(a_0,2b_1,c,c+b_1,2c+2b_1)$ is admissible.
Well-formedness gives
\[
 \gcd(b_1,c)=\gcd(2b_1,c,c+b_1)=1.
\]
Quasi-smoothness along the coordinate axis of weight $2b_1$ requires
$2b_1\mid d-a_j$ for some $j\in\{0,1,2,3\}$. If
$j\in\{1,2,3\}$, then $b_1\mid c$, and hence $b_1=1$.
In this case $a_0\leq2$. The value $a_0=2$ is excluded by
well-formedness, since one of $c,c+1$ is even. Thus $a_0=1$,
and we obtain $T_1$ with $n=c-1\geq1$.

Otherwise $j=0$, so $a_0=2b_0$ and $c\equiv b_0\pmod {b_1}$.
Write $c=b_0+kb_1$. Well-formedness implies
$\gcd(b_0,b_1)=1$ and that $c,c+b_1$ are both odd. Hence $b_0$ is
odd and $b_1$ is even. Quasi-smoothness along the axis of weight
$2b_0$ now gives either $b_0\mid k+1$ or $b_0\mid k$; the odd
weights $c,c+b_1$ cannot supply the required monomial.
In the latter case $\gcd(2b_0,c)=b_0$, so well-formedness gives
$b_0\mid d=2b_0+2(k+1)b_1$. Since $b_0$ is odd and
$\gcd(b_0,b_1)=1$, we again have $b_0\mid k+1$.
Put $k+1=nb_0$. Then $n>0$ and the tuple is $T_2$.

Conversely, a member of $T_1$ is given by
\[
 x_3^2+x_1x_2^2+x_0^{2n+4}+x_1^{n+2}=0.
\]
Its four partial derivatives vanish simultaneously only at the origin.
For $T_2$, choose distinct $\xi_i\in\mathbb C^\times$ and take
\[
 x_3^2+x_1x_2^2+
 x_0\prod_{i=1}^{n}(x_0^{b_1}+\xi_i x_1^{b_0})=0.
\]
The two-variable polynomial in the last term is smooth away from the
origin on its zero locus. At a common zero of the partial derivatives,
$x_3=0$ and $x_1x_2=0$. If $x_2=0$, the derivatives of that
two-variable polynomial force $x_0=x_1=0$. If $x_1=0$, the
$x_0$-derivative first forces $x_0=0$, and the $x_1$-derivative then
forces $x_2=0$. Thus this member is quasi-smooth as well.

The well-formedness conditions are immediate for $T_1$. For $T_2$,
apart from pairs with greatest common divisor one, the pairwise
greatest common divisors are $\gcd(a_0,a_1)=2$ and
$\gcd(a_0,a_3)=b_0$, both dividing $d$. Every triple has greatest
common divisor one. This proves admissibility of both families.
\end{proof}

\subsection{Class 5}
A tuple in Class~5 has the form
\[
 (2b_0,a_1,c,c+b_0,2c+2b_0),\qquad 2b_0<a_1\leq c.
\]

\begin{theorem}\label{thm:class5-classification}
An ordered tuple in Class~5 is admissible if and only if it is one of
\[
 \begin{split}
 T_3&=(2,a_1,(n+1)a_1-1,(n+1)a_1,2(n+1)a_1),\\
 T_4&=(2,a_1,(n+1)a_1-2,(n+1)a_1-1,2(n+1)a_1-2),\\
 T_5&=(2b_0,2b_1,b_1-b_0+nb_0b_1,
                  b_1+nb_0b_1,2b_1+2nb_0b_1).
 \end{split}
\]
For $T_3,T_4$, one has $n\geq1$ and $a_1\geq3$ odd.
For $T_5$, the integers $n,b_0,b_1$ are positive, $b_0$ is even,
$b_1$ is odd, $\gcd(b_0,b_1)=1$, and
\[
 2b_0<2b_1\leq b_1-b_0+nb_0b_1.
\]
\end{theorem}

\begin{proof}
Let
\[
 (2b_0,a_1,c,c+b_0,2c+2b_0)
\]
be admissible. Well-formedness gives $\gcd(b_0,c)=1$. If the coordinate-axis
condition for the weight $2b_0$ is supplied by a monomial involving
$x_0$, $x_2$, or $x_3$, then $b_0\mid c$, so $b_0=1$.
In this case well-formedness forces $a_1$ to be odd: if it were even,
one of $c,c+1$ would have a common factor two with the first two
weights. Since $a_1>2$, the coordinate-axis condition for $a_1$ gives
\[
 a_1\mid c+1,\qquad a_1\mid c+2,\qquad\text{or}\qquad a_1\mid c.
\]
The last possibility contradicts well-formedness, since it would imply
$a_1\mid2(c+1)$ and hence $a_1\mid2$. The first two possibilities
give $T_3$ and $T_4$, respectively, with $n\geq1$ because $c\geq a_1$.

We may now assume $b_0>1$. The coordinate-axis condition for $2b_0$
must be supplied by $x_1$, so $a_1=2b_1$ and
$c\equiv b_1\pmod {b_0}$. Write $c=b_1+kb_0$, where $k\geq2$
because $c\geq2b_1$ and $b_1>b_0$.
Well-formedness implies $\gcd(b_0,b_1)=1$ and that $c,c+b_0$ are
odd. Thus $b_0$ is even and $b_1$ is odd.

For the axis of weight $2b_1$, the odd weights $c,c+b_0$ cannot supply
the required monomial. The other possibilities give $b_1\mid k+1$
or $b_1\mid k$. If $b_1\mid k$, then $b_1\mid c$;
well-formedness of the pair $(2b_1,c)$ gives
\[
 b_1\mid d=2b_1+2(k+1)b_0.
\]
Since $b_1$ is odd and coprime to $b_0$, this also gives
$b_1\mid k+1$, and hence $b_1=1$, a contradiction. Therefore
$k+1=nb_1$ for a positive integer $n$, giving $T_5$.

For the converse, the following equations give explicit members of the
three families:
\[
\begin{array}{ll}
 T_3:&x_3^2+x_0x_2^2+
       \displaystyle\prod_{i=1}^{n+1}(x_1^2+\xi_i x_0^{a_1})=0,\\[3pt]
 T_4:&x_3^2+x_0x_2^2+x_2x_1^{n+1}+x_0^{(n+1)a_1-1}=0,\\[3pt]
 T_5:&x_3^2+x_0x_2^2+
       x_1\displaystyle\prod_{i=1}^{n}(x_1^{b_0}+\xi_i x_0^{b_1})=0.
\end{array}
\]
In the first and third equations the $\xi_i$ are nonzero and pairwise
distinct. Their two-variable factors are reduced and smooth away from
the origin. At a common zero of the partial derivatives, $x_3=0$ and
$x_0x_2=0$. If $x_2=0$, the two-variable derivatives force
$x_0=x_1=0$; if $x_0=0$, the $x_1$-derivative forces $x_1=0$ and
the $x_0$-derivative then forces $x_2=0$.
For the equation of $T_4$, the $x_1$-derivative gives
$x_2x_1^n=0$. Together with the $x_2$- and $x_0$-derivatives this
again forces $x_0=x_1=x_2=0$, while the $x_3$-derivative gives
$x_3=0$. Hence all three displayed members are quasi-smooth.

The stated parity and coprimality conditions give well-formedness.
For $T_3$, the only possible nontrivial pairwise greatest common
divisors are $2$ and $a_1$, both dividing $d$. For $T_4$ they are
at most $2$, and for $T_5$ they are $2$ and $b_1$, again dividing
$d$. In each case every triple has greatest common divisor one.
These equations establish existence; a general member need not be
equivalent to the particular equation displayed for $T_4$.
\end{proof}
\subsection{Class 6}\label{sec3:class6}
Let $S\subset\PP(a_0,a_1,a_2,a_3)$ be a quasi-smooth well-formed
member of Class~6. Thus
\[
 (a_0,a_1,a_2,a_3,d)=(I-k,I+k,a,a+k,2a+I+k),
 \qquad 1\leq k<I,\quad a\geq I+k.
\]
In particular,
\[
 a_0<a_1\leq a_2<a_3,\qquad
 d=a_0+2a_3=a_1+2a_2,\qquad
 2(a_3-a_2)=a_1-a_0.
\]
The last identity shows that $a_0$ and $a_1$ have the same parity.

We first put a defining polynomial into a normal form valid for every
quasi-smooth member. Since $2a_3<d<3a_3$, quasi-smoothness along the
$x_3$-axis forces the term $x_0x_3^2$.
If $a_1<a_2$, the same argument along the $x_2$-axis forces
$x_1x_2^2$. If $a_1=a_2$, the restriction to $x_0=x_3=0$ is a
binary cubic in $x_1,x_2$. It has no repeated linear factor: at a
repeated root, all derivatives of the defining polynomial would vanish
with $x_0=x_3=0$. A linear change in $x_1,x_2$ therefore makes the
coefficient of $x_2^3$ zero and that of $x_1x_2^2$ nonzero.
We normalize the coefficients of $x_0x_3^2$ and $x_1x_2^2$ to one.

There are no further terms of total degree at least three in $x_2,x_3$.
The coefficient of $x_2^2$ is $x_1$ plus a polynomial in $x_0$, which
can be absorbed into $x_1$. The coefficient of $x_2x_3$ has degree
$I<a_1$ and hence, if nonzero, is a scalar multiple of $x_0^r$,
where $r a_0=I$ and $r>1$. Completing the square in $x_3$ eliminates
this term. The resulting change in the coefficient of $x_2^2$ is a
multiple of $x_0^{2r-1}$, of weight $a_1$, and is again absorbed into
$x_1$.

We are left with $x_0x_3^2+x_1x_2^2$ and terms linear in $x_2,x_3$
over $\mathbb C[x_0,x_1]$. The part of the $x_3$-coefficient divisible
by $x_0$ is removed by completing the square in $x_3$; similarly, the
part of the $x_2$-coefficient divisible by $x_1$ is removed by
completing the square in $x_2$. Consequently, $S$ has an equation
\begin{multline}\label{eq:class6-normal-form}
 f=x_0x_3^2+x_1x_2^2+
 \xi_3x_1^{m_1}x_3+\xi_4x_0^{n_1}x_2
 +\xi_5x_1^{m_2}+\xi_6x_0^{n_2}\\
 +x_0x_1g_{d-a_0-a_1}(x_0,x_1)=0.
\end{multline}
Here $g_{d-a_0-a_1}$ is weighted homogeneous of the indicated degree.
A displayed monomial with coefficient $\xi_j$ is included only when
its exponent is a positive integer and its weighted degree is $d$;
otherwise that term is absent.

\begin{lemma}\label{lemma:monomials for x_1}
Exactly one of the terms $\xi_3x_1^{m_1}x_3$ and
$\xi_5x_1^{m_2}$ in \eqref{eq:class6-normal-form} is nonzero.
\end{lemma}

\begin{proof}
Suppose that both terms vanish. On the plane $x_0=x_2=0$, the
polynomial $f$ and all its derivatives except possibly $f_{x_0}$
vanish, while
\[
 f_{x_0}=x_3^2+x_1g_{d-a_0-a_1}(0,x_1).
\]
Taking $x_1=1$ and choosing a root of this quadratic in $x_3$ gives a
singular point of the affine cone away from the origin, a contradiction.
Thus at least one term is present. If both were present, then
$a_1\mid d$ and $a_1\mid d-a_3$, so $a_1\mid a_3$ and
$a_1\mid a_0=d-2a_3$, contradicting $0<a_0<a_1$.
\end{proof}

\begin{lemma}\label{lemma:monomials for x_0}
At least one of the terms $\xi_4x_0^{n_1}x_2$ and
$\xi_6x_0^{n_2}$ in \eqref{eq:class6-normal-form} is nonzero.
\end{lemma}

\begin{proof}
If both terms vanish, restrict to $x_1=x_3=0$. The polynomial and all
its derivatives except possibly $f_{x_1}$ vanish there, and
\[
 f_{x_1}=x_2^2+x_0g_{d-a_0-a_1}(x_0,0).
\]
Setting $x_0=1$ and choosing $x_2$ to make this expression zero
contradicts quasi-smoothness.
\end{proof}

These lemmas give four choices of a pair of nonzero terms. The choices
on the $x_0$-side can overlap. We now describe the weights for each
choice, including the restrictions needed for admissibility.
In the following parametrizations, the weights satisfy
$d=a_1+2a_2=a_0+2a_3$.

If $x_1^{m_1}x_3$ occurs, then ${a_0}+{a_3}=m_1{a_1}$, and
$\gcd({a_0},{a_1})\mid {a_3}$. If $x_0^{n_1}x_2$ occurs, then
${a_1}+{a_2}=n_1{a_0}$, and $\gcd({a_0},{a_1})\mid {a_2}$.
In either situation well-formedness gives $\gcd({a_0},{a_1})=1$, so ${a_0},{a_1}$
are both odd. Also every well-formed Class~6 tuple satisfies
\begin{equation}\label{eq:class6-last-gcd}
 \gcd({a_2},{a_3})=1.
\end{equation}
Indeed, a common divisor of ${a_2},{a_3}$ divides $d$, hence also ${a_0}$ and
${a_1}$, and the triple greatest common divisor condition forces it to be
one.

\paragraph{Case I: $x_1^{m_1}x_3$ and $x_0^{n_1}x_2$ occur.}
Put $m=m_1$, $n=n_1$, and $g=\gcd(2m+1,2n+1)$.
The equalities
\[
 {a_0}+2{a_3}={a_1}+2{a_2}=m{a_1}+{a_3}=n{a_0}+{a_2}
\]
and $\gcd({a_0},{a_1})=1$ give
\[
 ({a_0},{a_1},{a_2},{a_3})=
 \left(\frac{2m+1}{g},\frac{2n+1}{g},
       \frac{2mn-n-1}{g},\frac{2mn-m-1}{g}\right).
\]
The ordering conditions are equivalent to $m\geq2$ and $n>m$.
The remaining well-formedness condition is \eqref{eq:class6-last-gcd}.

\paragraph{Case II: $x_1^{m_1}x_3$ and $x_0^{n_2}$ occur.}
Put $m=m_1$, $n=n_2$, and $g=\gcd(2m,n+1)$.
The equalities
\[
 {a_0}+2{a_3}={a_1}+2{a_2}=m{a_1}+{a_3}=n{a_0}
\]
give
\[
 ({a_0},{a_1},{a_2},{a_3})=
 \left(\frac{2m}{g},\frac{n+1}{g},
       \frac{2mn-n-1}{2g},\frac{m(n-1)}{g}\right).
\]
Here $m\geq2$, $n\geq2m+1$, and both $2m/g$ and $(n+1)/g$
must be odd; in particular $n$ is odd. These conditions make all
four weights integral and ordered. We also impose
\eqref{eq:class6-last-gcd}. There is no branch with ${a_0},{a_1}$ both even,
because the mixed $x_1$-term has already forced $\gcd({a_0},{a_1})=1$.

\paragraph{Case III: $x_1^{m_2}$ and $x_0^{n_1}x_2$ occur.}
Put $m=m_2$, $n=n_1$, and $g=\gcd(m+1,2n)$.
The equalities
\[
 {a_0}+2{a_3}={a_1}+2{a_2}=m{a_1}=n{a_0}+{a_2}
\]
give
\[
 ({a_0},{a_1},{a_2},{a_3})=
 \left(\frac{m+1}{g},\frac{2n}{g},
       \frac{n(m-1)}{g},\frac{2mn-m-1}{2g}\right).
\]
Here $m\geq3$ is odd, $2n>m+1$, and both $(m+1)/g$ and $2n/g$
must be odd. Together with \eqref{eq:class6-last-gcd}, these are the
required restrictions. There is no separate requirement that $n$ be
odd. In fact, the identity $n{a_0}={a_1}(m+1)/2$ gives
\[
 n\equiv\frac{m+1}{2}\pmod2.
\]

\paragraph{Case IV: $x_1^{m_2}$ and $x_0^{n_2}$ occur.}
Put $m=m_2$, $n=n_2$, and $g=\gcd(m,n)$. Then
\[
 {a_0}+2{a_3}={a_1}+2{a_2}=m{a_1}=n{a_0}.
\]
Let $h=\gcd({a_0},{a_1})$. We have $h\mid2{a_2}$, whereas
$\gcd(h,{a_2})=1$ by well-formedness. Hence $h\mid2$.
If ${a_0},{a_1}$ are odd, then $h=1$, $m,n$ are odd, and
\[
 ({a_0},{a_1},{a_2},{a_3})=
 \left(\frac{m}{g},\frac{n}{g},
       \frac{n(m-1)}{2g},\frac{m(n-1)}{2g}\right).
\]
The restrictions are $m\geq3$, $n>m$, and
\eqref{eq:class6-last-gcd}.
If ${a_0},{a_1}$ are even, then $h=2$. Well-formedness forces ${a_2},{a_3}$ to be
odd, and the degree identities then force $m,n$ to be even. In this
case
\[
 ({a_0},{a_1},{a_2},{a_3})=
 \left(\frac{2m}{g},\frac{2n}{g},
       \frac{n(m-1)}{g},\frac{m(n-1)}{g}\right),
\]
where $m\geq4$, $n>m$, both $m/g,n/g$ are odd, and
\eqref{eq:class6-last-gcd} holds.

For completeness, these numerical restrictions are sufficient for
admissibility, not just necessary. In Case~I all pairwise greatest
common divisors other than $\gcd({a_2},{a_3})$ are one. In Cases~II and~III
the only possible additional nontrivial pairwise greatest common
divisors are, respectively, $\gcd({a_0},{a_3})={a_0}$ and $\gcd({a_1},{a_2})={a_1}$.
In the odd branch of Case~IV they are $\gcd({a_0},{a_3})={a_0}$ and
$\gcd({a_1},{a_2})={a_1}$. In its even branch they are
\[
 \gcd({a_0},{a_1})=2,\qquad \gcd({a_0},{a_3})={a_0}/2,\qquad \gcd({a_1},{a_2})={a_1}/2.
\]
All these numbers divide $d$, and every triple greatest common divisor
is one. Thus \eqref{eq:class6-last-gcd} completes the well-formedness
conditions in each case.

Using $x,y,z,w$ for the coordinates of weights ${a_0},{a_1},{a_2},{a_3}$, respectively,
quasi-smooth representatives of the four cases are
\[
\begin{array}{ll}
 \mathrm{I}:&xw^2+yz^2+y^mw+x^nz=0,\\
 \mathrm{II}:&xw^2+yz^2+y^mw+x^n=0,\\
 \mathrm{III}:&xw^2+yz^2+y^m+x^nz=0,\\
 \mathrm{IV}:&xw^2+yz^2+y^m+x^n=0.
\end{array}
\]
For Case~I, a common zero of the four partial derivatives with any
coordinate zero is the origin. If all coordinates were nonzero, put
$U=xw^2$, $V=yz^2$, $W=x^nz$, and $Z=y^mw$. Multiplying the
derivatives by their respective variables gives
\[
 U+nW=0,\quad V+mZ=0,\quad 2V+W=0,\quad 2U+Z=0.
\]
It follows that $(1-4mn)U=0$, a contradiction.
In Case~II, the $z$-derivative gives $yz=0$; if $y=0$, the other
derivatives force $z=x=w=0$, while $z=0$ and $y\ne0$ force $w=0$
and contradict the $w$-derivative. The proof for Case~III is the same
with the two chains interchanged: the $w$-derivative gives $xw=0$,
and the other derivatives force the origin. In Case~IV, the derivative
equations for $(x,w)$ and $(y,z)$ separately force both pairs to vanish.
This proves quasi-smoothness of all four representatives and completes
the numerical classification of Class~6. For arbitrary coefficients
in \eqref{eq:class6-normal-form}, we continue to restrict to the
quasi-smooth members.
\section{Unequal weights in Classes 1--3}\label{sec:unequal}
In this section we study K-unstable singular del Pezzo surfaces. Let $S\subset\PP(a_0,a_1,a_2,a_3)$ be a quasi-smooth well-formed hypersurface of degree $d$ such that $d=a_2 + a_3$ and $a_2<a_3$. In this section only the inequality $a_2<a_3$ is imposed; the other two weights need not be smaller than $a_2$. We use the following notations for convenience:
\begin{equation*}
  \PP(a_0,a_1,a_2,a_3) \cong \Proj(\CC[x,y,z,w])
\end{equation*}
where $\wt(x)=a_0$, $\wt(y)=a_1$, $\wt(z) = a_2$ and $\wt(w)=a_3$. By a suitable coordinate change we can assume that $S$ is defined by a quasihomogeneous polynomial
\begin{equation*}
  wz + f(x,y) = 0,
\end{equation*}
where $f(x,y)$ in variables $x$ and $y$ is a quasihomogeneous polynomial of degree $d$. The hypersurface $S$ is singular at the point $\msp_w = (0:0:0:1)$ with type $\frac{1}{a_3}(a_0, a_1)$. We set $g = \gcd(a_0, a_1)$.

\begin{lemma}\label{sec4:negative beta}
  There is a prime divisor $E$ over $S$ such that $\beta(E) < 0$.
\end{lemma}

\begin{proof}
  Since $S$ is quasi-smooth we can see that $f(x,y)$ is represented by one of the following:
  \begin{equation*}
    f(x, y)=
    \begin{dcases}
        \prod_{l=1}^n (x^{b_1} + \xi_l y^{b_0}) \ \textrm{with} \ n = \frac{(a_2 + a_3)g}{a_0a_1},\\
        x\prod_{l=1}^n (x^{b_1} + \xi_l y^{b_0}) \ \textrm{with} \ n = \frac{(a_2 + a_3 - a_0)g}{a_0a_1},\\
        y\prod_{l=1}^n (x^{b_1} + \xi_l y^{b_0}) \ \textrm{with} \ n = \frac{(a_2 + a_3 - a_1)g}{a_0a_1},\\
        xy\prod_{l=1}^n (x^{b_1} + \xi_l y^{b_0}) \ \textrm{with} \ n = \frac{(a_2 + a_3 - a_0 - a_1)g}{a_0a_1}
    \end{dcases}
  \end{equation*}
  where $b_0 = \frac{a_0}{g}$ and $b_1 = \frac{a_1}{g}$ and $\xi_l\in\CC^\times$ are pairwise distinct. Let $H_z$ be the hyperplane section defined by $z = 0$.
  Then the hyperplane section $H_z$ with respect to $f(x,y)$ is one of the following:
  \begin{equation*}
      H_z = 
      \begin{dcases}
          \sum_{l=1}^n R_l, \\
          L_{xz} + \sum_{l=1}^n R_l, \\
          L_{yz} + \sum_{l=1}^n R_l, \\
          L_{xz} + L_{yz} + \sum_{l=1}^n R_l,
      \end{dcases}
  \end{equation*}
  where $L_{xz}$, $L_{yz}$ and $R_l$ be the curves defined by
  $x = z = 0$, $y = z = 0$ and $z = x^{b_1} + \xi_l y^{b_0} = 0$, respectively. We have the following intersection numbers:
  \begin{align*}
    H_z\cdot L_{xz} &= \frac{a_2}{a_1 a_3},& L_{xz}\cdot R_i &= \frac{b_0}{a_3},& L_{xz}^2 &= \frac{a_0 - a_3}{a_1 a_3},\\
    H_z\cdot L_{yz} &= \frac{a_2}{a_0 a_3},& L_{yz}\cdot R_i &= \frac{b_1}{a_3},& L_{yz}^2 &= \frac{a_1 - a_3}{a_0a_3},\\
    H_z\cdot R_i &= \frac{a_2}{a_3g},& R_i\cdot R_j &= \frac{b_0 b_1}{a_3},& R_i^2 &= -\frac{1}{g} + \frac{b_0 b_1}{a_3},\\
    L_{xz}\cdot L_{yz} &= \frac{1}{a_3},
  \end{align*}
where $i\neq j$. 

Let $\pi\colon Y \to S$ be the weighted blow-up at the point $\msp_w$ with weights $\wt(x) = b_0$ and $\wt(y) = b_1$. Then we have 
\begin{equation*}
  \begin{split}
    \pi^*(R_l) &= \widetilde{R}_l + \frac{b_0 b_1}{a_3}E,\\
    \pi^*(L_{xz}) &= \widetilde{L}_{xz} + \frac{b_0}{a_3}E,\\
    \pi^*(L_{yz}) &= \widetilde{L}_{yz} + \frac{b_1}{a_3}E,
  \end{split}
\end{equation*}
where $E$ is the $\pi$-exceptional and $\widetilde{R}_l$, $\widetilde{L}_{xz}$ and $\widetilde{L}_{yz}$ are the strict transforms of $R_l$, $L_{xz}$ and $L_{yz}$, respectively. We also have the following intersection numbers:
\begin{align*}
  E^2 &= -\frac{a_3}{b_0 b_1}, & \widetilde{R}_l^2 &= -\frac{1}{g}, & \widetilde{R}_l\cdot \widetilde{R}_m &= 0, & \widetilde{R}_l\cdot E &= 1,\\
  \widetilde{L}_{xz}^2 &= -\frac{1}{a_1}, & \widetilde{L}_{yz}^2 &= -\frac{1}{a_0}, & \widetilde{L}_{xz}\cdot \widetilde{R}_l &= 0, & \widetilde{L}_{yz}\cdot \widetilde{R}_l &= 0, \\
  \widetilde{L}_{xz}\cdot \widetilde{L}_{yz} &= 0, &\widetilde{L}_{xz}\cdot E &= \frac{1}{b_1}, & \widetilde{L}_{yz}\cdot E &= \frac{1}{b_0},
\end{align*}
where $l\neq m$. We consider the following:
\begin{equation*}
    \pi^*(-K_S) - \lambda E \equiv \frac{a_0 + a_1}{a_2}\widetilde{H}_z + \left(\frac{(a_0 + a_1)d}{a_2 a_3g} - \lambda\right)E,
\end{equation*}
where $\lambda\ge0$ and $\widetilde H_z$ is the strict transform of $H_z$.
The ray $(b_0,b_1)/a_3$ is primitive in the quotient lattice:
$\gcd(g,a_3)=1$ by well-formedness. Put
\[
 M=g\widetilde H_z+E,\qquad
 t=\frac{a_0+a_1}{ga_3},\qquad
 T=\frac{(a_0+a_1)d}{ga_2a_3}.
\]
The displayed intersections show that $M$ has intersection zero with
every component of $\widetilde H_z$ and positive intersection with
$E$. It is effective, so it also has nonnegative intersection with
every other curve. Thus $M$ is nef. At $\lambda=t$ the divisor in
question equals $(T-t)M$, so it is nef for $0\le\lambda\le t$ by
convexity. For $t\le\lambda\le T$, subtracting a nonnegative multiple
of $\widetilde H_z$ gives the positive part $(T-\lambda)M$; the
components of the negative part are disjoint and have negative
self-intersection. Finally, intersection with $M$ is negative for
$\lambda>T$, whereas the divisor at $T$ is effective. Hence
$\tau(E)=T$.

We set
\begin{equation*}
  P(\lambda) = 
  \begin{dcases}
    \frac{a_0 + a_1}{a_2}\widetilde{H}_z + \left(\frac{(a_0 + a_1)d}{a_2 a_3g} - \lambda\right)E & \text{if~} \lambda \leq \frac{a_0+a_1}{a_3g},\\
    \left(\frac{(a_0 + a_1)d}{a_2 a_3g} - \lambda\right)(g\widetilde{H}_z + E) & \text{if~} \frac{a_0+a_1}{a_3g}\leq \lambda \leq \tau(E)
  \end{dcases}
\end{equation*}
which is the positive part of the Zariski decomposition of the divisor $\frac{a_0 + a_1}{a_2}\widetilde{H}_z + \left(\frac{(a_0 + a_1)d}{a_2 a_3g} - \lambda\right)E$. Then we have
\begin{equation*}
  \vol(\pi^*(-K_S)-\lambda E) = 
  \begin{dcases}
    \frac{(a_0+a_1)^2d}{a_0a_1a_2a_3} - \frac{a_3}{b_0b_1}\lambda^2 & \text{if~} \lambda \leq \frac{a_0+a_1}{a_3g},\\
    \left(\frac{(a_0 + a_1)d}{a_2 a_3g} - \lambda\right)^2\frac{g^2a_2}{a_0a_1}& \text{if~} \frac{a_0+a_1}{a_3g}\leq \lambda \leq \tau(E).
  \end{dcases}
\end{equation*}
From this we can obtain the S-invariant
\begin{equation*}
  S(E) = \frac{a_0+a_1}{ga_3} - \frac{(a_0+a_1)a_2}{3dga_3} + \frac{(a_0+a_1)a_3}{3dga_2}.
\end{equation*}
The log discrepancy of $E$ is $A(E) = \frac{b_0+b_1}{a_3}$. Then
\begin{equation*}
  \beta(E) = \frac{(a_0+a_1)a_2}{3dga_3} - \frac{(a_0+a_1)a_3}{3dga_2} < 0.
\end{equation*}
\end{proof}

By Theorem~\ref{beta invariant} and Lemma~\ref{sec4:negative beta} we obtain the following lemma:

\begin{lemma}\label{lem:unstable-unequal}
  Let $S\subset\PP(a_0, a_1, a_2, a_3)$ be a quasi-smooth well-formed hypersurface of degree $a_2 + a_3$ such that $a_2<a_3$. Then $S$ is K-unstable.
\end{lemma}

For a quasi-smooth well-formed hypersurface $S$ in Class 1 to find an effective prime divisor $E$ over $S$ such that $\beta(E) < 0$ we only assume that $d = a_2 + a_3$ and $a_2 < a_3$. The assumptions do not consider any relationship between $a_0, a_1$ and $a_2$. Thus for a quasi-smooth well-formed hypersurface $S$ in Class 2 or 3 we can find an effective prime divisor $E$ over $S$ such that $\beta(E) < 0$ after permuting the chosen pair $(a_1,a_3)$ or $(a_0,a_3)$ into the last two positions and applying Lemma \ref{sec4:negative beta}.

\begin{lemma}\label{lem:class23-unstable}
  Let $S$ be a quasi-smooth well-formed hypersurface in Class 2 or 3. Then there is an effective prime divisor $E$ over $S$ such that $\beta(E) < 0$, that is, $S$ is K-unstable.
\end{lemma}

\section{K-instability in Classes 4 and 5}\label{sec:instability45}
In this section we establish K-instability for several subfamilies in Classes 4 and 5. Sharper bounds for $T_2$ and $T_5$ appear in Sections~\ref{sec:t2} and~\ref{sec:t5}. In this section we use the following notation for convenience:
\begin{equation*}
  S\subset \PP(a_0,a_1,a_2,a_3)_{x_0,x_1,x_2,x_3}.
\end{equation*}
\subsection{\texorpdfstring{The quintuple $T_2$ in Class 4}{The quintuple T2 in Class 4}}
Let $S$ be a quasi-smooth and well-formed member of the quintuple $T_2 = (2b_0, 2b_1, b_0 - b_1 + nb_0b_1, b_0 + nb_0b_1, 2b_0 + 2nb_0b_1)$, where $n$ is a positive integer, $b_0$ is an odd integer, $b_1$ is an even integer and $\gcd(b_0, b_1) = 1$. We have
\begin{equation*}
  -K_S \equiv \frac{2b_0 + b_1}{2b_0}H_{x_0},
\end{equation*}
where $H_{x_0}$ is the hyperplane section cut out by $x_0=0$. Hence 
\begin{equation*}
  \alpha(S)\leq \lct\left(S, \frac{2b_0 + b_1}{2b_0}H_{x_0}\right) \leq \frac{2b_0}{2b_0 + b_1}.
\end{equation*}
By the inequalities (\ref{alpha and delta inequalities}) in Section \ref{sec2:deltainvariant part}, if $\frac{2b_0}{2b_0 + b_1} < \frac{1}{3}$ then $\delta(S) < 1$.
\begin{lemma}
  If $4b_0 < b_1$ then $S$ is K-unstable.
\end{lemma}

The same conclusion holds when $4b_0=b_1$.
\begin{lemma}\label{4b_0-b_1:Lemma}
If $4b_0=b_1$, then $S$ is K-unstable.
\end{lemma}
\begin{proof}
The third weight is $a_2=b_0-b_1+nb_0b_1$.
Proposition~\ref{prop:t2-upper} gives
\[
 \delta(S)\le\frac{6b_0a_2}{(2b_0+b_1)(b_0+a_2)}
 =\frac{a_2}{b_0+a_2}<1.
\]
\end{proof}

\subsection{\texorpdfstring{The quintuple $T_5$ in Class 5}{The quintuple T5 in Class 5}}
Let $S$ be a quasi-smooth and well-formed member of the quintuple $T_5 = (2b_0, 2b_1, b_1 - b_0 + nb_0b_1, b_1 + nb_0b_1, 2b_1 + 2nb_0b_1)$, where $n$ is a positive integer, $b_1$ is an odd integer, $b_0$ is an even integer and $\gcd(b_0, b_1) = 1$. We have
\begin{equation*}
  -K_S \equiv \frac{b_0 + 2b_1}{2b_0}H_{x_0},
\end{equation*}
where $H_{x_0}$ is the hyperplane section cut out by $x_0=0$. Hence 
\begin{equation*}
  \alpha(S)\leq \lct\left(S, \frac{b_0 + 2b_1}{2b_0}H_{x_0}\right) \leq \frac{2b_0}{b_0 + 2b_1}.
\end{equation*}
By the inequalities (\ref{alpha and delta inequalities}), if $\frac{2b_0}{b_0 + 2b_1} < \frac{1}{3}$ then $\delta(S) < 1$.
\begin{lemma}
  If $5b_0 < 2b_1$ then $S$ is K-unstable.
\end{lemma}

The same conclusion holds when $5b_0=2b_1$.
\begin{lemma}\label{lem:t5-boundary}
If $5b_0=2b_1$, then $S$ is K-unstable.
\end{lemma}
\begin{proof}
Write $N=nb_0+1$. Proposition~\ref{prop:t5-upper} gives
\[
 \delta(S)\le
 \frac{3b_0b_1(N+2)}{(b_0+2b_1)(b_1N+b_0)}
 =\frac{5(N+2)}{2(5N+2)}<1,
\]
since $b_0$ is a positive even integer and hence $N\ge3$.
\end{proof}

\subsection{\texorpdfstring{The quintuples $T_3$ and $T_4$ in Class 5}{The quintuples T3 and T4 in Class 5}}
Let $S$ be a quasi-smooth and well-formed member of the quintuple $T_3 = (2, a_1, (n+1)a_1 - 1, (n+1)a_1, 2(n+1)a_1)$. By a suitable coordinate change we can assume that $S$ is given by a quasihomogeneous polynomial
\begin{equation*}
  x_3^2 + x_2^2x_0 + \prod_{i=1}^{n+1} (x_1^{2} + \xi_i x_0^{a_1}) = 0.
\end{equation*}
where $\xi_i$ are pairwise distinct nonzero constants, as required by quasi-smoothness.
\begin{lemma}
  If $a_1\geq 5$ then $S$ is K-unstable.
\end{lemma}

\begin{proof}
  Let $H_{x_0}$ be the hyperplane section given by $x_0 = 0$. Then it is isomorphic to the hypersurface in $\PP(a_1, (n+1)a_1 - 1, (n+1)a_1)$ given by a quasihomogeneous polynomial 
\begin{equation*}
  x_3^2 + x_1^{2(n+1)} = 0
\end{equation*}
of degree $2(n+1)a_1$. It implies that $\lct(S, H_{x_0}) = \frac{n+2}{2(n+1)}$. By the inequality (\ref{alpha and delta inequalities}) in Section \ref{sec2:deltainvariant part}, we have
\begin{equation*}
  \delta(S)\leq 3\alpha(S)\leq \frac{3(n + 2)}{(1 + a_1)(n + 1)}.
\end{equation*}
Then $\delta(S) < 1$. Therefore by Theorem \ref{delta and k-stable}, $S$ is K-unstable.
\end{proof}

\begin{lemma}
  If $a_1 = 3$ then $S$ is K-unstable.
\end{lemma}

\begin{proof}
  Let $\pi\colon Y\to S$ be the weighted blow-up at the point $\msp_{2} = (0:0:1:0)$ with primitive ray $(1,n+1)/(3n+2)$ in the quotient lattice of the local coordinates $(x_1,x_3)$.
  
  We have 
  \begin{equation*}
    H_{x_0} = L_1 + L_2
  \end{equation*}
  where $L_1$ and $L_2$ are the curves given by $x_3 + ix_1^{n+1} = 0$ and $x_3 - ix_1^{n+1} = 0$, respectively. 
  Then we have
  \begin{equation*}
    \pi^*(L_i) = \widetilde{L}_i + \frac{n + 1}{3n + 2}E
  \end{equation*}
  with $i = 1, 2$ where $E$ is the exceptional divisor of $\pi$. We have the following intersection numbers:
  \begin{align*}
    L_1\cdot L_2 &= \frac{n + 1}{3n + 2},& L_1^2 = L_2^2 &= -\frac{3n + 1}{9n + 6},& -K_S\cdot L_i &= \frac{4}{9n + 6},\\[5pt]
    \widetilde{L}_1\cdot \widetilde{L}_2 &= 0,& \widetilde{L}_1^2 = \widetilde{L}_2^2 &= -\frac{2}{3},& E^2 &= -\frac{3n+2}{n+1},\\[5pt]
    \widetilde{L}_1\cdot E &= \widetilde{L}_2\cdot E = 1.
  \end{align*}
  We consider
  \begin{equation*}
    \pi^*(-K_S) - uE \equiv 2\widetilde{L}_1 + 2\widetilde{L}_2 + \left(\frac{4n + 4}{3n + 2} - u\right)E.
  \end{equation*}
  The effective divisor $M=\frac32(\widetilde L_1+\widetilde L_2)+E$
is nef: it has intersection zero with each $\widetilde L_i$, positive
intersection with $E$, and nonnegative intersection with every other
curve. Intersecting with $M$ proves that the pseudoeffective threshold
is $\tau(E)=\frac{4n+4}{3n+2}$. The same calculation proves nefness
of the positive parts below. Then the positive part of the Zariski decomposition of the above equation is 
  \begin{equation*}
    P(u) \equiv
    \begin{dcases}
      \pi^*(-K_S) - uE &\textrm{for~} u\leq \frac{4}{9n + 6} \\[5pt]
      \left(\frac{4n + 4}{3n + 2} - u\right)\left(\frac{3}{2}\widetilde{L}_1 + \frac{3}{2}\widetilde{L}_2 + E\right) &  \textrm{for~} \frac{4}{9n + 6}\leq u\leq \tau(E).
    \end{dcases}
  \end{equation*}
  We have the S-invariant
  \begin{multline*}
    S(E)= \frac{1}{\vol(-K_S)}\int_0^{\tau(E)} \vol(\pi^*(-K_S) - uE) \dd u \\[5pt]
    = \frac{9n+6}{16}\left(\int_0^{\frac{4}{9n+6}}\frac{16}{9n + 6} - \frac{3n + 2}{n + 1}u^2 \dd u
    + \int_{\frac{4}{9n+6}}^{\tau(E)}\frac{1}{n+1}\left(\frac{4n + 4}{3n + 2} - u\right)^2 \dd u \right)\\[5pt] 
    = \frac{12n + 16}{27n + 18}
  \end{multline*}
  The log discrepancy of $E$ is $A(E) = \frac{n+2}{3n+2}$.
  Therefore we have
  \begin{equation*}
    \delta(S)\leq \frac{A(E)}{S(E)} = \frac{9n + 18}{12n + 16} < 1.
  \end{equation*}
  By Theorem \ref{delta and k-stable} $S$ is K-unstable.
\end{proof}

Next, let $S$ be a quasi-smooth and well-formed member of the quintuple $T_4 = (2, a_1, (n+1)a_1 - 2, (n+1)a_1 - 1, 2(n+1)a_1 - 2)$. By a suitable coordinate change, we can assume that $S$ is given by a quasihomogeneous polynomial
\begin{equation*}
  x_3^2 + x_2^2x_0 + x_2x_1^{n+1} + x_0f(x_0, x_1, x_2) = 0,
\end{equation*}
where $f(x_0,x_1,x_2)$ is a quasihomogeneous polynomial of degree $2(n+1)a_1 - 4$. Let $H_{x_0}$ be the hyperplane section given by $x_0 = 0$. Then it is isomorphic to the hypersurface in $\PP(a_1, (n+1)a_1 - 2, (n+1)a_1 - 1)$ given by a quasihomogeneous polynomial 
\begin{equation*}
  x_3^2 + x_2x_1^{n+1} = 0
\end{equation*}
of degree $2(n+1)a_1-2$. It implies that $\lct(S, H_{x_0}) = \frac{n+3}{2(n+1)}$. By the inequality (\ref{alpha and delta inequalities}) we have
\begin{equation*}
  \delta(S)\leq 3\alpha(S)\leq \frac{3(n + 3)}{(1 + a_1)(n + 1)}.
\end{equation*}
From this inequality we obtain the following lemma.
\begin{lemma}
  If $a_1\geq 5$ and the quintuple is different from $(2,5,8,9,18)$, then $S$ is K-unstable.
\end{lemma}

The exceptional tuple in the preceding estimate is also K-unstable.

\begin{lemma}\label{lem:s18-unstable}
Every quasi-smooth well-formed hypersurface
$S_{18}\subset\PP(2,5,8,9)$ is K-unstable. More precisely,
$\delta(S)\le5/6$.
\end{lemma}

\begin{proof}
Write $(x,y,z,w)=(x_0,x_1,x_2,x_3)$. At $p_z$ the quotient type
is $\frac18(5,1)$ in the local coordinates $(y,w)$, and $H_x$ has
equation $w^2+y^2=0$ to lowest order on the uniformizing cover. Extract the
primitive ray $(1,1)/4=(2,2)/8$, and write $E$ for the exceptional
curve and $R$ for the strict transform of $H_x$. The two local
branches are interchanged by the quotient action. One computes
\[
 A_S(E)=\tfrac12,\quad E^2=-2,\quad R^2=-\tfrac25,
 \quad R\cdot E=1,\quad (-K_S)^2=\tfrac9{10}.
\]
Moreover,
\[
 \pi^*(-K_S)-uE\equiv3R+(\tfrac32-u)E.
\]
The divisor $M=E+\frac52R$ is effective and nef, with
$M\cdot R=0$ and $M^2=1/2$. It certifies the threshold
$\tau(E)=3/2$. The positive parts are
\[
 P(u)=
 \begin{cases}
 \pi^*(-K_S)-uE,&0\le u\le3/10,\\
 (3/2-u)M,&3/10\le u\le3/2.
 \end{cases}
\]
Consequently,
\[
 S(E)=\frac{10}{9}\left(
  \int_0^{3/10}(\tfrac9{10}-2u^2)\,\dd u
  +\frac12\int_{3/10}^{3/2}(\tfrac32-u)^2\,\dd u\right)
 =\frac35.
\]
Thus $\delta(S)\le A_S(E)/S(E)=5/6$.
\end{proof}

Finally, we consider the case $a_1 = 3$. Then $S$ is a quasi-smooth and well-formed member of the quintuple $(2, 3, 3n + 1, 3n + 2, 6n + 4)$, where $n$ is a positive integer. Let $\pi\colon Y\to S$ be the weighted blow-up at $\msp_{x_2}$ with primitive ray $(2,n+1)/(3n+1)$ in the quotient lattice of the local coordinates $(x_1,x_3)$. Then we have
\begin{equation*}
    \pi^*(H_{x_0}) \equiv \widetilde{H}_{x_0} + \frac{2n + 2}{3n + 1}E
\end{equation*}
where $E$ is the exceptional divisor of $\pi$.

We have the following intersection numbers:
\begin{equation*}
    H_{x_0}^2 = \frac{4}{9n + 3},\qquad \widetilde{H}_{x_0}^2 = -\frac{2}{3},\qquad \widetilde{H}_{x_0}\cdot E = 1,\qquad (-K_S)^2 = \frac{16}{9n + 3}.
\end{equation*}

We consider
\begin{equation*}
  \pi^*(-K_S) - uE \equiv 2\widetilde{H}_{x_0} + \left(\frac{4n+4}{3n+1} - u\right)E.
\end{equation*}
The effective divisor $M=\frac32\widetilde H_{x_0}+E$ is nef:
it has intersection zero with $\widetilde H_{x_0}$ and positive
intersection with $E$. It follows by intersecting with $M$ that
$\tau(E)=\frac{4n+4}{3n+1}$; nefness of the stated positive parts
follows from the same calculation. Then the positive part of the Zariski decomposition of the above equation is 
\begin{equation*}
  P(u) = 
  \begin{dcases}
      \pi^*(-K_S) - uE & \textrm{for~} u\leq \frac{8}{9n + 3},\\[5pt]
      \left(\frac{4n+4}{3n+1} - u\right) \left(\frac{3}{2}\widetilde{H}_{x_0} + E\right) & \textrm{for~} \frac{8}{9n + 3}\leq u\leq \tau(E).
  \end{dcases}
\end{equation*}
Then we have
\begin{multline*}
  S(E) = \frac{1}{(-K_S)^2}\int_0^{\tau(E)} \vol(\pi^*(-K_S) - uE) \dd u\\[5pt]
  = \frac{9n+3}{16}\left(\int_0^{\frac{8}{9n + 3}} \frac{16}{9n + 3} - \frac{3n+1}{2n+2}u^2\dd u
  + \int_{\frac{8}{9n + 3}}^{\tau(E)} \frac{1}{n+1}\left(\frac{4n+4}{3n+1} - u\right)^2 \dd u \right)\\[5pt] 
  = \frac{4(3n + 5)}{9(3n + 1)}.
\end{multline*}
Since the log discrepancy $A(E)$ of $E$ is $\frac{n+3}{3n+1}$ we obtain
\begin{equation*}
  \delta(S)\leq \frac{A(E)}{S(E)} = \frac{9n + 27}{12n + 20}.
\end{equation*}
For integral $n>2$ the last expression is strictly less than $1$. By Theorem \ref{delta and k-stable} we obtain the following lemma:
\begin{lemma}\label{lem:t4-large-n}
  If $a_1 = 3$ and $n>2$ then $S$ is K-unstable.
\end{lemma}

\section{K-polystable and strictly K-semistable surfaces}
\label{c1:equal-weights-section}

We determine the stability of every quasi-smooth, well-formed hypersurface
\[
 S=S_{2n}\subset\PP(a,b,n,n)_{x,y,z,w},\qquad 1\le a\le b\le n.
\]
No generality assumption on the defining polynomial is imposed.

\begin{theorem}\label{c1:equal-weight-classification}
Let $S$ be as above.
\begin{enumerate}
\item If $(a,b)=(1,1)$, then $S$ is K-polystable.
\item If $(a,b)=(1,2)$, then $n\ge3$ is odd and every such $S$ is
strictly K-semistable.
\item In all other cases, $S$ is K-polystable if
\begin{equation}\label{c1:equal-weight-criterion}
 6an>(a+b)(a+2n),
\end{equation}
and K-unstable if the reverse strict inequality holds.
Equality cannot occur for an admissible hypersurface in this case.
\end{enumerate}
None of the K-polystable surfaces in this theorem is K-stable.
\end{theorem}

Put $H=\mathcal O_S(1)$ and $I=a+b$, so that
\[
 -K_S\sim_{\QQ}IH,\qquad H^2=\frac2{abn}.
\]
Well-formedness gives
\begin{equation}\label{c1:equal-weight-gcd}
 \gcd(a,n)=\gcd(b,n)=1,\qquad
 g:=\gcd(a,b)\mid2.
\end{equation}
Indeed $g\mid2n$ and $\gcd(g,n)=1$. If $n>1$, then $a,b<n$.

\subsection{The normal form and invariant divisors}

After a change of coordinates, the equation is
\begin{equation}\label{c1:equal-weight-normal-form}
 zw+f(x,y)=0.
\end{equation}
For $n>1$, quasi-smoothness along $\{x=y=0\}$ forces the quadratic
form in $z,w$ to have rank two; its linear terms can then be removed.
When $n=1$, the surface is a smooth quadric and the same normal form
follows from a linear change of all four coordinates.
Quasi-smoothness is equivalent to $f_x=f_y=0$ having no nonzero
solution. Consequently, after multiplying by a nonzero constant,
\begin{equation}\label{c1:equal-weight-factorization}
 f=x^{\epsilon_x}y^{\epsilon_y}
       \prod_{i=1}^{N}(y^{a/g}-\xi_i x^{b/g}),
 \qquad \epsilon_x,\epsilon_y\in\{0,1\},
\end{equation}
where the $\xi_i\in\CC^*$ are distinct and
\[
 q:=\frac{ab}{g},\qquad
 2n=\epsilon_xa+\epsilon_yb+Nq.
\]
In particular,
\begin{equation}\label{c1:axis-occurrence}
 \epsilon_x=0\Longrightarrow b\mid2n\Longrightarrow b\le2,
 \qquad
 \epsilon_y=0\Longrightarrow a\le2.
\end{equation}
The factors in \eqref{c1:equal-weight-factorization} describe all zeros
of $f$ on $\PP(a,b)$.

Let $G\subset\operatorname{Aut}(S)$ be generated by
\[
 \phi_\lambda(x:y:z:w)=(x:y:\lambda z:\lambda^{-1}w),
 \qquad
 \psi(x:y:z:w)=(x:y:w:z).
\]
It is the image of $\CC^*\rtimes\boldsymbol\mu_2$, where the
involution acts on $\CC^*$ by inversion. Its kernel is finite,
so $G$ is reductive.

\begin{lemma}\label{c1:invariant-divisors}
The $G$-invariant prime curves on $S$ are precisely the following:
\begin{enumerate}
\item the prime curves cut out by
$y^{a/g}-\lambda x^{b/g}=0$ with
$\lambda\in\CC^*\setminus\{\xi_1,\ldots,\xi_N\}$, of class $qH$;
\item $H_x$ if $\epsilon_x=0$, of class $aH$;
\item $H_y$ if $\epsilon_y=0$, of class $bH$.
\end{enumerate}
Every exceptional $G$-invariant prime divisor over $S$ is the exceptional
divisor of the normalized ordinary blowup of one of the points
\[
 p\in S\cap\{z=w=0\}.
\]
At such a point the local surface has type $\frac1r(1,1)$, with
$r=1$ denoting a smooth point, and the primitive extraction has
values $1/r,1/r$ on the uniformizing coordinates $z,w$.
\end{lemma}

\begin{proof}
The rational map $S\dashrightarrow\PP(a,b)$ given by $(x:y)$ is
constant on $\CC^*$-orbits. Its indeterminacy locus on $S$ consists
of $p_z,p_w$. The torus has no fixed curve. Thus an invariant prime
curve is a component of the closure of a fiber.
For a nonzero parameter not among the $\xi_i$, normalizing the binomial
in $x,y$ gives $x=s^{a/g}$, $y=c s^{b/g}$; the equation becomes
$zw+c's^{2n/g}=0$, with $c'\ne0$. This is irreducible.
The coordinate fibers are likewise irreducible when the corresponding
coordinate factor is absent from $f$. When a factor of $f$ vanishes,
the fiber has two components, given by $z=0$ and $w=0$, which are
exchanged by $\psi$. This proves the list of prime curves. In particular,
the reduced coordinate fibers must be used: the divisor of
$x^{b/g}$ or $y^{a/g}$ need not be prime or reduced.

The torus-fixed locus consists of $p_z,p_w$ and the zeros of $f$ on
$\{z=w=0\}$. Since $\psi$ exchanges $p_z,p_w$, the latter zeros
are exactly the $G$-fixed points. The factorization is reduced, so
$z,w$ are local coordinates on a uniformizing cover at every such
point. The stabilizer acts by the same character on both coordinates;
this character is faithful by \eqref{c1:equal-weight-gcd}. Hence the
singularity is $\frac1r(1,1)$.

Let $E_p$ be the exceptional curve of its normalized ordinary blowup.
This extraction is $G$-equivariant, and
$E_p\simeq\PP^1$ has homogeneous coordinates $[z:w]$.
The only torus-fixed points on $E_p$ are $[1:0]$ and $[0:1]$,
and $\psi$ exchanges them. Thus $E_p$ contains no $G$-fixed point.
If another exceptional $G$-invariant divisorial valuation had center
$p$ on $S$, its center on this extraction would have to be a
$G$-fixed point of $E_p$. This is impossible. Therefore $E_p$ is
the only such prime divisor over $p$, proving the assertion without
any assumption that an arbitrary invariant valuation is monomial.
\end{proof}

For a prime curve $C\sim_{\QQ}e'H$ in the preceding list,
\begin{equation}\label{c1:prime-curve-beta}
 S(C)=\frac{I}{3e'},\qquad \beta(C)=1-\frac{I}{3e'}.
\end{equation}
For $e'=q$ this is positive: by \eqref{c1:equal-weight-gcd},
$g(1/a+1/b)\le2$. For $C=H_y$ it is positive since $a\le b$.
The curve $H_x$ can occur only if $b\le2$; its beta invariant is
positive for $(a,b)=(1,1),(2,2)$, and is zero for $(a,b)=(1,2)$.

\subsection{The exceptional beta invariants}

At a zero $p$ of $f$, let $D_p=L+R$ be its reduced fiber, where
$\psi$ exchanges $L,R$, and write $D_p\sim_{\QQ}eH$. The possibilities are
\[
\begin{array}{c|c|c|c}
 p&\text{condition}&r&e\\ \hline
 p_x&\epsilon_y=1&a&b\\
 p_y&\epsilon_x=1&b&a\\
 p_i&y^{a/g}-\xi_i x^{b/g}=0&g&q.
\end{array}
\]
Thus $re=ab$ in every row. Also $e<2n$. For coordinate fibers this
follows from $e\le n$. If $e=q$, equality would force
$N=1$ and $\epsilon_x=\epsilon_y=0$, hence $a,b\le2$ by
\eqref{c1:axis-occurrence}; then $q\le2<2n$, a contradiction
(and $q=1<2$ when $n=1$).

\begin{lemma}\label{c1:exceptional-beta}
For the exceptional divisor $E_p$ of Lemma~\ref{c1:invariant-divisors},
\begin{equation}\label{c1:exceptional-beta-formula}
 \begin{aligned}
 A_S(E_p)&=\frac2r,\\
 S(E_p)&=\frac{I(e+2n)}{3abn},\\
 \beta(E_p)&=\frac{e(6n-I)-2nI}{3abn}.
 \end{aligned}
\end{equation}
\end{lemma}

\begin{proof}
Let $\pi:Y\to S$ be the extraction and use tildes for strict transforms.
The two components meet only at $p$, transversally on the uniformizing
cover. Consequently
\[
 H\cdot L=H\cdot R=\frac1{rn},\quad
 L\cdot R=\frac1r,\quad
 L^2=R^2=\frac{e-n}{rn}.
\]
The scalar quotient extraction gives
\[
 E_p^2=-r,\quad A_S(E_p)=\frac2r,\quad
 E_p\cdot\widetilde L=E_p\cdot\widetilde R=1,
\]
\[
 \widetilde L\cdot\widetilde R=0,\qquad
 \widetilde L^2=\widetilde R^2=\frac{e-2n}{rn}<0.
\]
Put
\[
 V=(-K_S)^2=\frac{2I^2}{abn},\quad
 t_0=\frac I{rn},\quad \tau=\frac{2I}{ab},\quad
 M=E_p+\frac{rn}{2n-e}(\widetilde L+\widetilde R).
\]
The identities
\[
 M\cdot\widetilde L=M\cdot\widetilde R=0,\qquad
 M^2=M\cdot E_p=\frac{ab}{2n-e}>0
\]
show that $M$ is nef: it is an effective combination of the three
displayed curves and intersects each of them nonnegatively.
Moreover
\[
 \pi^*(-K_S)-uE_p
 \equiv\frac I e(\widetilde L+\widetilde R)+(\tau-u)E_p.
\]
This divisor is nef for $0\le u\le t_0$, by interpolation between
$\pi^*(-K_S)$ and $(\tau-t_0)M$. For $t_0\le u\le\tau$ its
Zariski decomposition is
\[
 P(u)=(\tau-u)M,\qquad
 N(u)=\frac{rn(u-t_0)}{2n-e}(\widetilde L+\widetilde R).
\]
The support of $N(u)$ is negative definite and orthogonal to $P(u)$.
For $u>\tau$ the intersection with $M$ is negative, so $\tau$ is
the exact pseudoeffective threshold. Therefore
\[
 \operatorname{vol}(\pi^*(-K_S)-uE_p)=
 \begin{cases}
 V-ru^2,&0\le u\le t_0,\\
 \dfrac{ab}{2n-e}(\tau-u)^2,&t_0\le u\le\tau.
 \end{cases}
\]
Integrating and dividing by $V$ gives
$S(E_p)=I(e+2n)/(3abn)$; subtracting it from $2/r$, and using
$re=ab$, proves \eqref{c1:exceptional-beta-formula}.
\end{proof}

\subsection{The classification and the strictly semistable family}

\begin{proof}[Proof of Theorem~\ref{c1:equal-weight-classification}]
If $n=1$, then $a=b=1$ and $S\simeq\PP^1\times\PP^1$ is
K-polystable. Assume henceforth that $n>1$.

If $(a,b)=(1,1)$, every fixed point has $r=e=1$, and
\[
 \beta(E_p)=\frac{2(n-1)}{3n}>0.
\]
All invariant prime curves also have positive beta invariant.
Lemma~\ref{c1:invariant-divisors} and
Theorem~\ref{theorem:G-invaiant}, applied to the reductive group $G$,
prove K-polystability. This also recovers the quasi-smooth case
of \cite{LP22}.

If $(a,b)=(2,2)$, then $n\ge3$ is odd by well-formedness.
Every fixed point has $r=e=2$, and
\[
 \beta(E_p)=\frac{n-2}{3n}>0.
\]
Again all invariant prime curves have positive beta invariant,
so $S$ is K-polystable. In this case
$6an-I(a+2n)=4(n-2)>0$, as asserted.

Suppose next that $b>2$. By \eqref{c1:axis-occurrence},
$\epsilon_x=1$ and $p_y\in S$. The value $e=a$ at $p_y$ is
the smallest possible value of $e$, because $q\ge b\ge a$.
Since $6n-I>0$, formula \eqref{c1:exceptional-beta-formula} is
strictly increasing in $e$. All invariant prime curves have positive
beta invariant. Hence \eqref{c1:equal-weight-criterion} implies
positivity for every $G$-invariant prime divisor over $S$, and
Theorem~\ref{theorem:G-invaiant} gives K-polystability.
If the reverse inequality holds, $E_{p_y}$ has negative beta
invariant, proving K-instability.

Equality cannot occur. Indeed, reducing
$6an=(a+b)(a+2n)$ modulo $n$ and using $\gcd(a,n)=1$ gives
$n\mid a+b$. Since $0<a+b<2n$, it follows that $a+b=n$.
The equality now gives $5a=2n$, whence $a=2$, $n=5$, and $b=3$
by $\gcd(a,n)=1$. But every weighted binary form of degree $10$
with weights $(2,3)$ is divisible by $x^2$, contradicting
quasi-smoothness. This proves the claimed dichotomy for $b>2$.

It remains to treat $(a,b)=(1,2)$. Well-formedness gives odd
$n\ge3$. After normalizing the leading coefficient, the equation is
\begin{equation}\label{c1:one-two-equation}
 zw+\prod_{i=1}^n(y-\xi_i x^2)=0,
\end{equation}
where the $\xi_i\in\CC$ are distinct; one may also translate $y$
by a multiple of $x^2$ to arrange that none is zero.
Here $\epsilon_x=0$, so $p_y\notin S$, and every $G$-fixed point
is smooth with $e=2$. Formula \eqref{c1:exceptional-beta-formula}
gives $\beta(E_p)=(n-1)/n>0$. Among invariant prime curves,
$H_x$ has $\beta(H_x)=0$ and all the others have positive beta
invariant. The semistable part of
Theorem~\ref{theorem:G-invaiant} therefore proves K-semistability.

To prove that $S$ is not K-polystable, consider
\begin{equation}\label{c1:one-two-degeneration}
 \mathcal X_t:
 \quad zw+\prod_{i=1}^n(y-t^2\xi_i x^2)=0
 \quad\subset\PP(1,2,n,n)\times\mathbb A^1_t.
\end{equation}
The action
\[
 \lambda\cdot(t,x,y,z,w)=(\lambda t,\lambda^{-1}x,y,z,w)
\]
makes this a test configuration, trivialized over $t\ne0$ by
$x'=tx$. Its central fiber is
\[
 X_0=\{zw+y^n=0\}\subset\PP(1,2,n,n).
\]
Up to rescaling $w$, its graded ring is
\[
 \CC[X,U,V]^{\boldsymbol\mu_n}
 =\CC[X,UV,U^n,V^n],
\]
where $\zeta\in\boldsymbol\mu_n$ acts by
$(X,U,V)\mapsto(X,\zeta U,\zeta^{-1}V)$.
Thus $X_0\simeq\PP^2/\boldsymbol\mu_n$. Since $n$ is odd,
the quotient is quasi-\'etale, so $X_0$ is klt and K-polystable
by \cite[Corollary~4.13]{Z20}.

The total space of \eqref{c1:one-two-degeneration} is normal:
on its affine cone the singular locus is contained in
\[
 \{t=y=z=w=0\}\ \cup\ \{x=y=z=w=0\},
\]
which has codimension three, and the hypersurface is Cohen--Macaulay.
Relative adjunction gives $-K_{\mathcal X/\mathbb A^1}\sim_{\QQ}3H$.
The family is flat, and its klt central fiber and inversion of adjunction
show that it is a special test configuration.
It is the Rees test configuration of $\operatorname{ord}_{H_x}$:
the $x$-adic associated graded ring of the homogeneous coordinate
ring of $S$ is $\CC[x,y,z,w]/(zw+y^n)$, which is normal.
Since $H_x$ is prime and
\[
 A_S(H_x)=1,\qquad S(H_x)=\frac{I}{3a}=1,
\]
the Donaldson--Futaki invariant is zero by the divisorial formula
\cite{F19}. One can also check the normalization directly. The central
Hilbert series and the series for total $x$-degree are
\[
 \mathcal H(s)=\frac{1-s^{2n}}{(1-s)(1-s^2)(1-s^n)^2},\qquad
 \mathcal W(s)=\frac{s}{1-s}\mathcal H(s).
\]
For the action of weight $-1$ on $x$, the Hilbert and weight
coefficients are
\[
 (a_0,a_1)=\left(\frac1{2n},\frac3{2n}\right),\qquad
 (b_0,b_1)=\left(-\frac1{6n},-\frac1{2n}\right).
\]
Thus $a_1b_0-a_0b_1=0$, and passing to any Cartier multiple
of $-K=3H$ preserves this equality.
Finally, $S$ has exactly two singular points, $p_z,p_w$,
whereas $X_0$ has the additional $A_{n-1}$ singularity at $p_x$.
The test configuration is therefore not a product. Hence $S$ is
strictly K-semistable.

In every case the displayed torus acts nontrivially on $S$.
Thus a K-polystable surface in the theorem has positive-dimensional
automorphism group and is not K-stable.
\end{proof}

\begin{remark}
\phantomsection\label{rem:index-three-correction}
Theorem~\ref{c1:equal-weight-classification}\textup{(2)} corrects the assertion
in~\cite{KNW23} that the members of family~$1^{\dagger}$ are K-polystable.
In the pencil generated by $x^2$ and $y$, the
member cut out by $x^2$ is $2H_x$, where $H_x=(x=0)|_S$ is a
$G$-invariant prime divisor. The calculation in~\cite{KNW23} applies to prime members of degree two. For $H_x$,
we have $-K_S\sim_{\QQ}3H_x$, and hence
\[
  \beta(H_x)=1-\int_0^3(1-u/3)^2\,du=0.
\]
The associated special test configuration
\eqref{c1:one-two-degeneration} is nonproduct and has zero
Donaldson--Futaki invariant. Thus every quasi-smooth hypersurface
$S_{2n}\subset\PP(1,2,n,n)$ with $n\ge3$ odd is strictly
K-semistable and admits no orbifold K\"ahler--Einstein metric.
Consequently, this family should be omitted from the
K\"ahler--Einstein cases listed in~\cite{KNW23}.
\end{remark}

\begin{remark}\label{c1:two-odd-branch}
The coordinate factors in \eqref{c1:equal-weight-factorization} cannot
in general both be imposed. For example, if $a=2$ and $b>2$ is odd,
then quasi-smoothness and parity force
\[
 f=x\prod_{i=1}^{N}(y^2-\xi_i x^b),\qquad
 n=Nb+1,\qquad N\ge2\text{ even}.
\]
In this branch $p_x\notin S$ and $H_y$ is prime of class $bH$;
the divisor of $y^2$ is $2H_y$ and is not a prime divisor.
For instance,
\[
 \{zw+xy^4+x^7=0\}\subset\PP(2,3,7,7)
\]
is quasi-smooth and well-formed, and is K-polystable because
$6\cdot2\cdot7=84>80=(2+3)(2+14)$.
In contrast, every quasi-smooth sextic in $\PP(1,2,3,3)$,
including $z^2+w^2+x^6+y^3=0$, is strictly K-semistable.
\end{remark}
\section{Stability thresholds in Classes 4--6}
\label{sec:stable-calculations}

\subsection{\texorpdfstring{The quintuples $T_1$ in Class 4}{The quintuples T1 in Class 4}}\label{sec:t1}
Every quasi-smooth well-formed member of $T_1$ admits a
K\"ahler--Einstein metric by \cite{KNW22}, and is therefore
K-polystable. Here $d-(a_2+a_3)=1>0$, so
\cite[Theorem~6.5(i)]{ST24} gives a finite automorphism group.
Thus every such member is K-stable, and uniformly K-stable by
\cite[Theorem~1.6]{LXZ22}.

\subsection{\texorpdfstring{The quintuples $T_2$ in Class 4}{The quintuples T2 in Class 4}}\label{sec:t2}

We first make calculations that will also be used for $T_5$.  In this
subsection, $r$ is even, $s$ is odd, $\gcd(r,s)=1$, and
\begin{equation}\label{t25:notation}
 N=nr+1,\qquad {a_2}=sN-r,\qquad {a_3}=sN,\qquad I=r+2s,
 \qquad n\geq1.
\end{equation}
Here $a_2$ and $a_3$ are the ambient weights of $z$ and $w$,
respectively.  We assume that ${a_2}\geq2\max\{r,s\}$, as required by the ordering of
the weights.  In fact, ${a_2}$ is odd, so this inequality is strict.
Write $H=\mathcal O_S(1)$ and $V=(-K_S)^2$.  Thus
\begin{equation}\label{t25:degree}
\begin{gathered}
 S=S_{2{a_3}}\subset\PP(2r,2s,{a_2},{a_3})_{x,y,z,w},\\
 H^2=\frac1{2rs{a_2}},\qquad -K_S\sim_{\QQ}IH,\qquad
 V=\frac{I^2}{2rs{a_2}}.
\end{gathered}
\end{equation}

Every quasi-smooth member can be written in the form
\begin{equation}\label{t25:normal-form}
 w^2+xz^2+y\prod_{i=1}^n(y^r+\xi_i x^s)=0,
\end{equation}
where the $\xi_i$ are distinct and nonzero.  Here is a justification
that does not require a generality assumption.  The weights of $x,y$
are even and those of $z,w$ are odd.  Moreover, $3{a_2}>2{a_3}$.
Completing the square in $w$ therefore leaves
$w^2+z^2\ell_{2r}(x,y)+f_{2{a_3}}(x,y)$.  Quasi-smoothness at $p_z$
requires a nonzero coefficient of $x$ in $\ell_{2r}$; a change of $x$
then makes $\ell_{2r}=x$.  The binary form is
$yP_n(y^r,x^s)$.  Its coefficient of $x^{ns}y$ is nonzero by
quasi-smoothness at $p_x$.  Its coefficient of $y^N$ is also nonzero:
otherwise, on the affine set $x=w=0$, $y=1$, the equation
$z^2+(\partial f/\partial x)(0,1)=0$ would give a singular point of
the affine cone.  A repeated root of $P_n$ likewise gives a singular
point with $xy\ne0$ and $z=w=0$.  Rescaling gives
\eqref{t25:normal-form}.

For brevity, write $\mathcal F_B(p)$ for the flag expression
$S(W^B_{\bullet,\bullet};p)$ in
Theorem~\ref{theorem:Kento-formula}.  We use the same notation on a
birational model, with $-K_S$ replaced by its pullback and the
normalizing factor still equal to $V$.  For a plt extraction
$\pi:Y\to S$ with exceptional curve $E$ over $p$, the local flag
inequality is
\begin{equation}\label{t25:exceptional-flag}
 \delta_p(S)\geq
 \min\left\{\frac{A_S(E)}{S_S(E)},
       \inf_{q\in E}\frac{A_{E,\operatorname{Diff}_E}(q)}
                                {\mathcal F_E(q)}\right\}.
\end{equation}
This is the exceptional-divisor version of
Theorem~\ref{theorem:Hamid-Ziquan}; see
\cite[Theorem~3.2 and Lemmas~4.5,~4.8]{AhmadinezhadZhuang}.

\begin{lemma}\label{lem:two-component-flags}
Suppose that $B,B'$ are distinct prime curves on a del Pezzo surface,
\[
 -K_S\equiv a(B+B'),\qquad B^2=(B')^2=-b<0,
 \qquad B\cdot B'=bt,\qquad t>1.
\]
Then $\tau(B)=a$ and
\begin{equation}\label{t25:two-component-S}
 S(B)=\frac{a(3t-1)}{6t}.
\end{equation}
At a point where $(S,B)$ is plt, put
$\mu_p=(B\cdot B')_p$.  Then
\begin{equation}\label{t25:two-component-flag}
 \mathcal F_B(p)=
 \frac{ab(t-1)(3t+1)}{6t}
       +\frac{a(t+1)}{6t^2}\mu_p.
\end{equation}
\end{lemma}

\begin{proof}
Set $\epsilon=a(t-1)/t$ and $M=B+tB'$.  The Zariski decomposition
of $-K_S-uB$ is
\[
\begin{array}{c|c|c}
 u&P(u)&N(u)\\ \hline
 [0,\epsilon]&a(B+B')-uB&0\\[1mm]
 [\epsilon,a]&(a-u)M&t(u-\epsilon)B'.
\end{array}
\]
Indeed, $M\cdot B'=0$ and $M\cdot B=b(t^2-1)>0$.
Each asserted positive part is an effective combination of $B,B'$
and has nonnegative intersection with both support curves; hence it
is nef.  Intersections with every other prime curve are nonnegative
as well.  For $u>a$, its intersection with the nef divisor $M$ is
negative, proving the assertion about the threshold.  Finally,
$V=2a^2b(t-1)$, and on the two intervals
\[
 P(u)\cdot B=ab(t-1)+bu,
 \qquad P(u)\cdot B=b(t^2-1)(a-u),
\]
respectively.  Integration of $P(u)^2$ and application of
Theorem~\ref{theorem:Kento-formula} give the formulas.
\end{proof}

\begin{lemma}\label{lem:t25-local}
For every surface in \eqref{t25:normal-form},
\begin{equation}\label{t25:upper-bounds}
 \delta(S)\leq
 \min\left\{
 U_x:=\frac{6s{a_2}}{I({a_2}+s)},\quad
 U_z:=\frac{3rs(N+2)}{I(sN+r)}\right\}.
\end{equation}
If $r<4s$, $U_x>1$, $U_z>1$, and $6r>I$, then
$\delta_p(S)>1$ at every point of $H_x\cup H_y$.
\end{lemma}

\begin{proof}
First consider $p_x$.  Its local quotient is
\[
 \frac1{2r}({a_2},{a_3})\simeq\frac1{2r}(1,1+r).
\]
On the uniformizing cover, $y$ is a unit times $z^2+w^2$ to lowest order.
The primitive generator of the ray $\mathbb R_{\ge 0}(1,1)$ in the
quotient lattice is $(1,1)/r$. Let $\pi_x:Y_x\to S$ be the toric
extraction corresponding to this ray and let $R_x$ be the
strict transform of $H_y$.  Then
\[
 E_x^2=-\frac r2,\quad A_S(E_x)=\frac2r,\quad
 R_x^2=-\frac{2({a_2}-s)}{r{a_2}},\quad E_x\cdot R_x=1,
\]
\[
 Q_x:=\pi_x^*(-K_S)
       \equiv\frac I{2s}R_x+\frac I{rs}E_x.
\]
At $p_z$ the quotient, in coordinates $(y,w)$, is
$\frac1{a_2}(2,N)$.  Since $N$ is odd, $(2,N)/{a_2}$ is the primitive
ray.  Let $\pi_z:Y_z\to S$ be this extraction, and let $R_z$ be
the strict transform of $H_x$.  We obtain
\[
 E_z^2=-\frac {a_2}{2N},\quad A_S(E_z)=\frac{N+2}{a_2},\quad
 R_z^2=-\frac2s,\quad E_z\cdot R_z=1,
\]
\[
 Q_z:=\pi_z^*(-K_S)
       \equiv\frac I{2r}R_z+\frac{IN}{r{a_2}}E_z.
\]
Both extractions are plt.  For either one the positive part is
$Q_j-uE_j$ up to $\epsilon_j$, and is $(\tau_j-u)M_j$ thereafter,
where
\[
\begin{array}{c|c|c}
 &j=x&j=z\\ \hline
 \epsilon_j& I/(r{a_2})&I/(s{a_2})\\[1mm]
 \tau_j&I/(rs)&IN/(r{a_2})\\[1mm]
 M_j&E_x+\dfrac{r{a_2}}{2({a_2}-s)}R_x&E_z+\dfrac s2R_z\\[4mm]
 M_j^2=M_j\cdot E_j&\dfrac{rs}{2({a_2}-s)}&\dfrac r{2N}.
\end{array}
\]
The negative part after the wall is
$(u-\epsilon_j)R_j/(-R_j^2)$.  These are the actual Zariski
decompositions: the proposed positive parts have nonnegative
intersections with their effective supports and hence with every
prime curve.  Also $M_j$ is nef, and
$(Q_j-uE_j)\cdot M_j<0$ for $u>\tau_j$.

Integration gives
\begin{equation}\label{t25:exceptional-S}
 S(E_x)=\frac I{3r}\left(\frac1s+\frac1{a_2}\right),
 \qquad
 S(E_z)=\frac I{3{a_2}}\left(\frac Nr+\frac1s\right).
\end{equation}
Thus $A(E_x)/S(E_x)=U_x$ and $A(E_z)/S(E_z)=U_z$.
For completeness, all the refined flag values are
\[
\begin{array}{c|c|c}
 &q\notin R_j&q\in E_j\cap R_j\\ \hline
 \mathcal F_{E_x}(q)&I/(6{a_2})&I/(6s)\\[1mm]
 \mathcal F_{E_z}(q)&I/(6Ns)&I/(6r).
\end{array}
\]
The different on $E_x$ has coefficient $1/2$ at each of the two
torus-fixed points.
The two branches of $H_y$ on the uniformizing cover are exchanged by the
residual involution, so $E_x\cap R_x$ is one ordinary point of
$E_x$.  The stabilizers at the two torus-fixed points on $E_z$ have orders $2$ and $N$, and
$E_z\cap R_z$ is again an ordinary point.  Consequently the flag
ratios, apart from the generic ones which are larger, are
\[
 \frac{3{a_2}}{I},\quad\frac{6s}{I}
 \quad\hbox{on }E_x;\qquad
 \frac{3Ns}{I},\quad\frac{6s}{I},\quad\frac{6r}{I}
 \quad\hbox{on }E_z.
\]
They exceed one under the assumptions of the lemma.  Here
$3{a_2}>I$ follows from ${a_2}>2\max\{r,s\}$, and
$3Ns>I$ follows from $N\geq r+1$, $r\geq2$, $s\geq1$.
Equation~\eqref{t25:exceptional-flag} handles $p_x,p_z$.

The curve $H_x$ is prime and is smooth on the uniformizing cover
away from its cusp at $p_z$. On $H_x\setminus\{p_z\}$, the stabilizer
is trivial except possibly at $z=0$, where it has order $s$.  Hence Lemma~\ref{Lemma:irr curve} gives, away from
$p_z$,
\[
 \delta_p(S)\geq
 \min\left\{\frac{6r}I,\frac{3{a_2}}I\right\}>1.
\]
Similarly, $H_y$ is prime and is smooth on the uniformizing cover away
from its node at $p_x$.  Outside $p_x,p_z$ its points are smooth
points of $S$, giving
\[
 \delta_p(S)\geq
 \min\left\{\frac{6s}I,\frac{3r{a_2}}I\right\}>1.
\]
These uses of adjunction are only at the indicated locally plt
points; no adjunction assertion at the node or cusp is needed.
\end{proof}

\begin{lemma}\label{lem:t25-global}
A surface in \eqref{t25:normal-form} is uniformly K-stable in each
of the following two cases:
\begin{enumerate}
\item $r>s$ and $(4s-r){a_2}>s(r+2s)$;
\item $n=1$ and $s=r+1$.
\end{enumerate}
\end{lemma}

\begin{proof}
In the first case $r<4s$ and $U_x>1$.  Moreover,
\[
 3rs(N+2)-I(sN+r)=2(r-s){a_2}+r^2+2rs>0,
\]
so $U_z>1$.  In the second case ${a_2}=r^2+r+1$, and
\[
 \begin{split}
 3rs(N+2)-I(sN+r)&=r^2-2>0,\\
 6s{a_2}-I({a_2}+s)&=3r^3+4r^2+2r+2>0.
 \end{split}
\]
Also $6r>I$ in both cases.  Lemma~\ref{lem:t25-local} therefore
handles the coordinate curves.

Consider the pencil
\[
 B_\lambda=\{y^r+\lambda x^s=0\}\subset S,
 \qquad \lambda\ne0.
\]
On its normalization write $x=t^r$, $y=c t^s$, where
$c^r=-\lambda$ and $\operatorname{wt}(t)=2$.  Its equation becomes
\[
 w^2+t^r z^2+\kappa_\lambda t^{sN}=0.
\]
If $\lambda\notin\{\xi_1,\ldots,\xi_n\}$, then
$\kappa_\lambda\ne0$, this equation is irreducible, and it is
smooth on the uniformizing cover at $t\ne0$.  In fact its points there
are smooth on $S$, since the only possible quotient stabilizer is
$\mu_2$ and $z,w$ cannot both vanish.  For every such point,
\begin{equation}\label{t25:general-pencil}
 \delta_p(S)\geq
 \min\left\{\frac{6rs}I,\frac{3{a_2}}I\right\}>1.
\end{equation}

Suppose first that ${a_2}>rs$.  This includes case (1) with $n\geq2$
and all of case (2).  Each exceptional member is
$B_{\xi_i}=T_i^++T_i^-$, with normalization given by
$w=\pm\sqrt{-1}\,t^{r/2}z$.  Its intersection numbers are
\begin{equation}\label{t25:split-pencil-intersections}
 H\cdot T_i^\pm=\frac1{2{a_2}},\qquad
 (T_i^\pm)^2=-\frac{{a_2}-rs}{2{a_2}},\qquad
 T_i^+\cdot T_i^-=\frac{{a_2}+rs}{2{a_2}}.
\end{equation}
Indeed, the two components meet at the quotient point $p_i$ with
$xy\ne0$, $z=w=0$, with local intersection $1/2$.  Their remaining
intersection is at $p_z$.  On its uniformizing cover the two equations
are $y^{r/2}\pm c_iw^s=0$, so that this local intersection is
$rs/(2{a_2})$.  The self-intersections follow by intersecting
$T_i^++T_i^-\sim_{\QQ}2rsH$ with a component.

Apply Lemma~\ref{lem:two-component-flags} with
\[
 a=\frac I{2rs},\qquad b=\frac{{a_2}-rs}{2{a_2}},
 \qquad t=\frac{{a_2}+rs}{{a_2}-rs}.
\]
It gives
\[
 S(T_i^\pm)=\frac{I({a_2}+2rs)}{6rs({a_2}+rs)}<\frac I{4rs},
\]
and, for a point other than $p_z$,
\[
 \mathcal F_{T_i^\pm}(p)\leq
 \frac{I(2{a_2}+rs)}{6{a_2}({a_2}+rs)}
       +\frac{I{a_2}({a_2}-rs)}{12rs({a_2}+rs)^2}.
\]
The second summand occurs only at $p_i$. The pair is plt there,
with $A_{T_i^\pm}(p_i)=1/2$. At every other point $p$ under
consideration, $A_{T_i^\pm}(p)=1$.

Both $S(T_i^\pm)<1$ and the strict upper bound
$\mathcal F_{T_i^\pm}(p)<1/2$ follow as follows.  In case (1),
if $s\geq3$, then $r\geq4$, and the last display is smaller than
\[
 \frac I{3{a_2}}+\frac I{12rs}
 <\frac{5I}{12rs}<\frac12;
 \qquad 5(r+2s)<6rs.
\]
If $s=1$, the inequality $r<4s$ forces $r=2$, and weight ordering
gives ${a_2}\geq5$.  The same bound is at most
$4/15+1/6=13/30<1/2$.  In case (2), put $k=rs$, so that
${a_2}=k+1$, $k\geq6$, and $I/k\leq4/3$.  The bound is smaller than
\[
 \frac I{3k}+\frac I{48k^2}
 \leq\frac49+\frac1{216}=\frac{97}{216}<\frac12.
\]
Also $I/(4rs)\leq1/2$ in all these cases.  The local flag inequality
now handles every exceptional pencil component away from $p_z$.

It remains to treat case (1) with $n=1$.  Here ${a_2}=rs+s-r<rs$,
and weight ordering implies $s\geq3$, $r\geq4$.  Write
\[
 F=w^2+xz^2+y^{r+1}+\xi x^s y.
\]
We use a different pencil on the set $xy\ne0$:
\[
 M_\lambda=\{z^2-\lambda x^{s-1}y=0\}.
\]
Points with $z=0$ lie on the prime curve $H_z$, which is smooth
on the uniformizing cover at these points.  Since $H_z\sim_{\QQ}{a_2}H$ and
the stabilizer has order at most two, their local thresholds
are at least
\[
 \min\left\{\frac{3{a_2}}I,\frac{3rs}I\right\}>1.
\]
For $\lambda\ne0$, normalize by
\[
 y=t^2,\qquad z=\sqrt\lambda\,x^{(s-1)/2}t,
 \qquad w=tv.
\]
The remaining equation is
\[
 v^2+t^{2r}+(\xi+\lambda)x^s=0.
\]
If $\lambda\ne-\xi$, it is irreducible and smooth at $xt\ne0$.
Thus $M_\lambda$ is prime, and the pair $(S,M_\lambda)$ is plt
at every point of $M_\lambda\cap\{xy\ne0\}$.  As $M_\lambda\sim_{\QQ}2{a_2}H$, the lower bound is
\[
 \min\left\{\frac{6{a_2}}I,\frac{3rs}I\right\}>1.
\]
For $\lambda=-\xi$ the member splits into two prime curves
$U^++U^-$, with normalizations $v=\pm\sqrt{-1}\,t^r$.
They satisfy
\[
 H\cdot U^\pm=\frac1{2rs},\qquad
 (U^\pm)^2=-\frac{r-s}{2rs},\qquad
 U^+\cdot U^-=\frac{{a_2}+rs}{2rs}.
\]
Their intersections are all on $H_x\cup H_y$: the local
intersections are $(s-1)/(2s)$ at $H_x\cap\{z=0\}$ and
$(r+1)/(2r)$ at $p_x$.  Off these curves $U^\pm$ are smooth
and disjoint.  Lemma~\ref{lem:two-component-flags}, now with
$a=I/(2{a_2})$, gives
\[
 S(U^\pm)<\frac I{4{a_2}}<1,
 \qquad
 \mathcal F_{U^\pm}(p)=
 \frac{I(3rs-r+s)}{6rs(2rs-r+s)}
 <\frac I{3rs}<1
\]
at all their points with $xy\ne0$.
For fixed weights, the preceding estimates give finitely many constants
greater than one. At each point $p\in S$, one of these constants
is a lower bound for $\delta_p(S)$. Their minimum is therefore a
lower bound for $\delta(S)$, so $\delta(S)>1$.
\end{proof}

\begin{proposition}\label{prop:t2-upper}
Let $S$ be any quasi-smooth member of $T_2$, and put
${a_2}=b_0-b_1+nb_0b_1$.  Then
\[
 \delta(S)\leq
 \frac{6b_0{a_2}}{(2b_0+b_1)({a_2}+b_0)}.
\]
Moreover, $S$ is uniformly K-stable if and only if
\begin{equation}\label{t2:criterion}
 (4b_0-b_1){a_2}>b_0(2b_0+b_1).
\end{equation}
Every other quasi-smooth member of $T_2$ is K-unstable.
\end{proposition}

\begin{proof}
Use \eqref{t25:notation} with $r=b_1$, $s=b_0$, and interchange
$x_0,x_1$.  Thus $r>s$.  The upper bound is $U_x$ in
Lemma~\ref{lem:t25-local}, and the strict inequality in
\eqref{t2:criterion} implies uniform K-stability by
Lemma~\ref{lem:t25-global}.
Equality cannot occur.  Reducing
$(4s-r){a_2}=s(r+2s)$ modulo $s$ gives $s\mid r^2$, hence $s=1$.
Positivity then forces $r=2$, while equality would require ${a_2}=2$,
contrary to ${a_2}=2n-1$.  Consequently failure of
\eqref{t2:criterion} makes $U_x<1$ and gives K-instability.
\end{proof}

\begin{proof}[Proof of Corollary~\ref{cor:lichnerowicz-sharp}]
\phantomsection\label{proof:lichnerowicz-sharp}
Let \(S\) be a uniformly K-stable member. The linear-cone case is
excluded by Theorem~\ref{thm:main}\textup{(1)}. The coordinate
section \(H_0=(x_0=0)|_S\) is a nonzero effective Weil divisor with
integral coefficients, so \(\lct(S,H_0)\le1\).
Since \((I/a_0)H_0\sim_{\QQ}-K_S\), inequality~\eqref{alpha and delta inequalities}
gives
\[
                  1<\delta(S)\le3\alpha(S)\le\frac{3a_0}{I}.
\]
In particular \(I/a_0<3\).

Now take \(b_0=b\), \(b_1=4b-2\) and \(n=1\) in \(T_2\), where
\(b\ge5\) is odd. We have \(\gcd(b_0,b_1)=1\) and
\(a_2=4b^2-5b+2>8b-4=2b_1\), so the parameters are admissible by
Theorem~\ref{thm:class4-classification}. The equation constructed
in its proof specializes to
\[
                       w^2+yz^2+x^{4b-1}+xy^b=0.
\]
These weights admit no Brieskorn--Pham equation of degree \(d\),
since \(d=2a_2+8b-4\) lies strictly between \(2a_2\) and \(3a_2\).
The difference between the two sides of~\eqref{t2:criterion} is
\[
   (4b_0-b_1)a_2-b_0(2b_0+b_1)
       =2(4b^2-5b+2)-b(6b-2)=2b(b-4)+4>0.
\]
Proposition~\ref{prop:t2-upper} therefore gives uniform K-stability
for every quasi-smooth member with these weights. Since \(a_0=2b\)
and \(I=6b-2\), the preceding bounds give
\[
 \frac{I}{a_0}=3-\frac1b,\qquad
 1<\delta(S_b)\le\frac{3b}{3b-1}.
\]
Letting \(b\) tend to infinity through odd integers proves the
assertion about the supremum. We also obtain
\(1/3<\alpha(S_b)\le b/(3b-1)\), so Tian's sufficient condition
\(\alpha>2/3\) does not apply to these surfaces.
\end{proof}

\subsection{\texorpdfstring{The quintuples $(2,3,4,5,10)$ and $(2,3,7,8,16)$ of $T_4$}{The quintuples (2,3,4,5,10) and (2,3,7,8,16) of T4}}

\begin{proposition}\label{prop:t4-small}
Every quasi-smooth member of either of these two quintuples is
uniformly K-stable.  More precisely,
\[
 \delta(S_{10}\subset\PP(2,3,4,5))=\frac98,
 \qquad
 \delta(S_{16}\subset\PP(2,3,7,8))=\frac{45}{44}.
\]
\end{proposition}

\begin{proof}
Write $a_2=4$ or $7$ and $a_3=a_2+1$.  The ambient weights of
$x,y,z,w$ are $2,3,a_2,a_3$, respectively.  In both cases $I=4$ and
$H^2=1/(3{a_2})$.  Completing the square in $w$ and translating $z$
put every quasi-smooth equation in the corresponding form
\begin{equation}\label{t4:small-normal-forms}
\begin{array}{ll}
 {a_2}=4:&w^2+xz^2+zy^2+x^5+\beta x^2y^2=0,\\[1mm]
 {a_2}=7:&w^2+xz^2+zy^3+x^8+\beta x^5y^2+\gamma x^2y^4=0.
\end{array}
\end{equation}
The coefficients of $w^2,xz^2,zy^{({a_2}+2)/3}$ and the displayed
pure power of $x$ are nonzero by quasi-smoothness, and have been
normalized to one.  In particular these forms allow arbitrary
remaining coefficients.

The quotient points are $p_y$ of type $\frac13(1,1)$ and $p_z$
of type $\frac14(3,1)$ or $\frac17(3,1)$, respectively, together
with two points of type $\frac12(1,1)$:
\[
 q_\pm=[1:0:\pm\sqrt{-1}:0]\quad({a_2}=4),\qquad
 q_\pm=[1:0:0:\pm\sqrt{-1}]\quad({a_2}=7).
\]
Thus the two quotient points on the relevant weight-two stratum
are both included.

We first calculate the local threshold at $p_z$.  On the uniformizing
cover at $p_z$, take $y,w$ as local coordinates.  The primitive rays for the
extraction are $(1,1)/2=(2,2)/4$ when ${a_2}=4$, and $(2,3)/7$
when ${a_2}=7$.  Let $E$ be the exceptional curve, $R$ the strict
transform of $H_x$, and $Q=\pi^*(-K_S)$.  In both cases
$R^2=-2/3$, $E\cdot R=1$, $Q=2R+\tau E$.  The remaining data are
\[
\begin{array}{c|c|c}
 &{a_2}=4&{a_2}=7\\ \hline
 V&4/3&16/21\\
 E^2&-1&-7/6\\
 A_S(E)&1&5/7\\
 \epsilon&2/3&8/21\\
 \tau&2&12/7\\
 (E+3R/2)^2&1/2&1/3\\
 S(E)&8/9&44/63.
\end{array}
\]
The Zariski decomposition has positive part $Q-uE$ for
$0\leq u\leq\epsilon$ and
$(\tau-u)(E+3R/2)$ for $\epsilon\leq u\leq\tau$; the negative
part in the second interval is $3(u-\epsilon)R/2$.
The support-intersection argument used in
Lemma~\ref{lem:t25-local} proves nefness and the exact threshold.
The same integrations give
\[
\begin{array}{c|c|c}
 &{a_2}=4&{a_2}=7\\ \hline
 \mathcal F_E(q),\ q\notin R&2/9&4/27\\
 \mathcal F_E(E\cap R)&2/3&2/3.
\end{array}
\]
The stabilizer orders at the two torus-fixed points on $E$ are $2,2$
when ${a_2}=4$ and $2,3$ when ${a_2}=7$.  The point $E\cap R$ is ordinary.  In the first case
the residual involution exchanges the two branches of the node;
in the second case the weighted initial cusp has one reduced
intersection with $E$.  Every flag ratio is therefore at least
$3/2$.  Equation~\eqref{t25:exceptional-flag} and the upper bound
from $E$ give
\begin{equation}\label{t4:small-local-delta}
 \delta_{p_z}(S)=\frac98\quad({a_2}=4),\qquad
 \delta_{p_z}(S)=\frac{45}{44}\quad({a_2}=7).
\end{equation}

We next bound $\delta_p(S)$ from below for $p\ne p_z$.  The curve $H_x$ is prime
and smooth on the uniformizing cover away from $p_z$. Its other quotient
point is $p_y$, whose stabilizer has order three. The curve $H_y$ is also
prime and smooth on the uniformizing cover away from $p_z$. Its other
quotient points are $q_\pm$, each with stabilizer of order two.  Lemma~\ref{Lemma:irr curve} gives
\[
 \begin{array}{c|c}
 p\in H_x\setminus\{p_z\}
   &\displaystyle\delta_p(S)\geq
       \min\left\{\frac32,\frac{3{a_2}}{8}\right\}\\[2mm]
 p\in H_y\setminus\{p_z\}
   &\displaystyle\delta_p(S)\geq
       \min\left\{\frac94,\frac{3{a_2}}{8}\right\}.
 \end{array}
\]
Both bounds are at least $3/2$.

On the complement consider the pencil $M_\lambda$ defined by
$y^2=\lambda x^3$, with $\lambda\ne0$.  Write $x=t^2$, $y=c t^3$,
$c^2=\lambda$.  Completing the square in $z$ on this curve gives
\[
 w^2+t^2z'^2+q(\lambda)t^{2{a_3}}=0,
\]
where
\[
\begin{array}{ll}
 {a_2}=4:&z'=z+(\lambda/2)t^4,
       \quad q(\lambda)=1+\beta\lambda-\lambda^2/4,\\[1mm]
 {a_2}=7:&z'=z+(c^3/2)t^7,
       \quad q(\lambda)=1+\beta\lambda+\gamma\lambda^2-\lambda^3/4.
\end{array}
\]
Every root of $q$ is nonzero and simple.  Indeed, a multiple root,
together with $t=1$ and $z'=w=0$, would contradict
quasi-smoothness.  If $q(\lambda)\ne0$, the equation of
$M_\lambda$ is irreducible and smooth at $t\ne0$.  All these
points are smooth on $S$ because $\gcd(2,3)=1$.
As $M_\lambda\sim_{\QQ}6H$, their local thresholds are at least
\[
 \min\left\{\frac92,\frac{3{a_2}}{8}\right\}\geq\frac32.
\]

For a root of $q$, the member splits into $T^++T^-$, where
$w=\pm\sqrt{-1}\,t z'$.  Each component has normalization
$\PP(1,{a_2})$, and
\[
 H\cdot T^\pm=\frac1{a_2},\qquad
 (T^\pm)^2=-\frac{{a_2}-3}{{a_2}},\qquad
 T^+\cdot T^-=\frac{{a_2}+3}{{a_2}}.
\]
Their intersections consist of one transverse smooth point on
$xy\ne0$, with intersection number one, and $p_z$, with local
intersection $3/{a_2}$.  The latter follows from the two local
branches $y=\pm c_0 w^3+\text{higher terms}$ on the uniformizing cover.
Lemma~\ref{lem:two-component-flags} applies with
\[
 a=\frac23,\qquad b=\frac{{a_2}-3}{{a_2}},\qquad
 t=\frac{{a_2}+3}{{a_2}-3}.
\]
It gives the following values at points other than $p_z$:
\[
\begin{array}{c|c|c}
 &{a_2}=4&{a_2}=7\\ \hline
 S(T^\pm)&20/63&13/45\\
 \mathcal F_{T^\pm}(p),\ p\notin T^\mp&11/21&34/105\\
 \mathcal F_{T^\pm}(T^+\cap T^-),\ p\ne p_z
       &239/441&608/1575.
\end{array}
\]
Since both $S$ and $T^\pm$ are smooth at $p$, we have $A_{T^\pm}(p)=1$.  The resulting lower bounds
are at least $441/239$ and $1575/608$, respectively.  Both exceed
the corresponding value in \eqref{t4:small-local-delta}.
Every point of $S$ has now been covered, proving both exact
global formulas.
\end{proof}

\subsection{\texorpdfstring{The quintuples $T_5$ in Class 5}{The quintuples T5 in Class 5}}\label{sec:t5}

\begin{proposition}\label{prop:t5-upper}
Let $S$ be any quasi-smooth member of $T_5$, and put
$r=b_0$, $s=b_1$, $N=nr+1$.  Then
\begin{equation}\label{t5:upper}
 \delta(S)\leq
 \frac{3rs(N+2)}{(r+2s)(sN+r)}.
\end{equation}
The surface $S$ is uniformly K-stable if and only if
\begin{equation}\label{t5:criterion}
 n=1\quad\hbox{and}\quad b_1=b_0+1.
\end{equation}
If $n\ne1$ or $b_1\ne b_0+1$, then $S$ is K-unstable.
\end{proposition}

\begin{proof}
Here $r$ is even, $s$ is odd, and $s>r$.  The normal form and
the upper bound are \eqref{t25:normal-form} and $U_z$ in
Lemma~\ref{lem:t25-local}; in particular the bound holds for
every quasi-smooth choice of coefficients.
Put $h=s-r$, a positive odd integer.  The difference between the
numerator and denominator in \eqref{t5:upper} is
\[
 \Delta=r(4s-r)-2s(s-r)N.
\]
If $n\geq2$, then $N\geq2r+1$, and
\[
 \Delta\leq r(4s-r)-2s(2r+1)=-r^2-2s<0.
\]
If $n=1$, direct expansion gives
\[
 \Delta=(3-2h)r^2+2h(1-h)r-2h^2.
\]
This is negative for $h\geq3$.  For $h=1$ it equals
$r^2-2>0$, and Lemma~\ref{lem:t25-global}(2) proves uniform
K-stability.  Thus all cases have been decided, and no strictly
K-semistable case occurs.
\end{proof}
\subsection{Class 6}\label{c6:section}

In this subsection we compute the stability threshold of every
quasi-smooth, well-formed member of Class~6. We use the normal form
of Section~\ref{sec3:class6} and write
\[
 (x,y,z,w)=(x_0,x_1,x_2,x_3),
\]
where $x,y,z,w$ have weights $a_0,a_1,a_2,a_3$, respectively.
Thus
\[
 {a_0}<{a_1}\le {a_2}<{a_3},\quad I=\frac{{a_0}+{a_1}}{2},\quad k=\frac{{a_1}-{a_0}}{2},
\]
\[
 {a_3}={a_2}+k,\qquad d={a_0}+2{a_3}={a_1}+2{a_2},
\]
and the coefficients $\xi_j$ are those of
\eqref{eq:class6-normal-form}. Put
\[
 H=\mathcal O_S(1),\quad
 L=\{x=y=0\},\quad R_0=H_x-L,\quad R_1=H_y-L,
\]
and let $p_2=(0:0:1:0)$ and $p_3=(0:0:0:1)$.
In particular, $-K_S\sim_{\mathbb Q}IH$.

\begin{theorem}\label{c6:main}
Exactly one of $\xi_3,\xi_5$ is nonzero. Set
\[
 m=
 \begin{cases}
  d/{a_1},&\xi_5\ne0,\\
  (d-{a_3})/{a_1},&\xi_3\ne0.
 \end{cases}
\]
Then
\begin{equation}\label{c6:global-formula}
 \delta(S)=\delta_{p_3}(S)=
 \frac{3(m+1)}
 {I\left(\dfrac{2m}{{a_0}}+\dfrac2{a_1}+
              \dfrac{m-1}{{a_2}}-\dfrac{2m}{d}\right)}.
\end{equation}
If $\xi_5\ne0$, this becomes
\begin{equation}\label{c6:global-pure}
 \delta(S)=\frac{3{a_0}({a_1}+{a_2})}{I(d+{a_0})}.
\end{equation}
Moreover, $\delta_p(S)>\delta(S)$ for every $p\ne p_3$.
The formulas hold for every quasi-smooth member of the indicated
normal form, without a generality assumption on the coefficients.
\end{theorem}

We prove the theorem by first computing the local threshold at $p_3$
and then estimating the thresholds at all other points. For a prime
curve used as a flag, we require the pair to be plt near the point
under consideration and use the normalization in adjunction.
Singularities of the curve at other points do not affect this local
application of Theorems~\ref{theorem:Hamid-Ziquan} and~\ref{theorem:Kento-formula}.

\subsubsection{Common geometric estimates.}

If an effective divisor is reducible, its $S$-value denotes the same
volume integral as for a prime divisor, without a valuative interpretation.

\begin{lemma}\label{c6:geometry}
The intersection numbers are
\begin{equation}\label{c6:intersections}
\begin{gathered}
 H^2=\frac d{{a_0}{a_1}{a_2}{a_3}},\qquad H\cdot L=\frac1{{a_2}{a_3}},\qquad
 L^2=-\frac{2{a_2}-{a_0}}{{a_2}{a_3}},\\
 R_0^2=-\frac{2({a_1}-{a_0})}{{a_1}{a_3}},\qquad
 R_1^2=\frac{2({a_1}-{a_0})}{{a_0}{a_2}},\qquad R_0\cdot R_1=0,\\
 L\cdot R_0=\frac2{a_3},\qquad L\cdot R_1=\frac2{a_2}.
\end{gathered}
\end{equation}
The support of $R_0$ is negative definite, $R_1$ is nef, and
\[
 M=(2{a_2}-{a_0})H+L
\]
is nef with $M\cdot L=0$, $M\cdot H=4/({a_0}{a_1})$ and
$M^2=4(2{a_2}-{a_0})/({a_0}{a_1})$.
\end{lemma}

\begin{proof}
Well-formedness gives
$\gcd({a_2},{a_3})=\gcd({a_0},{a_2})=\gcd({a_1},{a_3})=1$. For instance, a common
divisor of ${a_0},{a_2}$ divides $d$, hence ${a_1}=d-2{a_2}$, and is therefore one
by the triple-gcd condition. The other identities follow similarly.
The different on $L\simeq\mathbb P({a_2},{a_3})$ has coefficients $1-1/{a_2}$
and $1-1/{a_3}$ at $p_2,p_3$. Adjunction gives
$(K_S+L)\cdot L=-1/{a_2}-1/{a_3}$, proving the formula for $L^2$.
All remaining intersection identities follow from the classes of
$R_0,R_1$.

On $x=0$ the residual equation is
$z^2+\xi_3y^{m_1-1}w+\xi_5y^{m_2-1}=0$.
It is irreducible if $\xi_3\ne0$, since it is primitive and linear in
$w$. Otherwise it is irreducible when $m_2$ is even, and splits into
$R_++R_-$ when $m_2$ is odd. In the split case,
\begin{equation}\label{c6:split-R0}
 H\cdot R_\pm=\frac1{{a_1}{a_3}},\quad L\cdot R_\pm=\frac1{a_3},\quad
 R_\pm^2=-\frac{{a_3}+k}{{a_1}{a_3}},\quad R_+\cdot R_-=\frac {a_2}{{a_1}{a_3}}.
\end{equation}
The two eigenvalues of this intersection matrix are negative.
Similarly, $R_1$ is either irreducible, or splits into $T_++T_-$,
in which case
\[
 T_\pm^2=\frac{k-{a_2}}{{a_0}{a_2}},\qquad T_+\cdot T_-=\frac {a_3}{{a_0}{a_2}},\qquad
 R_1\cdot T_\pm=\frac{{a_1}-{a_0}}{{a_0}{a_2}}>0.
\]
These formulas prove that $R_1$ is nef. Finally, $M\cdot L=0$,
while $M$ has positive intersection with every other irreducible curve,
since $H$ is ample and $L$ is effective. This proves nefness of $M$;
its remaining intersections follow from \eqref{c6:intersections}.
\end{proof}

\begin{lemma}\label{c6:line-volume}
The threshold of $L$ is $I/{a_0}$, and the Zariski decomposition of
$IH-uL$ is
\[
 P(u)=\begin{cases}
 IH-uL,&0\le u\le I/{a_1},\\
 \dfrac{I-{a_0}u}{{a_1}-{a_0}}R_1,&I/{a_1}\le u\le I/{a_0},
 \end{cases}
\]
\[
 N(u)=\begin{cases}
 0,&0\le u\le I/{a_1},\\
 \dfrac{{a_1}u-I}{{a_1}-{a_0}}R_0,&I/{a_1}\le u\le I/{a_0}.
 \end{cases}
\]
Consequently,
\begin{equation}\label{c6:SL}
 S(L)=\frac I3\left(\frac1{a_0}+\frac1{a_1}-\frac1d\right),
\end{equation}
\begin{equation}\label{c6:residual-S}
 S(R_0)=\frac I3\left(\frac1{a_0}+\frac1{2{a_2}}-\frac1d\right),\qquad
 S(R_1)=\frac I3\left(\frac1{a_1}+\frac1{2{a_3}}-\frac1d\right).
\end{equation}
For $p\in L\setminus\{p_3\}$,
\begin{equation}\label{c6:L-flag}
 S(W^L;p)=\frac2{a_2} S(R_1),\qquad
 \delta_p(S)\ge
 \min\left\{\frac1{S(L)},\frac1{2S(R_1)}\right\}.
\end{equation}
\end{lemma}

\begin{proof}
At the first wall $IH-(I/{a_1})L=(I/{a_1})R_1$ is nef, so interpolation
proves nefness on the first interval. On the second interval the stated
parts are effective, orthogonal, and have the required signs by
Lemma~\ref{c6:geometry}. The threshold is exact because
\[
 (IH-uL)\cdot R_1=\frac2{a_2}\left(\frac I{a_0}-u\right)<0
 \quad\text{for }u>I/{a_0}.
\]
Integrating $P(u)^2$ gives \eqref{c6:SL}.
For $R_0$, the wall and threshold are $I/(2{a_2}),I/{a_0}$, and after the
wall its positive and negative parts are
\[
 \frac{I-{a_0}u}{2{a_2}-{a_0}}M,\qquad \frac{2{a_2}u-I}{2{a_2}-{a_0}}L.
\]
For $R_1$, replace ${a_0},2{a_2}$ by ${a_1},2{a_3}$; the denominator is unchanged.
These decompositions prove \eqref{c6:residual-S} by integration.

The negative part of the $L$-decomposition meets $L$ only at $p_3$.
Away from that point, the flag integral is therefore
\[
 \frac1{(IH)^2}\left\{
 \int_0^{I/{a_1}}\left(\frac{I+(2{a_2}-{a_0})u}{{a_2}{a_3}}\right)^2du+
 \int_{I/{a_1}}^{I/{a_0}}\left(\frac{2(I-{a_0}u)}{{a_2}({a_1}-{a_0})}\right)^2du
 \right\}=\frac2{a_2} S(R_1).
\]
Since $A_L(p_2)=1/a_2$ and $A_L(p)=1$ for $p\in L\setminus\{p_2,p_3\}$,
we have $A_L(p)\ge 1/a_2$ for every $p\in L\setminus\{p_3\}$. The local
Abban--Zhuang inequality \cite{AhmadinezhadZhuang} gives \eqref{c6:L-flag}.
\end{proof}

\begin{lemma}\label{c6:moving}
Let $T\equiv qH-bL$ be an irreducible effective curve, where $q,b>0$,
and let $p\in T\setminus L$. Put $r=2{a_2}-{a_0}$ and $\kappa=q+br$.
Then $\tau(T)=I/q$ and $S(T)<I/q$. If $(S,T)$ is plt near $p$, then
\begin{equation}\label{c6:moving-flag}
 S(W^T;p)=\frac{IqH^2}{3}
 -\frac{Ib(qd-b{a_0}{a_1})}{3{a_2}{a_3}d\kappa}<\frac{IqH^2}{3}.
\end{equation}
In particular, if $S,T$ are smooth at $p$, then
\begin{equation}\label{c6:moving-bound}
 \delta_p(S)>
 \min\left\{\frac qI,\frac{3{a_0}{a_1}{a_2}{a_3}}{Iqd}\right\}.
\end{equation}
\end{lemma}

\begin{proof}
The divisor $IH-uT=(I-qu)H+buL$ is nef up to $u=I/\kappa$:
at that endpoint it is $(Ib/\kappa)M$. Afterwards its decomposition is
\[
 P(u)=\frac{I-qu}{r}M,\qquad
 N(u)=\frac{\kappa u-I}{r}L\qquad(I/\kappa\le u\le I/q).
\]
For $u>I/q$ its intersection with $M$ is negative, whereas at $I/q$
it equals $(Ib/q)L$. This proves the threshold. Since $H\cdot T>0$,
its volume is strictly less than $(IH)^2$ for small positive $u$,
and never exceeds $(IH)^2$. Thus $S(T)<I/q$.

Write $h=H^2$ and $e=H\cdot L$. Since $p\notin L$, the negative
part contributes zero to the flag integral at $p$. The two expressions
for $P(u)\cdot T$ are
\[
 I(qh-be)-u(q^2h-2qbe-b^2re),\qquad
 \frac{q(I-qu)}r(rh+e).
\]
Integrating their squares over the two intervals, and dividing by
$I^2h$, gives
\[
 S(W^T;p)=\frac{Iqh}{3}
 -\frac{Ib e(qh-be)}{3h(q+br)},
\]
which is \eqref{c6:moving-flag}. The correction is positive because
$H\cdot T>0$.
If $S,T$ are smooth at $p$, then $A_T(p)=1$ and the local flag
inequality gives \eqref{c6:moving-bound}.
\end{proof}

\subsubsection{\texorpdfstring{The local threshold at $p_3$.}{The local threshold at p3.}}

Set
\[
 V=(-K_S)^2=\frac{I^2d}{{a_0}{a_1}{a_2}{a_3}},\qquad
 s_L=S(L)=\frac I3\left(\frac1{a_0}+\frac1{a_1}-\frac1d\right),
\]
where the second identity follows from Lemma~\ref{c6:line-volume}.

We will use the plt extraction version of the flag inequality.
If $\pi:Y\to S$ extracts a plt-type prime divisor $E$ over $p$,
write $(K_Y+E)|_E=K_E+\Delta_E$ and
$a_E(Q)=1-\operatorname{ord}_Q\Delta_E$. For the Zariski decomposition
$\pi^*(-K_S)-uE=P(u)+N(u)$, put
\begin{equation}\label{c6:exceptional-flag-integral}
 \Phi_E(Q)=\frac1V\int_0^{\tau(E)}(P(u)\cdot E)^2\,du
 +\frac2V\int_0^{\tau(E)}(P(u)\cdot E)
                 \operatorname{ord}_Q(N(u)|_E)\,du.
\end{equation}
Then
\begin{equation}\label{c6:exceptional-flag-bound}
 \delta_p(S)\ge
 \min\left\{\frac{A_S(E)}{S(E)},\,
             \inf_{Q\in E}\frac{a_E(Q)}{\Phi_E(Q)}\right\}.
\end{equation}
This is \cite[Theorem~3.2]{AhmadinezhadZhuang}, with the surface formula of
\cite[Lemmas~4.5 and~4.8]{AhmadinezhadZhuang}; it is the exceptional-divisor analogue
of Theorems~\ref{theorem:Hamid-Ziquan} and~\ref{theorem:Kento-formula}. In particular, the infimum in
\eqref{c6:exceptional-flag-bound} is taken over all points of $E$.

\begin{proposition}\label{c6:p3}
Let $U$ denote the right-hand side of \eqref{c6:global-formula},
written $U_0$ in the pure case $\xi_5\ne0$ and $U_1$ in the mixed
case $\xi_3\ne0$. Then
\[
 \delta_{p_3}(S)=U<\frac1{s_L}.
\]
Let $E$ be the exceptional divisor of the weighted extraction
described below. Then $\operatorname{ord}_E$ computes $\delta_{p_3}(S)$,
and its weights on $(x,y,z,w)$ are proportional to $(m,1,(m-1)/2,0)$.
\end{proposition}

\begin{proof}
By Lemma~\ref{lemma:monomials for x_1}, exactly one of $\xi_3$ and $\xi_5$
is nonzero. The point $p_3$ has type
$\frac1{a_3}({a_1},{a_2})$. All extraction weights below refer to the lattice
\[
 N=\mathbb Z^2+\mathbb Z\frac{({a_1},{a_2})}{a_3}.
\]

\smallskip\noindent
\emph{The case $\xi_5\ne0$.}
Here $q=(m-1)/2={a_2}/{a_1}\ge1$. Put $e=1$ if $m$ is odd and
$e=2$ if $m$ is even. Write
\[
 R_0=\{x=0,\ z^2+\xi_5y^{m-1}=0\}=\sum_{j=1}^{2/e}C_j,
\]
where the $C_j$ are the irreducible components of $R_0$.
Take the extraction with ray $(e,eq)/{a_3}$. This ray is primitive:
$(e,eq)$ is a primitive integral vector and
$({a_1},{a_2})=({a_1}/e)(e,eq)$, with $\gcd({a_1}/e,{a_3})=1$ by well-formedness.
For its exceptional divisor $E$,
\[
 E^2=-\frac {a_3}{e^2q},\qquad A_S(E)=\frac{e(q+1)}{a_3}.
\]
The strict transforms satisfy
\begin{equation}\label{c6:pure-extraction-intersections}
 \widetilde L^2=-\frac2{q{a_1}},\quad
 \widetilde C_j^2=-\frac{2e}{a_1},\quad
 E\cdot\widetilde L=\frac1{eq},\quad
 E\cdot\widetilde C_j=1;
\end{equation}
all the curves $\widetilde L,\widetilde C_j$ are mutually disjoint.
Let $\widetilde H_x=\widetilde L+\sum_j\widetilde C_j$ and
\[
 t=\frac{eI}{{a_1}{a_3}},\qquad \tau=\frac{eId}{{a_0}{a_1}{a_3}},\qquad
 M=E+\frac {a_1}{2e}\widetilde H_x.
\]
The Zariski decomposition of $\mathcal D_u=\pi^*(-K_S)-uE$ is
\[
\begin{array}{c|c|c}
 u&N(u)&P(u)\\ \hline
 [0,t]&0&\mathcal D_u\\
 {[t,\tau]}&\dfrac{{a_1}(u-t)}{2e}\widetilde H_x&(\tau-u)M.
\end{array}
\]
Indeed $M\cdot\widetilde L=M\cdot\widetilde C_j=0$ and
$M^2=M\cdot E={a_0}/(2e^2q)>0$. Since $M$ is an effective
combination of these curves and $E$, it is nef. This also proves
nefness in the first chamber by interpolation and certifies the
threshold, since $\mathcal D_u\cdot M<0$ for $u>\tau$.
Thus
\[
 \operatorname{vol}(\mathcal D_u)=
 \begin{cases}
 V-{a_3}u^2/(e^2q),&0\le u\le t,\\
 {a_0}(\tau-u)^2/(2e^2q),&t\le u\le\tau,
 \end{cases}
 \qquad S(E)=\frac{eI(d+{a_0})}{3{a_0}{a_1}{a_3}}.
\]
Consequently $A_S(E)/S(E)=U_0$.

\smallskip\noindent
\emph{The case $\xi_3\ne0$.}
We have
\begin{equation}\label{c6:mixed-weight-identities}
 {a_3}=m{a_1}-{a_0},\qquad {a_2}=\frac{(2m-1){a_1}-{a_0}}{2},\qquad d=2m{a_1}-{a_0},
 \qquad m\ge2.
\end{equation}
Here ${a_0},{a_1}$ are odd and coprime: a common divisor would also
divide ${a_3}$, and if they were even so would ${a_3}$ be.
The curve $R_0=\{x=0,z^2+\xi_3y^{m-1}w=0\}$ is irreducible.
The primitive ray is $(2,m-1)/{a_3}$. For even $m$ its numerator
is primitive in $\mathbb Z^2$. For odd $m$, put $q=(m-1)/2$;
then ${a_3}$ is even and ${a_2}=q{a_1}+{a_3}/2$. Hence $(1,q)/{a_3}\notin N$
whereas $(2,2q)/{a_3}\in N$, which explains the necessary factor two.
The two new cones have indices $m-1$ and $2$.

For this extraction,
\begin{equation}\label{c6:mixed-extraction-intersections}
\begin{gathered}
 E^2=-\frac {a_3}{2(m-1)},\qquad A_S(E)=\frac{m+1}{a_3},\\
 \widetilde L^2=-\frac{2m-1}{(m-1){a_2}},\quad
 \widetilde R_0^2=-\frac2{a_1},\quad
 \widetilde L\cdot\widetilde R_0=0,\quad
 E\cdot\widetilde L=\frac1{m-1},\quad
 E\cdot\widetilde R_0=1.
\end{gathered}
\end{equation}
Set
\[
 t_L=\frac{I(m-1)}{{a_2}{a_3}},\qquad t_R=\frac{2I}{{a_1}{a_3}},\qquad
 \tau=\frac{2Im}{{a_0}{a_3}},\qquad t_L<t_R<\tau,
\]
\[
 n_L(u)=\frac {a_2}{2m-1}(u-t_L),\qquad
 n_R(u)=\frac {a_1}2(u-t_R).
\]
The negative part is
\[
 N(u)=
 \begin{cases}
 0,&0\le u\le t_L,\\
 n_L(u)\widetilde L,&t_L\le u\le t_R,\\
 n_L(u)\widetilde L+n_R(u)\widetilde R_0,&t_R\le u\le\tau.
 \end{cases}
\]
In the last chamber,
\[
 P(u)=(\tau-u)M,\qquad
 M=E+\frac {a_2}{2m-1}\widetilde L+\frac {a_1}2\widetilde R_0,
 \qquad M^2=M\cdot E=\frac {a_0}{2m-1}.
\]
Nefness and the threshold follow as above. In the middle chamber,
one may check this directly from
\[
 P(u)=\left(\frac I{a_0}-n_L(u)\right)\widetilde L
       +\frac I{a_0}\widetilde R_0+(\tau-u)E,
\]
whose intersections with $\widetilde L,\widetilde R_0,E$ are
$0,t_R-u$, and a positive number, respectively.
On $[0,\tau]$ the volume is
\[
 V-\frac {a_3}{2(m-1)}u^2
 +\frac{2m-1}{(m-1){a_2}}\max\{n_L(u),0\}^2
 +\frac2{a_1}\max\{n_R(u),0\}^2.
\]
Integration over the three chambers gives
\begin{equation}\label{c6:mixed-SE}
 S(E)=\frac I{3{a_3}}
 \left(\frac{2m}{a_0}+\frac2{a_1}+\frac{m-1}{a_2}-\frac{2m}d\right).
\end{equation}

Both extractions are plt. To record their flag data together, put
\[
 q=\frac{m-1}{2},\qquad
 e=\begin{cases}1,&\xi_5\ne0\text{ and }m\text{ odd},\\
                  2,&\text{otherwise},\end{cases}
 \qquad J=\frac I3\left(\frac1{a_0}-\frac1d\right).
\]
The stabilizers at the two torus-fixed points on $E$ have orders $eq$ and $e$. The strict transforms
of the residual components meet $E$ at smooth points; in the
mixed case with odd $m$, their two branches on the cover are
identified by the residual involution. Direct integration of
\eqref{c6:exceptional-flag-integral} gives
\begin{equation}\label{c6:extraction-flags}
\begin{array}{c|c|c}
 Q&a_E(Q)&\Phi_E(Q)\\ \hline
 E\cap\widetilde L&1/(eq)&s_L/(eq)\\
 \text{residual intersection}&1&J+I/(3ea_2)\\
 \text{other toric point}&1/e&F_0\\
 \text{all other points}&1&F_0,
\end{array}
\end{equation}
where
\[
 F_0=\begin{cases}
 \dfrac{I}{3ea_2},&\xi_5\ne0,\\[2mm]
 \dfrac{I}{3(2m-1)}
       \left(\dfrac2{a_1}+\dfrac{a_0}{2a_2d}\right),&\xi_3\ne0.
 \end{cases}
\]
Since $s_L=J+I/(3a_1)$ and $ea_2\ge a_1$, the residual entry is
at most $s_L$. In the pure case $eF_0=I/(3a_2)<s_L$.
In the mixed case, $m\ge2$, $a_0<a_1\le a_2$, and $d>2a_1$ give
\[
 F_0<\frac I9\left(\frac2{a_1}+\frac1{4a_1}\right)
      =\frac{I}{4a_1},\qquad s_L>\frac{I}{2a_1}.
\]
Thus in both cases
\[
 \max_{Q\in E}\frac{\Phi_E(Q)}{a_E(Q)}=s_L.
\]
Finally, put
\[
 \Lambda_m=\frac{2m}{a_0}+\frac2{a_1}
                    +\frac{m-1}{a_2}-\frac{2m}{d}.
\]
The chamber calculations give $A_S(E)/S(E)=3(m+1)/(I\Lambda_m)$
in both cases, using $d=ma_1$ and $2a_2=(m-1)a_1$ in the pure case.
Moreover,
\[
 \Lambda_m-\frac{3(m+1)}I s_L
 =(m-1)\left(\frac1{a_0}-\frac1{a_1}
                       +\frac1{a_2}-\frac1d\right)>0.
\]
Hence $A_S(E)/S(E)<1/s_L$. The upper bound supplied by $E$ and
\eqref{c6:exceptional-flag-bound} prove the proposition.
\end{proof}

\subsubsection{Numerical bounds and the coordinate boundary.}

For the next lemma assume $\xi_3\ne0$, use
$m=({a_0}+{a_3})/{a_1}$ and the identities \eqref{c6:mixed-weight-identities},
and put $U=U_1$.

\begin{lemma}\label{c6:mixed-numerics}
If $\xi_4\ne0$, write its monomial as $x^n z$. Then
\[
\begin{gathered}
 (2n+1){a_0}=(2m+1){a_1},\\
 {a_0}=\frac{2m+1}{g},\quad {a_1}=\frac{2n+1}{g},\quad
 g=\gcd(2m+1,2n+1).
\end{gathered}
\]
If $\xi_6\ne0$, write its monomial as $x^n$. Then
$m=\ell {a_0}$ and $n=2\ell {a_1}-1$ for some integer $\ell\ge1$.
In both cases
\begin{equation}\label{c6:mixed-numerical-bounds}
 U<\frac32,\qquad Q:=\frac{3{a_2}{a_3}}{Id}>\frac32,\qquad
 Q_L:=\frac{3{a_1}d{a_3}}{I(d^2-2{a_0}{a_2})}>\frac32.
\end{equation}
If in addition ${a_0}\le m$, then
\begin{equation}\label{c6:mixed-graph-comparison}
 \frac{m{a_1}}{I}>2,
 \qquad \frac{3{a_0}{a_2}{a_3}}{Imd}>U.
\end{equation}
\end{lemma}

\begin{proof}
The monomial degrees give the first assertions because ${a_0},{a_1}$ are
odd and coprime. In particular,
\[
 {a_0}\le2m+1,\qquad {a_1}\ge {a_0}+2,\qquad
 r:={a_0}/{a_1}\le\frac{2m+1}{2m+3}.
\]
Writing $h={a_1}-{a_0}\ge2$, the inequality $U<3/2$ is equivalent to
\[
 2{a_0}^3-h{a_0}^2(4m^2-6m-1)
 -8{a_0}h^2m(m-1)-2h^3m(2m-1)<0.
\]
For $m\ge3$, $4m^2-6m-1>2m+1\ge {a_0}$, so the first negative
term suffices. For $m=2$, odd ${a_0}\le5$ is $1,3$, or $5$.
The first two are immediate; for ${a_0}=5$ the expression decreases
with $h$ and is $-316$ at $h=2$.

The inequality $Q>3/2$ reduces to
\[
 4m^2-8mr-4m+3r^2+3r>0.
\]
The left side decreases with $r\in(0,1)$ and at the allowed
maximum equals
\[
 \frac{4(m+1)(4m^3-4m^2-9m+3)}{(2m+3)^2}>0.
\]
The cubic is one at $m=2$ and increases thereafter. For $Q_L$,
put $t=1-r$. The required expression is
\[
 2t^3+(6m-5)t^2+(4m^2-6m+5)t-2,
\]
which increases with $t\ge0$. At $t=2/(2m+3)$ it equals
$8(m+1)(4m^3-7m-1)/(2m+3)^3>0$.

Let $\beta=3{a_0}{a_2}{a_3}/(Imd)$ and suppose ${a_0}\le m$. If ${a_0}\ge3$, then
${a_2},{a_3}>(m-1){a_1}$, $d<2m{a_1}$, and $I<{a_1}$ give
\[
 \beta>\frac{3{a_0}}{2}(1-1/m)^2\ge2>U.
\]
If ${a_0}=1$, $\beta>3/2$ is equivalent to
\[
 2m(m-1){a_1}^2-(2m^2+5m-2){a_1}+m+2>0.
\]
This increases for ${a_1}\ge3$ and at ${a_1}=3$ is
$4(3m^2-8m+2)>0$ for $m\ge3$. When $m=2$ it is
$4({a_1}^2-4{a_1}+1)>0$ for odd ${a_1}\ge5$. The remaining triple
$({a_0},{a_1},m)=(1,3,2)$ has $\beta=15/11>594/601=U$.
Finally, $I<{a_1}$ and $m\ge2$ imply $m{a_1}/I>2$.
\end{proof}

\begin{lemma}\label{c6:pure-arithmetic}
Assume $\xi_5\ne0$ and put $m=d/a_1$. Then
$m\ge\max\{3,a_0\}$, $a_1-a_0\ge2$, and
\[
 U_0<\frac32\le Q:=\frac{3a_2a_3}{Id},\qquad
 Q_L:=\frac1{2S(R_1)}>\frac32,
\]
where $U_0=3a_0(a_1+a_2)/(I(d+a_0))$.
\end{lemma}

\begin{proof}
The bounds for $m$ and $a_1-a_0$ follow from the parameterizations
in Section~\ref{sec3:class6}. Using
$2a_2=(m-1)a_1$ and $2a_3=ma_1-a_0$, we obtain
\[
 \frac32-U_0=
 \frac{3(a_1-a_0)(ma_1-a_0)}
 {2(a_0+a_1)(ma_1+a_0)}>0,
\qquad
 Q-\frac32=
 \frac{3\{m(m-2)a_1-(2m-1)a_0\}}{2m(a_0+a_1)}.
\]
For $m\ge4$, the numerator in braces is greater than
$(m^2-4m+1)a_0>0$. For $m=3$, it is
$3a_1-5a_0\ge6-2a_0\ge0$.
By \eqref{c6:residual-S}, the inequality $Q_L>3/2$ is equivalent to
\[
 (a_1-a_0)m(ma_1-a_0)>a_0(a_0+a_1).
\]
Indeed its left-hand side is at least
$2a_0(3a_1-a_0)>a_0(a_0+a_1)$.
\end{proof}

\begin{proposition}\label{c6:boundary}
For every Class~6 member,
\[
 \delta_p(S)>U:=\delta_{p_3}(S)
 \qquad\text{for }p\in(H_x\cup H_y)\setminus\{p_3\}.
\]
\end{proposition}

\begin{proof}
By Proposition~\ref{c6:p3} and Lemmas~\ref{c6:mixed-numerics}
and~\ref{c6:pure-arithmetic},
\[
 \frac1{s_L}>U,\qquad
 U<\frac32\le Q=\frac{3a_2a_3}{Id},\qquad
 Q_L=\frac1{2S(R_1)}>\frac32.
\]
Here the expression for $Q_L$ agrees with that in
Lemma~\ref{c6:mixed-numerics}, by \eqref{c6:residual-S}.
Lemma~\ref{c6:line-volume} therefore proves the assertion on
$L\setminus\{p_3\}$.

It remains to treat the residual components away from $L$.
On $R_0\setminus L$ one has $y\ne0$, and on $R_1\setminus L$
one has $x\ne0$. On a uniformizing cover their residual equations
are quadratic in $z$, respectively $w$. If the corresponding
mixed monomial occurs, the derivative in $w$, respectively $z$,
is nonzero; otherwise the pure monomial forces $z\ne0$,
respectively $w\ne0$. Thus every residual prime component is
smooth on the cover at the point under consideration, and the
pair is plt there. The stabilizer order divides $a_1$ on
$R_0\setminus L$ and $a_0$ on $R_1\setminus L$.

The decompositions for an irreducible $R_0$ or $R_1$ are those of
Lemma~\ref{c6:line-volume}. For the split cases, write
$R_i=C_i^++C_i^-$, where $i\in\{0,1\}$, and set
\[
 \Gamma_i=a_{i+2}H-C_i^+.
\]
The intersections in Lemma~\ref{c6:geometry} give
\[
 \Gamma_i\cdot L=\Gamma_i\cdot C_i^-=0,\qquad
 \Gamma_i\cdot C_i^+=\frac2{a_{1-i}},\qquad
 \Gamma_i^2=\frac{2(a_{i+2}-a_i)}{a_0a_1}>0.
\]
Moreover,
\[
 \Gamma_i\equiv\frac{a_{i+2}}{a_i}(L+C_i^-)
       +\left(\frac{a_{i+2}}{a_i}-1\right)C_i^+,
\]
so $\Gamma_i$ is nef. The matrix of $L,C_i^-$ is negative
definite, with determinant
$2(a_{i+2}-a_i)/(a_{1-i}a_2a_3)>0$.
The wall and threshold for $IH-uC_i^+$ are $I/a_{i+2}$ and
$I/a_i$. After the wall the decomposition is
\[
 P(u)=\frac{I-a_i u}{a_{i+2}-a_i}\Gamma_i,\qquad
 N(u)=\frac{a_{i+2}u-I}{a_{i+2}-a_i}(L+C_i^-).
\]
Before the wall, nefness follows by interpolation between $IH$
and $(I/a_{i+2})\Gamma_i$. The threshold is exact since
\[
 (IH-uC_i^+)\cdot\Gamma_i
   =\frac2{a_{1-i}}\left(\frac I{a_i}-u\right)<0
 \qquad(u>I/a_i).
\]
The same statements hold with the two components interchanged.

The negative parts restrict to zero at points of a residual
component outside $L$: the two components of $R_0$ meet only
at $p_3$, and those of $R_1$ meet only at $p_2$.
Integration gives the following table, in which
$A_C(p)\ge1/\rho_C$ for $p\in C\setminus L$:
\[
\begin{array}{c|c|c|c}
 C&3S(C)/I&(3a_2a_3d/I)S(W^C;p)&\rho_C\\ \hline
 R_0\ \text{prime}
   &\dfrac1{a_0}+\dfrac1{2a_2}-\dfrac1d
   &\dfrac{d^2-a_0a_1}{a_1}&a_1\\[2mm]
 C_0^\pm
   &\dfrac1{a_0}+\dfrac1{a_2}-\dfrac1d
   &\dfrac{d^2-a_0(a_1+a_2)}{a_1}&a_1\\[2mm]
 R_1\ \text{prime}
   &\dfrac1{a_1}+\dfrac1{2a_3}-\dfrac1d
   &\dfrac{d^2-a_0a_1}{a_0}&a_0\\[2mm]
 C_1^\pm
   &\dfrac1{a_1}+\dfrac1{a_3}-\dfrac1d
   &\dfrac{d^2-a_1(a_0+a_3)}{a_0}&a_0.
\end{array}
\]
In every row $S(C)\le s_L$, while
\[
 \frac{A_C(p)}{S(W^C;p)}
 \ge\frac1{\rho_C S(W^C;p)}>Q\ge\frac32>U.
\]
Together with $1/S(C)\ge1/s_L>U$, the local flag inequality
proves the assertion on every residual component and completes
the proof.
\end{proof}

\subsubsection{\texorpdfstring{The open set $xy\ne0$ in Cases I and II}{The open set xy\ne0 in Cases I and II}}

In the next two propositions, $U$ denotes the mixed-$y$ value in
Proposition~\ref{c6:p3}. We use the arithmetic and numerical bounds
of Lemma~\ref{c6:mixed-numerics}.

\begin{proposition}\label{c6:open-I}
If both $y^mw$ and $x^nz$ occur, then $\delta_p(S)>U$ for every
$p\in S\setminus(H_x\cup H_y)$.
\end{proposition}

\begin{proof}
Normalize the indicated coefficients to one. Put
$g=\gcd(2m+1,2n+1)$, so ${a_0}=(2m+1)/g$ and ${a_1}=(2n+1)/g$.
Here $g$ is odd, $m\ge2$, and $\gcd({a_0},{a_1})=1$.
The invariant coordinates
\[
 u=x^{a_1}/y^{a_0},\qquad W=xw/y^m,\qquad Z=yz/x^n
\]
identify the smooth open surface $xy\ne0$ with
\begin{equation}\label{c6:I-open-equation}
 W(W+1)+u^gZ(Z+1)+f(u)=0,\qquad u\ne0,
\end{equation}
where $f(0)=0$ and $\deg f\le g-1$.
Indeed $d=g{a_0}{a_1}-{a_0}-{a_1}$, and every binary monomial has exponents
$({a_1}r-1,{a_0}(g-r)-1)$ with $1\le r\le g-1$; after division by
$y^{2m}/x$ it becomes $u^r$. This also retains an allowed pure
$x$-term when ${a_0}=1$.

Suppose $g\ge3$. Complete the squares to obtain
\[
 V^2+u^gZ'^2+P(u)=0,\qquad
 V=W+\tfrac12,\quad Z'=Z+\tfrac12,
\]
where $P=f-(1+u^g)/4$ and $P(0)=-1/4$.
Fix $p=(u_0,V_0,Z'_0)$ and use the affine polynomial
\[
 Q_s(u)=V_0+s(u-u_0).
\]
Choose $s$ so that $Q_s(0)\ne\pm1/2$; this excludes at most two
values because $u_0\ne0$. If $Z'_0=0$ and $V_0\ne0$, exclude also
$P'(u_0)+2V_0s=0$. If both $Z'_0,V_0$ vanish, smoothness of the
surface already gives $P'(u_0)\ne0$. Thus the graph $V=Q_s(u)$
is smooth at $p$. It is prime because
\[
 Z'^2=-\frac{P+Q_s^2}{u^g}
\]
has an odd-order pole at zero and hence is not a square in
$\mathbb C(u)$.

Since $m\ge {a_0}$, its homogenization is the polynomial
\[
 G=xw+\tfrac12y^m-y^mQ_s(x^{a_1}/y^{a_0}),\qquad \deg G=m{a_1}.
\]
On $x=0$ it is $(1/2-Q_s(0))y^m$, excluding any residual component
of $H_x$. On $y=0$ its equation is linear in $w$ on $x\ne0$;
the residual curve of $H_y$ is linear in $z$ there, so it is not
a component. The only boundary component is $L$, with multiplicity
one: $xw$ has order one at its generic point and all other terms
have order at least two. Hence
\[
 \operatorname{div}_S(G)=L+T,\qquad T\equiv m{a_1}H-L,
\]
where $T$ is irreducible and smooth at $p$. Lemma~\ref{c6:moving}
gives the two comparison constants $m{a_1}/I$ and
$3{a_0}{a_2}{a_3}/(Imd)$, both greater than $U$ by
Lemma~\ref{c6:mixed-numerics}.

If $g=1$, then ${a_0}=2m+1\ge5$, ${a_1}=2n+1\ge7$, and $f=0$.
For the prescribed point $p=(u_0,W_0,Z_0)$, choose $\lambda$
arbitrarily unless $Z_0=-1/2$, in which case require
$\lambda\ne4(2W_0+1)$. Set
\[
 \psi_s(W)=u_0+\lambda(W-W_0)+s(W-W_0)^2.
\]
Choose $s\ne0$ such that $\psi_s(0)\psi_s(-1)\ne0$ and
$\lambda^2-4su_0\ne0$. Only finitely many values are excluded:
when $W_0=0$ or $-1$ the corresponding value of $\psi_s$ is the
nonzero constant $u_0$, and otherwise its coefficient of $s$ is
nonzero. The last condition makes both roots simple.

On $u=\psi_s(W)$ the equation is
\[
 (Z+\tfrac12)^2=\tfrac14-\frac{W(W+1)}{\psi_s(W)}.
\]
Each simple root of $\psi_s$ is different from $0,-1$ and gives a
simple pole, so the graph is prime. It is smooth at $p$:
the derivative in $Z$ is nonzero unless $Z_0=-1/2$, and in that
case the derivative in $W$ is $2W_0+1-\lambda/4\ne0$.
Writing $\psi_s=c_2W^2+c_1W+c_0$, the homogeneous equation is
\[
 G=x^{a_1}-c_2x^2w^2y-c_1xwy^{m+1}-c_0y^{a_0},\qquad \deg G={a_0}{a_1}.
\]
Its restrictions to $x=0,y=0$ are $-c_0y^{a_0},x^{a_1}$, so $L$ is its
only boundary component. At the generic point of $L$, both $x,y$
have order one. The unique term of order three is
$-c_2x^2w^2y$, while all other terms have order at least four.
Therefore $\operatorname{div}_S(G)=3L+T$, with
$T\equiv {a_0}{a_1}H-3L$ irreducible and smooth at $p$.
The constants in Lemma~\ref{c6:moving} are now ${a_0}{a_1}/I>{a_0}\ge5$ and
$3{a_2}{a_3}/(Id)>3/2>U$. This proves the assertion for every prescribed
point, including those with $z=0$ or $w=0$.
\end{proof}

\begin{proposition}\label{c6:open-II}
If $y^mw$ and a pure $x^n$ occur, then $\delta_p(S)>U$ for every
$p\in S\setminus(H_x\cup H_y)$.
\end{proposition}

\begin{proof}
Write $m=\ell {a_0}$, $n=2\ell {a_1}-1$, and retain the nonzero coefficients
$\xi_3,\xi_6$ of these monomials. Here ${a_0},{a_1}$ are odd and coprime.
On $xy\ne0$ use
\[
 u=\frac{y^{a_0}}{x^{a_1}},\qquad
 V=\frac w{x^{\ell {a_1}-1}}+\frac{\xi_3}{2}u^\ell,\qquad
 Z=\frac{z\,y^{({a_0}+1)/2}}{x^{((2\ell+1){a_1}-1)/2}}.
\]
These are invariant coordinates, and the equation is
\begin{equation}\label{c6:II-open-equation}
 Z^2+\gamma Z+u\{V^2+P(u)\}=0.
\end{equation}
The polynomial $P$ has degree $2\ell$, constant term $\xi_6$, and
leading coefficient $-\xi_3^2/4$. The coefficient $\gamma$ is zero
unless a mixed $x$-term also occurs. Such overlap forces ${a_0}=1$:
the degree identities give ${a_0}\mid {a_2}$, hence ${a_0}\mid {a_1}$, whereas
$\gcd({a_0},{a_1})=1$. For ${a_0}=1$ its contribution is exactly the linear
term $\gamma Z$ in \eqref{c6:II-open-equation}. Binary terms contribute
only powers $u^r$ with $0\le r\le2\ell-1$ before completing the square.

Fix $p=(u_0,V_0,Z_0)$ and set $Q_s(u)=V_0+s(u-u_0)$.
Exclude the finite set of $s$ for which $Q_s(0)^2+\xi_6=0$.
If $\ell=1$, exclude also $s=\pm\xi_3/2$; if $\ell\ge2$ the
coefficient of $u^\ell$ in $Q_s$ is zero and this condition is
automatic. If $2Z_0+\gamma=0$ and $V_0\ne0$, require
\[
 V_0^2+P(u_0)+u_0P'(u_0)+2u_0V_0s\ne0.
\]
This excludes one more value. If also $V_0=0$, the same expression
is nonzero by smoothness of the open surface. The graph $V=Q_s(u)$
is consequently smooth at $p$. It is prime since
\[
 (Z+\gamma/2)^2=\gamma^2/4-u(P+Q_s^2)
\]
has odd degree $2\ell+1$ and is not a square in $\mathbb C(u)$.

The homogeneous equation is
\[
 G=xw+\frac{\xi_3}{2}y^m-x^{\ell {a_1}}Q_s(y^{a_0}/x^{a_1}),\qquad \deg G=m{a_1}.
\]
On $x=0$ its nonzero coefficient of $y^m$ excludes the residual
curve of $H_x$. On $y=0$ it is
$x(w-Q_s(0)x^{\ell {a_1}-1})$. If $\gamma=0$, the condition
$Q_s(0)^2+\xi_6\ne0$ excludes both residual components of $H_y$.
If $\gamma\ne0$, the residual equation is linear in $z$ on $x\ne0$,
so again it is not a component of $G$. Thus
$\operatorname{div}_S(G)=L+T$, with multiplicity one along $L$
from the term $xw$. The curve $T\equiv m{a_1}H-L$ is irreducible and
smooth at $p$. Since ${a_0}\le m$, Lemmas~\ref{c6:moving} and
\ref{c6:mixed-numerics} give $\delta_p(S)>U$.
\end{proof}

\subsubsection{\texorpdfstring{The open set $xy\ne0$ in Case III}{The open set xy nonzero in Case III}}

\begin{proposition}\label{c6:caseIII-complement}
If $y^m$ and $x^nz$ occur, then $\delta_p(S)>U$ for every
$p\in S\cap\{xy\ne0\}$, where
$U=3{a_0}({a_1}+{a_2})/(I(d+{a_0}))$.
\end{proposition}

\begin{proof}
The integers ${a_0},{a_1}$ are odd and coprime, and there is an integer
$\ell\ge1$ such that
\begin{equation}\label{c6:III-parameters}
 m=2\ell {a_0}-1,\qquad n=\ell {a_1},\qquad
 t=\ell {a_0}-1\ge1,\qquad {a_2}=t{a_1}.
\end{equation}
These are the Case III parameters of Section~\ref{sec3:class6}.
In particular, $a_2\ge2a_1$ except when $a_0=1,\ell=2$,
in which case $a_2=a_1$.

Normalize the coefficients of $y^m$
and $x^nz$ to one. Use the invariant coordinates
\[
 u=x^{a_1}/y^{a_0},\qquad Z=z/y^t,\qquad
 W=\frac{w}{x^{({a_1}-1)/2}y^{\,t-({a_0}-1)/2}}.
\]
After setting $V=Z+u^\ell/2$, the equation is
\begin{equation}\label{c6:III-open-equation}
 uW^2+V^2+P(u)=0,
\end{equation}
where $P(0)=1$, $\deg P=2\ell$, and its leading coefficient is
$-1/4$. In fact the binary terms have degree at most $2\ell-1$
in $u$; this also holds for an additional pure $x$-term, which can
occur together with $x^nz$ only when ${a_0}=1$.

For a prescribed $p=(u_0,V_0,W_0)$ set $Q_s(u)=V_0+s(u-u_0)$.
Choose $s$ so that $Q_s(0)\ne\pm i$, and, if $\ell=1$, so that
$s\ne\pm1/2$. If $W_0=0$ and $V_0\ne0$, exclude also
$P'(u_0)+2V_0s=0$. If both $W_0,V_0$ vanish, smoothness of the
surface implies $P'(u_0)\ne0$. Only finitely many slopes are excluded.
The curve cut out by $V=Q_s(u)$ on $S\cap\{xy\ne0\}$ is smooth at $p$.
Its equation is
\[
 W^2=-\frac{P+Q_s^2}{u}.
\]
The rational function on the right has a pole of odd order $2\ell-1$
at infinity and hence is not a square in $\mathbb C(u)$. Thus the
curve is irreducible.

Homogenizing gives
\[
 G=yz+\frac{x^n}{2}-y^{\ell {a_0}}Q_s(x^{a_1}/y^{a_0}),\qquad \deg G=q={a_1}+{a_2}.
\]
Its generic order along $L$ is one, from $yz$. On $x=0$ it equals
$y(z-Q_s(0)y^t)$, so $Q_s(0)\ne\pm i$ excludes the two residual
components of $H_x$. On $y=0$ it is a nonzero multiple of $x^n$,
by the condition on $s$ if $\ell=1$. Hence
$\operatorname{div}_S(G)=L+T$, with $T\equiv({a_1}+{a_2})H-L$ irreducible
and smooth at $p$.
Lemma~\ref{c6:moving} gives the two constants
\[
 \frac{{a_1}+{a_2}}{I},\qquad \frac{3{a_0}{a_1}{a_2}{a_3}}{I({a_1}+{a_2})d}.
\]
The first exceeds $U$ because $d>2{a_0}$. If ${a_2}\ge2{a_1}$, the second,
divided by $U$, is
\[
 \frac{{a_1}{a_2}{a_3}(d+{a_0})}{({a_1}+{a_2})^2d}>
 \frac{{a_1}{a_2}^2}{({a_1}+{a_2})^2}\ge\frac{4{a_1}}{9}>1.
\]
In the exceptional pattern ${a_0}=1,\ell=2$, one has ${a_2}={a_1}$,
${a_3}=(3{a_1}-1)/2$, $d=3{a_1}$, and the exact ratio is
$(9{a_1}^2-1)/(24{a_1})>1$ for ${a_1}\ge3$.
This proves the assertion on $xy\ne0$.
\end{proof}

\subsubsection{\texorpdfstring{The open set $xy\ne0$ in Case IV}{The open set xy nonzero in Case IV}}

\begin{proposition}\label{c6:case4-outside}
Suppose that $\xi_5\xi_6\ne0$. Then
\[
 \delta_p(S)>U:=\frac{3a_0(a_1+a_2)}{I(d+a_0)}
 \qquad\text{for every }p\in S\cap\{xy\ne0\}.
\]
\end{proposition}

\begin{proof}
If $\xi_4\ne0$, Proposition~\ref{c6:caseIII-complement} applies.
We may therefore assume that $\xi_4=0$; also $\xi_3=0$ by
Proposition~\ref{c6:p3}. Thus
\[
 xw^2+yz^2+f(x,y)=0,\qquad
 f(0,y)=\xi_5y^m,\quad f(x,0)=\xi_6x^n.
\]
The degree and well-formedness conditions of Section~\ref{sec3:class6} give
\begin{equation}\label{c6:case4-arithmetic}
 d=a_0a_1\ell,\quad m=a_0\ell,\quad n=a_1\ell,\quad
 a_2=\frac{a_1(m-1)}2,\quad a_3=\frac{a_0(n-1)}2.
\end{equation}
Here $g=\gcd(a_0,a_1)\in\{1,2\}$. If $g=1$, then $a_0,a_1,\ell$
are odd; if $g=2$, then $a_0=2a$, $a_1=2b$ with $a,b$ odd and
coprime. In either case $m\ge3$ and $n\ge m+2$, so
\begin{equation}\label{c6:case4-numerics}
 U=\frac{3a_1(m+1)}{(a_0+a_1)(n+1)},\qquad
 R:=\frac{n^2-1}{n(m+1)}>1.
\end{equation}

Suppose that $C\sim_{\mathbb Q}eH$ is a prime curve, $(S,C)$ is plt at $p$,
and $A_C(p)=1/r$. Then the local flag inequality gives
\begin{equation}\label{c6:case4-flag}
 \delta_p(S)\ge
 \min\left\{\frac{3e}{I},
             \frac{3a_0a_1a_2a_3}{rIde}\right\}.
\end{equation}
Indeed $S(C)=I/(3e)$ and $S(W^C;p)=Ied/(3a_0a_1a_2a_3)$.
The second entry in \eqref{c6:case4-flag}, divided by $U$, is
$a_0a_2R/(re)$. Hence both entries exceed $U$ whenever
\begin{equation}\label{c6:case4-degree-criterion}
 a_2\le e,\qquad re\le a_0a_2.
\end{equation}
For the first entry use $3a_2/I>3>U$, where $U<3/2$ follows from
Lemma~\ref{c6:pure-arithmetic}.

\smallskip\noindent
\emph{The odd branch.}
Suppose $g=1$ and put $h=(m-1)/2$. On $xy\ne0$, the invariant coordinates
\[
 T=x^{a_1}/y^{a_0},\qquad Z=z/y^h,\qquad W=w/x^{(n-1)/2}
\]
identify this smooth open surface with
\begin{equation}\label{c6:case4-odd-model}
 T^\ell W^2+Z^2+F(T)=0,\qquad
 T\ne0,\quad \deg F=\ell,\quad F(0)=\xi_5\ne0.
\end{equation}
Fix $p=(T_0,Z_0,W_0)$ and take $q(T)=\alpha+\beta T$ with
$q(T_0)=Z_0$, $\beta\ne0$, and $\alpha^2+F(0)\ne0$.
If $W_0=0$, also require $2Z_0\beta+F'(T_0)\ne0$.
Only finitely many slopes are excluded: when $Z_0=W_0=0$,
smoothness already gives $F'(T_0)\ne0$.
The graph $Z=q(T)$ is smooth at $p$ and prime, since
\[
 W^2=-\frac{q(T)^2+F(T)}{T^\ell}
\]
has an odd pole at $T=0$.

If $\ell\ge3$, then $h\ge a_0$ and the graph homogenizes to
\begin{equation}\label{c6:case4-odd-curve}
 G=z-\alpha y^h-\beta x^{a_1}y^{h-a_0}=0.
\end{equation}
It has no boundary component: its $z$-coefficient excludes $L$,
the condition $\alpha^2+\xi_5\ne0$ excludes the residual components
of $H_x$, and its restriction to $H_y$ is linear in $z$.
Thus $C=\operatorname{div}_S(G)$ is prime, with $e=a_2$ and $r=1$,
and \eqref{c6:case4-degree-criterion} applies.

If $\ell=1$, then $a_0=m\ge3$, $h=(a_0-1)/2$, and instead use
\[
 G=z y^{a_0-h}-\alpha y^{a_0}-\beta x^{a_1}.
\]
The same restrictions exclude all residual boundary components.
At the generic point of $L$, its first term has the unique smallest
order $a_0-h=(a_0+1)/2$. Hence
\[
 \operatorname{div}_S(G)=\frac{a_0+1}{2}L+C,
 \qquad C\equiv a_0a_1H-\frac{a_0+1}{2}L,
\]
where $C$ is prime and smooth at $p$. Lemma~\ref{c6:moving} gives
\[
 \delta_p(S)>
 \min\left\{\frac{a_0a_1}{I},\frac{3a_2a_3}{Id}\right\}>U:
\]
the first entry exceeds $a_0\ge3$, and the second is at least
$3/2$ by Lemma~\ref{c6:pure-arithmetic}.

\smallskip\noindent
\emph{The even branch.}
Write $a_0=2a$, $a_1=2b$ as above. The invariant coordinates
$T=x^b/y^a$ and $Z=z^2/y^{m-1}$ extend to a presentation
\begin{equation}\label{c6:case4-even-model}
 V^2=-TZ(Z+F(T)),\qquad T\ne0,\quad
 \deg F=2\ell,\quad F(0)=\xi_5.
\end{equation}
For completeness, choose $u,v\in\mathbb Z$ with $au+bv=1$ and set
$r_0=x^uy^v$. Then $x=r_0^aT^v$, $y=r_0^bT^{-u}$ and
\[
 V=T^{um-(u-v-1)/2}\frac{zw}{r_0^{(a_2+a_3)/2}}
\]
is regular on $xy\ne0$ and has the displayed square. The exponents
are integral, since $u-v$ is odd and $a_2,a_3$ are odd.
The degree-zero localized ring is generated over
$\mathbb C[T,T^{-1}]$ by invariant multiples of $z^2,w^2,zw$;
eliminating $w^2$ proves the asserted presentation, including at $z=w=0$.

First suppose $z(p)=w(p)=0$. Quasi-smoothness gives a nonzero
derivative in the base direction, so on the uniformizing cover
$(z,w)$ are local coordinates, with residual action
$\mu_2:(z,w)\mapsto(-z,-w)$. The curve $H_z$ is prime: its equation
is $xw^2+f(x,y)=0$, and $-f/x$ has odd $x$-adic valuation.
The inverse image of $H_z$ on the uniformizing cover is smooth at the point
over $p$, so $A_{H_z}(p)=1/2$.
Thus $(e,r)=(a_2,2)$ satisfies \eqref{c6:case4-degree-criterion}.

For all remaining points write $p=(T_0,Z_0,V_0)$ and choose
$q(T)=\alpha+\beta T$ through $(T_0,Z_0)$, with $\beta\ne0$,
$\alpha\ne-F(0)$, and simple root $t\ne0$ satisfying $F(t)\ne0$.
If $Z_0\ne0$, these conditions exclude only finitely many slopes.
If $Z_0=0$, the root is necessarily $t=T_0$; our assumption then
implies $w(p)\ne0$ and $F(T_0)\ne0$, so the same conditions hold.
When $V_0=0$ and $Z_0\ne0$, exclude also $\beta=-F'(T_0)$.
The graph is prime because $-Tq(T)(q(T)+F(T))$ has a simple zero
at $t$. It is smooth at $p$: if $V_0\ne0$ this is immediate;
otherwise the derivative of this polynomial at $T_0$ is
$-T_0Z_0(\beta+F'(T_0))$ when $Z_0\ne0$, and
$-T_0\beta F(T_0)$ when $Z_0=0$.

The graph homogenizes to
\begin{equation}\label{c6:case4-even-curve}
 G=z^2-\alpha y^{m-1}-\beta x^b y^{m-1-a}=0.
\end{equation}
Here $m-1-a>0$: for $a=1$ one has $\ell\ge2$, and otherwise
$a\ge3$. The $z^2$ term excludes $L$, the restriction to $H_y$
excludes its residual components, and $\alpha\ne-\xi_5$ excludes
the residual curve of $H_x$. Consequently $C=\operatorname{div}_S(G)$
is prime and smooth at $p$. Its flag has $(e,r)=(2a_2,1)$, which
again satisfies \eqref{c6:case4-degree-criterion}.
\end{proof}

\subsubsection{The global formula and the stability classification.}

\begin{proof}[Proof of Theorem~\ref{c6:main}]
Proposition~\ref{c6:p3} computes $\delta_{p_3}(S)$, and
Proposition~\ref{c6:boundary} gives the strict lower bound on
$(H_x\cup H_y)\setminus\{p_3\}$. On $xy\ne0$, use
Propositions~\ref{c6:open-I} and~\ref{c6:open-II} when $\xi_3\ne0$,
and Propositions~\ref{c6:caseIII-complement} and~\ref{c6:case4-outside}
when $\xi_5\ne0$. The alternatives are exhaustive by the
monomial lemmas in Section~\ref{sec3:class6}. Thus
$\delta(S)=\delta_{p_3}(S)$, and $\delta_p(S)>\delta_{p_3}(S)$
for every $p\ne p_3$.
When $d=ma_1$, substitution of $2a_2=(m-1)a_1$ into
\eqref{c6:global-formula} gives \eqref{c6:global-pure}.
\end{proof}

\begin{corollary}\label{c6:four-formulas}
For the four monomial patterns in Section~\ref{sec3:class6} the following
formulas hold, with $m,n$ as specified in each line:
\begin{enumerate}
\item If $y^{m_1}w$ and $x^{n_1}z$ occur, put $m=m_1$, $n=n_1$.
Then
\[
\delta(S)=
\frac{3(m+1)}
{(m+n+1)\left(
\dfrac{2m}{2m+1}+\dfrac2{2n+1}
+\dfrac{m-1}{2mn-n-1}-\dfrac{2m}{4mn-1}\right)}.
\]
\item If $y^{m_1}w$ and $x^{n_2}$ occur, put $m=m_1$, $n=n_2$.
Then
\[
\delta(S)=
\frac{6(m+1)}
{(2m+n+1)\left(
1+\dfrac2{n+1}+\dfrac{2(m-1)}{2mn-n-1}-\dfrac1n\right)}.
\]
\item If $y^{m_2}$ and $x^{n_1}z$ occur, put $m=m_2$, $n=n_1$.
Then
\[
 \delta(S)=
 \frac{6n(m+1)^2}{(m+2n+1)(2mn+m+1)}.
\]
\item If $y^{m_2}$ and $x^{n_2}$ occur, put $m=m_2$, $n=n_2$.
For both parity branches,
\[
 \delta(S)=\frac{3n(m+1)}{(m+n)(n+1)}.
\]
\end{enumerate}
Parameters are restricted by the well-formedness, quasi-smoothness,
integrality and ordering conditions of Section~\ref{sec3:class6}. The formulas
agree when the monomial patterns overlap.
\end{corollary}

\begin{proof}
Substitute the corresponding weights of Section~\ref{sec3:class6} into
Theorem~\ref{c6:main}. The common divisor used to normalize the
weights cancels in each expression.
\end{proof}

\begin{corollary}\label{c6:stability-criterion}
Let $U$ be the value in Theorem~\ref{c6:main}. Then $U\ne1$.
The surface $S$ is uniformly K-stable if $U>1$ and K-unstable
if $U<1$. In particular, K-semistability and uniform K-stability
are equivalent in Class~6.

If $\xi_5\ne0$, put $k=(a_1-a_0)/2$. Then $S$ is uniformly
K-stable if and only if
\[
 (I-3k)a_2+I^2-3k^2>0.
\]
For the fourth monomial pattern, this is equivalent to
\[
 m(2n-1)>n(n-2).
\]
\end{corollary}

\begin{proof}
Suppose $U=1$. In the mixed case, clearing denominators and
reducing modulo $a_1$, using $2a_2\equiv d\equiv-a_0$, gives
$a_1\mid a_0^4$. This contradicts $\gcd(a_0,a_1)=1$ and $a_0<a_1$.
In the pure case, the same procedure gives $a_1\mid a_0^2$,
which excludes the coprime branch. In the even branch of
Section~\ref{sec3:class6}, write $a_0=2a$, $a_1=2b$, where $a,b$
are odd and coprime and $b>a$. Then $b\mid2$, again a contradiction.
The stability assertions follow from Theorem~\ref{delta and k-stable}.
Finally, in the pure case
\[
 U-1=\frac{(I-3k)a_2+I^2-3k^2}{2I(a_2+I)},
\]
while for the fourth monomial pattern
\[
 U-1=\frac{m(2n-1)-n(n-2)}{(m+n)(n+1)}.
\]
\end{proof}

\begin{remark}
The stability condition is essential. For example, a quasi-smooth
member $S_{15}\subset\mathbb P(1,5,5,7)$ has $m=3$, $n=15$
in the fourth pattern, and hence $\delta(S)=5/8$.
\end{remark}

%---------------------------------------------------------------------%
\section{The infinite series and sporadic cases}\label{sec:remaining-tables}

Let \(S=S_d\subset\PP(a_0,a_1,a_2,a_3)\) be a quasi-smooth
well-formed del Pezzo hypersurface with ordered weights. Assume that its
quintuple lies outside Classes~1--6. It then occurs in Table~A1 or A2
of~\cite{Erik}. We write \(x,y,z,w\) for the coordinates, \(H=\mcO_S(1)\),
and \(-K_S\sim_{\QQ}IH\).

\begin{theorem}\label{thm:remaining-classification}
The surface \(S\) is K-stable if and only if at least one of
the following conditions holds.
\begin{enumerate}
\item \(I<3a_0/2\).
\item \(I=2\), \(a_0=1\), and the quintuple is different from
\((1,6,9,13;27)\) and \((1,9,15,22;45)\).
\item The quintuple is \((2,7,10,15;30)\), \((3,7,8,12;24)\), or
\[
 \left(7,2m+1,3m-2,\frac{9m+1}{2};9m+1\right),
 \qquad m\in\{11,13,15,19,21\}.
\]
\end{enumerate}
Every other admissible surface in these two tables outside Classes~1--6 is K-unstable. In particular, no strictly K-semistable surface occurs.
\end{theorem}

\subsection{Reduction and known cases}\label{sec:remaining-reduction}

Every entry in Tables~A1 and~A2 of~\cite{Erik} satisfies $I<a_0+a_1$, or equivalently $d>a_2+a_3$. Thus every surface under consideration has finite automorphism group by~\cite[Theorem~6.5(i)]{ST24}. In particular, K-polystability implies uniform K-stability by~\cite[Theorem~1.6]{LXZ22}.

Suppose first that $I<3a_0/2$. If $I=1$, then $S$ admits an orbifold
K\"ahler--Einstein metric by~\cite[Corollary~1.8]{CPS21}. Assume that $I>1$.
The first exceptional family in~\cite[Corollary~1.16]{CS13} lies in
Class~6 when $k>0$, while for $k=0$ well-formedness forces $I=1$.
Thus~\cite[Corollary~1.16]{CS13} applies except in the following cases.
For $(2,3,4,7;14)$, one has $\alpha(S)=1$ by~\cite{CPS10}. In the six
remaining cases, \cite[Theorem~1.9]{CPS21} gives $\delta(S)\geq 65/64$.
Hence $S$ is uniformly K-stable whenever $I<3a_0/2$.

Now suppose that $I>3a_0$. The divisor $H_x=(x=0)|_S\sim_{\QQ}a_0H$ gives
\[
  \delta(S)\leq 3\alpha(S)\leq \frac{3a_0}{I}<1.
\]
It remains to consider the range
\begin{equation}\label{eq:table-middle-range}
                       3a_0/2\le I\le 3a_0.
\end{equation}

\begin{lemma}\label{lem:paemurru-table-reduction}
Of the admissible quintuples in the range \eqref{eq:table-middle-range}, ten have index two and six have index three. Table~\ref{tab:a1-middle-parameters} lists the remaining nineteen, all of higher index.
\end{lemma}

\begin{proof}
Write $R_j(n)$ for the $j$-th row of Table~A1 of~\cite{Erik} at parameter $n$, in the printed order. In rows $R_1,\ldots,R_6$ we have $(a_0,I)=(1,n)$, and in $R_7$ we have $(a_0,I)=(1,2n)$. These rows contribute seven quintuples of index two and six of index three. The only contributions from Table~A2 are the three index-two quintuples
\[
 (1,3,4,6;12),\qquad (1,4,6,9;18),\qquad (1,6,10,15;30).
\]
Indeed its indices are at most seven, and for $I=3,4,5,6,7$ the smallest first weights are $5,5,6,11,11$, respectively. All other index-two entries have $a_0\geq2$. Thus no quintuple of index three in the remaining range has $a_0=2$. For \(R_1(3),\ldots,R_6(3)\), the triples \((a_1,a_2,a_3)\) are, in order,
\[
 (7,9,13),\ (7,9,14),\ (9,13,20),\ (13,22,33),\ (14,23,35),\ (15,25,37).
\]

The first three higher-index rows of Table~\ref{tab:a1-middle-parameters} are
\[
\begin{aligned}
 R_8(n)&=(2,6n-3,8n-4,12n-7;24n-12),\\
 R_9(n)&=(2,6n+1,8n+2,12n+3;24n+6),\\
 R_{10}(n)&=(3,6n+1,6n+2,9n+3;18n+6).
\end{aligned}
\]
The remaining higher-index rows have one of the forms
\begin{align*}
 B_k&=\bigl(7,2k,3k,(9k-7)/2;9k\bigr),\\
 A_m&=\bigl(7,2m+1,3m-2,(9m+1)/2;9m+1\bigr).
\end{align*}
\begin{table}[htbp]
\caption{Admissible higher-index parameters in the remaining range.}
\label{tab:a1-middle-parameters}
\centering\small
\begin{tabular}{@{}lll@{}}
\hline
Family & $I$ & Admissible parameters\\
\hline
$R_8$  & $2n$   & $n=2,3$\\
$R_9$  & $2n+2$ & $n=1,2$\\
$R_{10}$ & $3n+3$ & $n=1,2$\\
$B_k$ & $(k+7)/2$  & $k=17,25,29,33$\\
$A_m$ & $(m+11)/2$ & $m=11,13,15,19,21,23,25,27,29$\\
\hline
\end{tabular}
\end{table}

To verify the last two rows, substitute $k=a_1/2$ in $R_{11},\allowbreak R_{14},\allowbreak R_{16},\allowbreak R_{18},\allowbreak R_{20},\allowbreak R_{22}$. This gives $B_k$ with $14\leq k\leq35$, where the six rows cover the odd residues modulo $14$ prime to~$7$. Since $d=9k$ is odd, well-formedness requires $(9k-7)/2$ to be odd, that is, $k\equiv1\pmod4$. These conditions give the four listed values. In $R_{12},\allowbreak R_{13},\allowbreak R_{15},\allowbreak R_{17},\allowbreak R_{19},\allowbreak R_{21}$, substitution of $m=(a_1-1)/2$ gives $A_m$ with $10\leq m\leq31$. These rows cover the odd residues modulo $14$ with $m\not\equiv3\pmod7$, giving the nine listed values. The admissibility criterion of~\cite[Theorem~2.2]{Erik} applies to each of the retained entries. The rows following $R_{22}$ have $(a_0,I)$ equal to one of $(2,1),(3,2),(4,2),(6,4),(8,6),(9,6)$, all of which satisfy $I<3a_0/2$. This exhausts both tables.
\end{proof}

For eight of the ten index-two quintuples in Lemma~\ref{lem:paemurru-table-reduction}, every quasi-smooth member is K-polystable by~\cite{KNW22}. The two exceptions in Theorem~\ref{thm:remaining-classification}(2) are $R_7(1)$ and $R_6(2)$, respectively. The K-instability of the corresponding surfaces was proved in~\cite{KW21} and also follows from Proposition~\ref{prop:a1-unstable}.
The K-instability of the six index-three families $R_1(3),\ldots,R_6(3)$
was proved in~\cite{KNW23}. Proposition~\ref{prop:a1-unstable} gives
another proof for all six families.
\enlargethispage{2\baselineskip}

\subsection{Destabilizing valuations}\label{sec:remaining-unstable}

\begin{lemma}\label{lem:weighted-hilbert-valuation}
Let $S=\{F=0\}$ be a quasi-smooth well-formed del Pezzo hypersurface.
Let $q=(q_0,q_1,q_2,q_3)$ be a nonnegative integral weight vector whose
only zero entry is $q_j$. Assume that $F_0=\operatorname{in}_q F$ is
irreducible and has positive $q$-weight $M$. Then the quotient weight
filtration induces a positive multiple $v$ of a divisorial valuation
centred at $p_j$, and
\begin{equation}\label{eq:weighted-hilbert-valuation}
 A_S(v)=\sum_i q_i-M,\qquad
 S_S(v)=\frac I3\left(\sum_i\frac{q_i}{a_i}-\frac Md\right).
\end{equation}
\end{lemma}

\begin{proof}
Put $R=\CC[x,y,z,w]/(F)$. Since $\operatorname{gr}_q R$ is
isomorphic to $\CC[x,y,z,w]/(F_0)$ and $F_0$ is irreducible, the
filtration order defines a valuation. On the chart $x_j\ne0$ its restriction to the function field
of $S$ is the exceptional valuation of the normalized weighted blowup,
up to scaling. Equivalently, one may blow up the uniformizing chart
with the three positive weights and descend to its cyclic quotient.
With the normalization of $v$ determined by $q$, adjunction gives
$A_S(v)=\sum_i q_i-M$.

For the second formula, the bigraded Hilbert series is
\[
 H(t,z)=\frac{1-t^dz^M}{\prod_i(1-t^{a_i}z^{q_i})}.
\]
Write \(P=\prod_i a_i\) and \(B=\sum_i q_i/a_i-M/d\). In degree \(\ell\), the dimension \(h_\ell\) and total filtration weight \(w_\ell\) are the coefficients of \(t^\ell\) in \(H(t,1)\) and \((z\partial_z H)(t,1)\), respectively. Expansion at \(t=1\) gives
\[
 h_\ell=\frac{d}{2P}\ell^2+O(\ell),\qquad
 w_\ell=\frac{dB}{6P}\ell^3+O(\ell^2).
\]
The other roots of unity contribute lower-order terms by
well-formedness. For sufficiently divisible $k$, a power of $x_j$ trivializes
$-kK_S$ on this chart and has valuation zero. Thus
$S_S(v)=\lim_{k\to\infty} w_{kI}/(kh_{kI})=IB/3$.
\end{proof}

In the $F_0$ column of Table~\ref{tab:a1-higher-certificates}, coefficients
are suppressed. The first two indicated monomials have nonzero
coefficients. Only terms of ambient degree $d$ are retained. In type B, $e=(d-a_0)/a_1$.

\begin{proposition}\label{prop:a1-unstable}
Every quasi-smooth surface corresponding to one of the twenty quintuples
in Table~\ref{tab:a1-higher-certificates} is K-unstable. More precisely, with $q$
as indicated and $M$ the common $q$-weight of the monomials in $F_0$,
each member satisfies
\begin{equation}\label{eq:a1-valuation-ratio}
 \delta(S)\leq R(q):=
 \frac{3(\sum_i q_i-M)}
 {I(\sum_i q_i/a_i-M/d)}.
\end{equation}
\end{proposition}

\begin{table}[htbp]
\caption{Destabilizing valuations. The last column takes the maximum
over the quintuples of each type.}\label{tab:a1-higher-certificates}\label{tab:a1-low-certificates}
\centering\small\setlength{\tabcolsep}{4pt}
\begin{tabular}{@{}ccllc@{}}
\hline
Type & $q$ & Monomials of $F_0$ & Quintuples & $\max R(q)$\\
\hline
A & $(12,3,4,0)$ & $xw^2,y^4,z^3$ & $R_8(2),R_8(3)$ & $63/76$\\
B & $(6,0,2,3)$ & $xy^e,z^3,w^2$ & $R_9(2),R_{10}(2),R_4(3)$ & $55/67$\\
C & $(9,2,3,0)$ & $xw^2,z^3,y^3z$ & $B_{17},B_{25},B_{29},B_{33}$ & $119/128$\\
  & & & $R_7(1),R_6(2),R_6(3)$ &\\
D & $(6,2,0,3)$ & $xz^3,w^2,y^3z$ & $A_{23},A_{25},A_{27},A_{29}$ & $4935/5032$\\
  & & & $R_3(3)$ &\\
E & $(6,3,2,0)$ & $xw^2,z^3,wy^2$ & $R_1(3)$ & $7/9$\\
F & $(4,1,0,2)$ & $xz^3,w^2,wy^2,y^4$ & $R_2(3)$ & $21/29$\\
G & $(10,2,0,5)$ & $xz^3,w^2,y^5$ & $R_5(3)$ & $49/71$\\
\hline
\end{tabular}
\end{table}

\begin{proof}
For each row the degree equation $\sum a_i u_i=d$ gives exactly the
displayed possibilities for monomials of smallest $q$-weight. The first
monomial is forced by quasi-smoothness on the axis of weight zero for $q$.
The second is the unique monomial satisfying the coordinate-axis criterion
on the axis of the corresponding pure power. Thus $F_0$ is primitive and
linear in $x$. Indeed, the coefficient of $x$ is a nonzero scalar times a power of $w$, $y$ or $z$,
and its constant term contains the displayed pure power, which is relatively
prime to that coefficient. Gauss's lemma gives irreducibility for all
choices of the other coefficients. Lemma~\ref{lem:weighted-hilbert-valuation} now gives
$\delta(S)\leq R(q)$. For example, for $(2,9,12,17;36)$, of type A,
the two invariants are $A_S(v)=7$ and $S_S(v)=76/9$, so
$R(q)=63/76$. Substitution gives the row maxima shown in the table,
each strictly less than one.
\end{proof}

\subsection{Exact stability thresholds}\label{sec:remaining-stable}

It remains to compute the thresholds for \(R_9(1)\), \(R_{10}(1)\) and the family \(A_m\). In each case a coordinate section has an ordinary cusp on the local cover. We first compute \(\delta_p(S)\) at the cusp of the coordinate section and then give a lower bound for \(\delta_p(S)\) on \(xy\ne0\).

For a prime curve \(C\sim_{\QQ}eH\) which is smooth on the uniformizing cover at a point \(p\) of quotient order \(r\), Lemma~\ref{Lemma:irr curve} gives
\begin{equation}\label{eq:a1-prime-flag}
 \delta_p(S)\ge\min\left\{\frac{3e}{I},\frac{3}{rIeH^2}\right\}.
\end{equation}

\begin{lemma}\label{lem:a1-cusp}
Let $C\sim_{\QQ}eH$ be a prime curve on a klt del Pezzo surface with $-K_S\sim_{\QQ}IH$, where $H$ is ample and $e,I>0$. Suppose $p$ has type $\frac1r(2,3)$ with $\gcd(r,6)=1$, and $C$ has equation $v^2+u^3=0$ in the corresponding uniformizing coordinates. If $re^2H^2\le2$, then
\begin{equation}\label{eq:a1-cusp-delta}
                       \delta_p(S)=\frac{15e}{I(6+re^2H^2)}.
\end{equation}
\end{lemma}

\begin{proof}
Put $\mathbf{v}=(2,3)/r$. Let $\pi:Y\to S$ be the weighted blow-up at $p$ corresponding to the ray generated by $\mathbf{v}$. The vector $\mathbf{v}$ is primitive in $\ZZ^2+\ZZ\mathbf{v}$ since $(2,3)$ is primitive in $\ZZ^2$. For the exceptional curve $E$ of $\pi$ and the strict transform $\widetilde C$, the toric intersection formulas give
\[
 E^2=-r/6,\qquad A_S(E)=5/r,\qquad
 \pi^*C=\widetilde C+(6/r)E,\qquad E\cdot\widetilde C=1.
\]
The pair $(Y,E)$ is plt. The stabilizers at the two torus-fixed points on $E$ have orders $2$ and $3$. The strict transform of the cusp meets $E$ transversely at a single smooth point $q_C$. On the torus of the exceptional curve the equation is $v^2/u^3=-1$, and $v^2/u^3$ is a primitive character.

Put $D=\pi^*(-K_S)$, $\kappa=r/6$, $s=IeH^2$, $\tau=6I/(re)$ and $b=-\widetilde C^2=6/r-e^2H^2>0$. Then $D^2=\kappa s\tau$, $b=(\tau-s)/(\kappa\tau)$ and
\[
                 D-uE\equiv(I/e)\widetilde C+(\tau-u)E .
\]
The divisor $M=E+\widetilde C/b$ is nef, since it is effective, orthogonal to $\widetilde C$, and $M\cdot E=\kappa s/(\tau-s)>0$. The positive part of $D-uE$ is $D-uE$ for $0\le u\le s$ and $(\tau-u)M$ for $s\le u\le\tau$. Indeed $D-sE=(\tau-s)M$ gives nefness on the first interval by interpolation, and the negative part on the second is $(u-s)\widetilde C/b$. For $u>\tau$ the intersection with $M$ is negative.

Writing $P(u)$ for the positive part, $P(u)\cdot E$ equals $\kappa u$ and $\kappa s(\tau-u)/(\tau-s)$ on the two intervals. Integrating the volumes and applying the flag formula \eqref{c6:exceptional-flag-integral}, we obtain
\[
 S_S(E)=\frac{s+\tau}{3},\qquad
 \Phi_E(q_C)=\frac{\kappa\tau}{3},\qquad
 \Phi_E(q)=\frac{\kappa s}{3}\quad(q\ne q_C),
\]
where only $q_C$ receives a contribution from the negative part. At the torus-fixed points $q$, we have $a_E(q)=1/2$ or $1/3$ according as the stabilizer has order $2$ or $3$. At every other point of $E$, we have $a_E(q)=1$. Since $\tau\ge3s$, we have $\min_{q\in E}a_E(q)/\Phi_E(q)=3/(\kappa\tau)>A_S(E)/S_S(E)$. Now \eqref{t25:exceptional-flag} gives $\delta_p(S)\ge A_S(E)/S_S(E)$, and the valuation $E$ gives the reverse inequality.
\end{proof}

\begin{lemma}\label{lem:a1-double-cover-curve}
Let $S\subset\PP(a_0,a_1,a_2,a_3)_{x,y,z,w}$ be a quasi-smooth well-formed del Pezzo surface of degree $2a_3$, with $a_0\le a_1<a_2$ and $\gcd(a_0,a_1)=1$. Suppose its equation on the cover $x=1$ is $w^2=f(y,z)$, where $f$ is nonconstant, and that $S\cap\{x=z=0\}$ is finite. For every $p\in S$ with $xy\ne0$, there is a prime curve $C\sim_{\QQ}a_0a_2H$ smooth at $p$. In particular,
\[
                      \delta_p(S)\ge \frac{3a_1}{2I}.
\]
\end{lemma}

\begin{proof}
Choose a lift of $p$ on $x=1$, and let $b$ be its image in the $(y,z)$-plane. The cyclic group $\mu_{a_0}$ acts freely at $b$ since $y(b)\ne0$ and $\gcd(a_0,a_1)=1$. The branch curve $B=\{f=0\}$ is nonempty and smooth by quasi-smoothness. Take a general affine line $\ell=0$ through $b$. Its inverse image in the double cover is integral. Indeed, if $b\in B$, transversality at $b$ gives a simple zero of $f|_{\ell=0}$. If $b\notin B$, projection from $b$ on any component of $B$ is dominant and generically separable, so a general line through $b$ meets that component transversely. In both cases $f|_{\ell=0}$ is not a square. The inverse image is smooth at the lift of $p$, by transversality in the ramified case and by \'etaleness elsewhere.

Choose the line to avoid all other points of the orbit of $b$ and to have nonzero $z$-coefficient. Its translates are distinct. The product of their defining linear forms, taken as $\prod_{g\in\mu_{a_0}}g^*\ell$, is invariant. Every monomial in this product has weight divisible by $a_0$ and at most $a_0a_2$, so multiplication of its terms by suitable powers of $x$ gives a form of degree $a_0a_2$. Its restriction to $x=0$ is a nonzero multiple of $z^{a_0}$. Thus the divisor has no component in $x=0$. On $x\ne0$ its pullback is the reduced union of the translates of one integral curve. The group permutes these transitively and only one passes through the chosen lift. The resulting divisor $C$ is therefore prime and smooth at $p$. Finally $H^2=2/(a_0a_1a_2)$ and $p$ is smooth. Applying \eqref{eq:a1-prime-flag} to $C$ gives
\[
 \delta_p(S)\ge\min\left\{\frac{3a_0a_2}{I},
                     \frac{3}{Ia_0a_2H^2}\right\}=\frac{3a_1}{2I}.
\]
\end{proof}

\subsubsection{\texorpdfstring{The cases $R_9(1)$ and $R_{10}(1)$}{The cases R9(1) and R10(1)}}\label{sec:a1-two-stable}

\begin{proposition}\label{prop:a1-two-stable}
Let $S_{30}$ and $S_{24}$ be quasi-smooth well-formed hypersurfaces in $\PP(2,7,10,15)$ and $\PP(3,7,8,12)$, respectively. Then
\[
                    \delta(S_{30})=75/64,\qquad \delta(S_{24})=10/9.
\]
\end{proposition}

\begin{proof}
After completing the square in $w$, the section $H_x$ has equation $w^2+z^3=0$ after rescaling. Indeed these are the only degree-$d$ monomials remaining on $x=0$, and quasi-smoothness forces both coefficients to be nonzero. Quasi-smoothness along the $y$-axis forces the coefficients of $xy^4$ and $xy^3$ in the defining equations of $S_{30}$ and $S_{24}$, respectively, to be nonzero. Thus $H_x$ is prime, and at $p_y$ it has an ordinary cusp in the uniformizing coordinates $(z,w)$. The stabilizer acts with weights $(3,1)$ or $(1,5)$ modulo $7$ respectively, both equivalent to $(2,3)$ after a change of generator. The data for Lemma~\ref{lem:a1-cusp} are
\[
 \begin{array}{c|ccccc}
 S & I&H^2&r&e&re^2H^2\\ \hline
 S_{30}&4&1/70&7&2&2/5\\
 S_{24}&6&1/84&7&3&3/4
 \end{array}
\]
and give the asserted values at $p_y$.

On $H_x\setminus\{p_y\}$ the curve is smooth on the uniformizing cover and $zw\ne0$. The quotient order divides $\gcd(a_2,a_3)$, which is $5$ or $4$. Equation~\eqref{eq:a1-prime-flag} with $C=H_x$ gives $\delta_p(S)\ge3/2$ in both cases. On $xy\ne0$, Lemma~\ref{lem:a1-double-cover-curve} gives the bound $21/8$ or $7/4$, respectively.

It remains to cover $x\ne0$, $y=0$. On $x=1$ the equation of $H_y$ is $w^2+P(z)=0$, where $P$ is cubic. In degree $30$, parity excludes every term linear in $y$ after completing the square, so any multiple root of $P$ contradicts quasi-smoothness of the surface. In degree $24$ the degree condition gives $P(z)=z^3+c$ after rescaling, with $c\ne0$ by quasi-smoothness at $(1,0,0,0)$. Hence $P$ is square-free in both cases. Its odd degree gives irreducibility on the cover, and $H_y$ has no component in $x=0$. Thus $H_y$ is prime and smooth on the cover at the points in question. The quotient order is at most $a_0$, so \eqref{eq:a1-prime-flag} with $e=7$ gives $\delta_p(S_{30})\ge15/4$ and $\delta_p(S_{24})\ge2$. All the bounds away from $p_y$ exceed its local threshold.
\end{proof}

\subsubsection{The chain family with first weight seven}\label{a1:chain7-section}

\begin{proposition}\label{a1:chain7-delta}
Let $m\geq 5$ be odd, with $m\not\equiv 3\pmod 7$, and let
\[
 (a_0,a_1,a_2,a_3;d)
 =\left(7,2m+1,3m-2,\frac{9m+1}{2};9m+1\right).
\]
Every quasi-smooth well-formed member $S$ satisfies
\begin{equation}\label{a1:chain7-delta-formula}
 \delta(S)=\frac{105(2m+1)}{2(m+11)(3m+5)}.
\end{equation}
The value is computed at $p_z$ by the extraction with weights $(6,2,0,3)/a_2$ on $(x,y,z,w)$. The surface is uniformly K-stable for $m\leq21$ and K-unstable for $m\geq23$.
\end{proposition}

\begin{proof}
Write $H=\mcO_S(1)$ and $I=(m+11)/2$. The weights are pairwise
coprime, as follows from
\begin{equation}\label{a1:chain7-identities}
 d=2a_3=a_0+3a_2=3a_1+a_2=ma_0+a_1
\end{equation}
and $7\nmid a_1a_2a_3$. The only degree-$d$ monomials are
$w^2,xz^3,y^3z,x^my$. Indeed, a term $x^iy^jz^kw$ would require
$2j+3k\equiv1\pmod7$, whereas its degree permits only $k=0$, $j\leq2$,
or $(k,j)=(1,0)$. For a term without $w$, one has
$j+5k\equiv1\pmod7$ and $0\leq k\leq3$. The respective bounds on $j$
are $4,3,1,0$, giving exactly the three monomials listed above.
\enlargethispage{\baselineskip}
If any of the four coefficients were zero, the affine cone over $S$ would be singular along a coordinate axis.
Thus all four coefficients are nonzero by quasi-smoothness. Their exponent matrix is nonsingular, so diagonal
rescaling gives
\begin{equation}\label{a1:chain7-equation}
 S=\{w^2+xz^3+y^3z+x^my=0\},\qquad H^2=\frac{2}{a_0a_1a_2}.
\end{equation}

The sections $H_x$ and $H_y$ are prime, since their equations are $w^2+y^3z=0$ and $w^2+xz^3=0$. They have ordinary cusps
on the uniformizing covers at $p_z$ and $p_x$, respectively.
The local coordinates are $(y,w)$ and $(z,w)$. In each case
$2a_3\equiv3h\pmod r$, where $h$ is the weight of the first
local coordinate and $r$ is the quotient order. Since $h$ is a
unit modulo $r$ and $\gcd(r,6)=1$, these are quotients of type
$\frac1r(2,3)$. For the two flags the data $(r,e,re^2H^2)$ are
\[
 (a_2,a_0,2a_0/a_1),\qquad (a_0,a_1,2a_1/a_2),
\]
respectively. At $p_z$ the weights on $(y,w)$ are $(2,3)/a_2$, and the term $xz^3$ gives weight $6/a_2$ on $x$. In both cases $re^2H^2<2$, so Lemma~\ref{lem:a1-cusp} applies and gives
\begin{equation}\label{a1:chain7-local-deltas}
 \delta_{p_z}(S)=U:=\frac{15}{I(6/a_0+2/a_1)},\qquad
 \delta_{p_x}(S)=\frac{15}{I(6/a_1+2/a_2)}>U .
\end{equation}

It remains to check the other points. Since $a_1>4a_0/3$, one has
\[
 U<\min\left\{\frac{3a_0}{I},\frac{3a_1}{2I}\right\}.
\]
At each point of $H_x\setminus\{p_z\}$, the inverse image of $H_x$ on the uniformizing
cover is smooth and the quotient order is at most $a_1$. On
$H_y\setminus(H_x\cup\{p_x\})$ the curve $H_y$ is smooth, and its
points have trivial stabilizer since $xz\ne0$. With $e=a_0$ and
$e=a_1$, respectively, \eqref{eq:a1-prime-flag} gives in both cases
$\delta_p(S)\geq\min\{3a_0/I,3a_2/(2I)\}>U$.
On $xy\ne0$ the base point $(y,z)$ in the chart $x=1$ has trivial
stabilizer, since $\gcd(a_0,a_1)=1$. Lemma~\ref{lem:a1-double-cover-curve}
gives $\delta_p(S)\geq3a_1/(2I)>U$ there. Thus
$\delta(S)=U$. Substitution gives the displayed formula, and
$\delta(S)-1$ has the sign of $-6m^2+134m-5$. This yields the
stated ranges for odd $m\geq5$.
\end{proof}

\begin{proof}[Proof of Theorem~\ref{thm:remaining-classification}]
By Section~\ref{sec:remaining-reduction}, it suffices to consider the two index-two exceptions, the six index-three quintuples and the nineteen entries of Table~\ref{tab:a1-middle-parameters}. Of these twenty-seven cases, twenty are K-unstable by Proposition~\ref{prop:a1-unstable}. Proposition~\ref{prop:a1-two-stable} gives uniform K-stability for \(R_9(1)\) and \(R_{10}(1)\). The five remaining cases are \(A_m\) with \(m=11,13,15,19,21\), and Proposition~\ref{a1:chain7-delta} gives \(\delta(S)>1\) for each of them.
\end{proof}

\begin{Ack}
  Jeong was supported by IBS-R003-D1 from the Institute for Basic Science in Korea. Kim was supported by the National Research Foundation of Korea under Grant number RS-2025-00513064, while Won was supported under Grant numbers RS-2025-00513064 and RS-2026-25506097
\end{Ack}

\end{document}